\documentclass[11pt]{amsart}

\usepackage{a4wide}

\usepackage{amsmath, amscd, amssymb}
\usepackage[frame,cmtip,arrow,matrix,line,graph,curve]{xy}
\usepackage{graphpap, color}
\usepackage[mathscr]{eucal}

\usepackage{verbatim}
\usepackage{enumerate}
\usepackage{float}
\usepackage{booktabs}
\usepackage{multirow}
\usepackage{tabularx}
\usepackage{diagbox}
\usepackage{tikz-cd, tikz, tikz-qtree}
\usetikzlibrary{decorations.markings, decorations.pathreplacing,angles,quotes}
\usetikzlibrary{positioning,cd,arrows, patterns}
\usetikzlibrary{patterns}
\usetikzlibrary{matrix,backgrounds}
\usetikzlibrary{arrows.meta}

\usepackage{xifthen}
\usepackage{hyperref}
\usepackage{colonequals}
\usepackage{subcaption} 

\usepackage{ytableau}

\numberwithin{equation}{section}

\newtheorem{theorem}{Theorem}[section]
\newtheorem{corollary}[theorem]{Corollary}
\newtheorem{proposition}[theorem]{Proposition}
\newtheorem{lemma}[theorem]{Lemma}

\newtheorem{thmy}{Theorem}

\theoremstyle{definition}
\newtheorem{definition}[theorem]{Definition}

\newtheorem{example}[theorem]{Example}
\newtheorem{remark}[theorem]{Remark}

\newcommand\qbinom[2]{\binom{#1}{#2}_q}

\def\Id{\mathcal{I}d}

\DeclareMathOperator{\Ad}{\mathrm{Ad}}

\DeclareMathOperator{\Irr}{\mathrm{Irr}}

\DeclareMathOperator{\ind}{ind}

\DeclareMathOperator{\coh}{\mathrm{H}}

\renewcommand{\Im}{\mathrm{Im\,}}

\DeclareMathOperator{\IGr}{IGr}

\DeclareMathOperator{\SYT}{SYT}

\def\F{\widehat F} 
\def\G{\widehat G} 
\def\d{\widehat{d}}
\def\OGr{\mathrm{OGr}}

\newcommand{\Cdiagram}[2]{%
	\begingroup
	\pgfmathtruncatemacro{\n}{#1}%
	\pgfmathtruncatemacro{\twoN}{2*\n}%
	\begin{tikzpicture}[x=4mm,y=4mm]
		
		\foreach[count=\i from 1] \ai in {#2}{%
			\ifnum\ai>0
			\foreach \y in {1, ..., \ai}{%
				\filldraw[gray!20]  (\i-1, \twoN - \y -\i + 1) rectangle  (\i, \twoN - \y -\i) ;
			}%
			\fi
			\draw[thick] (\i-1, \i-1)--(\i,\i-1)--(\i,\i);
			
		}%
		
		\draw[step=1,black!40] (0,0) grid (\n,\twoN);
		\draw[thick] (0,0) rectangle (\n,\twoN);		
		
		\foreach[count=\i from 1] \ai in {#2}{%
			\draw[thick] (\i-1, \i-1)--(\i,\i-1)--(\i,\i);
			\draw[thick] (\i-1, \twoN-\i+1)--(\i-1,\twoN-\i)--(\i, \twoN-\i);
		}
	\end{tikzpicture}%
	\endgroup
}

\newcommand{\Adiagram}[2]{%
	\begingroup
	\pgfmathtruncatemacro{\n}{#1}%
	\begin{tikzpicture}[x=4mm,y=4mm]
		\foreach[count=\i from 1] \ai in {#2}{%
			\filldraw[gray!20]  (\i-1, \n) rectangle  (\i, \n-\ai-\i) ;
		}%
		
		\draw[step=1,black!40] (0,0) grid (\n,\n);
		\draw[thick] (0,0) rectangle (\n,\n);		
		
	\end{tikzpicture}%
	\endgroup
}

\title{Cohomology of abelian regular semisimple Hessenberg varieties in type $C$}

\author[P. Brosnan]{Patrick Brosnan}
\address{Department of Mathematics\\
University of Maryland\\
College Park, MD USA}
\email{pbrosnan@math.umd.edu}

\author[J. Hong]{Jaehyun Hong}
\address{Center for Complex Geometry\\Institute for Basic Science\\Daejeon 34126\\Republic of Korea}
\email{jhhong00@ibs.re.kr}

\author[D. Lee]{Donggun Lee}
\address{June E Huh Center for Mathematical Challenges\\Korea Institute for Advanced Study\\Seoul 02455\\Republic of Korea}
\email{dglee@kias.re.kr}

\author[E. Lee]{Eunjeong Lee}
\address{Department of Mathematics\\Chungbuk National University\\Cheongju 28644\\Republic of Korea}
\email{eunjeong.lee@chungbuk.ac.kr}


\date{\today}

\begin{document}

\begin{abstract}
	We determine the graded characters of the Weyl group representations on the cohomology of abelian regular semisimple Hessenberg varieties in type $C$. Using the modular law, we first express each character as a linear combination of the characters for a distinguished family of Hessenberg spaces and give an explicit formula for the coefficients. For two subfamilies, we obtain closed character formulas by solving a system of linear equations that relates the cohomology of Hessenberg ideal fibers to that of regular semisimple Hessenberg varieties. The coefficient matrix consists of Green functions, which we compute simultaneously. For the entire distinguished family, we compare Hessenberg ideal fibers across ranks and use these Green functions to reduce the computation of the characters to lower rank. We then apply the character formula
	for Hessenberg spaces arising from smooth Schubert varieties. The resulting formulas involve $q$-Krawtchouk polynomials, which arise as spherical functions with respect to a maximal parabolic subalgebra of the Hecke algebra, and can also be written in closed form.
\end{abstract}

\maketitle
\tableofcontents



\section{Introduction}
\label{s introduction}
Let $G$ be a simple algebraic group of adjoint type over $\mathbb C$,  let $B$ be a Borel subgroup, and let $W$ be the Weyl group. A \emph{Hessenberg space} is a $B$-stable subspace $H$ of the Lie algebra $\mathfrak g$ of $G$ containing the Lie algebra $\mathfrak b$ of $B$. For $x \in \mathfrak g$, the associated \emph{Hessenberg variety} is
\[
	X_H(x)=\{gB \mid \Ad(g^{-1})x \in H \}.
\]
For a regular semisimple element $s\in \mathfrak g$, the variety $X_H(s)$ is smooth and projective of dimension $\dim (H/\mathfrak b)$, and its odd cohomology vanishes \cite{DMPS92}.

As $s$ varies over the locus of regular semisimple elements in $\mathfrak g$, the monodromy action on the cohomology of $X_H(s)$ factors through $W$, and the resulting $W$-action agrees with Tymoczko's dot action \cite{Tym08,BroCho18,BalCro24}.
We take cohomology with complex coefficients and write
\[
\mathsf{P}_H(q)\colonequals \sum_{k \geq 0}\mathrm{H}^{2k}(X_H(s))q^k \in \mathrm{Rep}(W)[q],
\]
where $\mathrm{Rep}(W)$ is the ring of representations of $W$.
We identify representations with their characters and refer to $\mathsf P_H(q)$ as the graded $W$-character of $\coh^*(X_H(s))$.

In type $A$, much of the interest in the dot action stems from its connection with the Stanley--Stembridge conjecture \cite{SS93} about the $e$-positivity of certain symmetric functions. The Shareshian--Wachs conjecture \cite{SW16}, proved independently by Brosnan--Chow \cite{BroCho18} and Guay-Paquet \cite{GP16}, relates the dot action to the chromatic quasisymmetric functions of unit interval graphs. Under this correspondence, the graded refinement of the Stanley--Stembridge conjecture asks whether each $\coh^{2i}(X_H(s))$ is a direct sum of permutation representations on the cosets of Young subgroups of $W$.
At $q=1$, this positivity follows from the proofs of the
Stanley--Stembridge conjecture by Hikita~\cite{Hikita} and by
Griffin--Mellit--Romero--Weigl--Wen~\cite{GMRWW25}.
A proof of the graded $e$-positivity statement has also been
announced by OpenAI~\cite{OpenAI26}.

In arbitrary types, the abelian case provides a natural starting point for investigating such questions. We call $H$ \emph{abelian} if the ideal $I=H^{\perp}$ taken with respect to the Killing form satisfies $[I,I]=0$. In type $A$, graded positivity in the abelian case was proved independently by Cho--Huh \cite{ChoHuh19} and Harada--Precup \cite{HaradaPrecup19}. Using the modular law, Abreu--Nigro \cite{AN21} gave another proof of graded positivity and established unimodality.

In this paper, we compute the graded $W$-characters of the cohomology of abelian regular semisimple Hessenberg varieties in type $C$, with analogous positivity and unimodality properties in mind.

\medskip
We write $[n]=\{1,2,\ldots,n\}$.
As in type $A$, a Hessenberg space in type $C_n$ corresponds to a \emph{Hessenberg function} $h$, a function $h:[n] \rightarrow [2n]$ satisfying
\begin{enumerate}
	\item $ i \leq h(i) \leq 2n+1-i$ for $1 \leq i \leq n$;
	\item if $h(i)\not=2n+1 -i$, then $h(i) \leq h(i+1)$ for $1 \leq i <n$;
	\item if $h(i) =2n+1 -i$, then $h(k) = 2n+1-k$ for all $k$ with $i < k \le n$.
\end{enumerate}
These functions are in natural bijection with Hessenberg spaces of type $C_n$ (see Section~\ref{subsec_Hess_var C}). 

We define the \emph{index} $\mathrm{ind}(h)$ of a Hessenberg function $h$ as the largest integer $i$ for which $ h(i) <2n+1-i$, setting it to zero when there is no such $i$.
For the corresponding Hessenberg space $H$, we define  $ \mathrm{ind}(H)\colonequals \mathrm{ind}(h) $.
Since the values $h(i)$ for $i>\mathrm{ind}(h)$ are determined as $2n+1-i$, we often use the same notation $h$ for its restriction to $[\mathrm{ind}(h)]$.

For certain triples of Hessenberg spaces, the corresponding graded characters $\mathsf P_H(q)$ satisfy a linear relation called the \emph{modular law}~\cite[Proposition~6.5]{PreSom25}. In type $C$, the three spaces in each such triple have the same index (Lemma~\ref{lemma_indices_are_preserved}).

For $0\le j\le n$ and $0\le k\le n-j$, let $h_{j,k}$ be the Hessenberg function of type $C_n$ and index $j$, which is given as a constant function on $[j]$ as
\[h_{j,k}(i)=2n-j-k \quad \text{ for }1\le i\le j.\]
The corresponding Hessenberg space $H_{j,k}$ is abelian.
Our first result expresses the graded $W$-character for an abelian Hessenberg space of index $j$ in terms of distinguished characters $\mathsf P_{H_{j,k}}(q)$.
For $q$-polynomial notation (e.g., $[k]_q$, $[k]_q!$, $[k]_q!!$, and $\binom{n}{k}_q$), see Appendix~\ref{s app identities}.

\begin{thmy}[Theorems~\ref{main_1_1}, \ref{thm_square_zero_L_reduction} and~\ref{thm_coeff}]\label{main_2}
	Let $H$ be an abelian Hessenberg space of type~$C_n$ and index $j$, with corresponding Hessenberg function $h$.
	Then $\mathsf P_H(q)$ has a unique expansion
	\[
	\mathsf P_H(q)
	= \sum_{k=0}^{\min\{j,n-j\}} c_k(h;q)\,\mathsf P_{H_{j,k}}(q),
	\quad \text{where }~ c_k(h;q)\in\mathbb Q(q).
	\]
	Moreover, the coefficients are given by
	\[
	c_k(h;q)=q^{jk}\sum_{\ell=0}^{\min\{j,n-j\}-k}(-1)^\ell
	q^{\binom{\ell}{2}}\qbinom{j+1}{\ell}\,\frac{1}{[j]_q!}
	\prod_{i=1}^{j}\frac{q^{\,h(i)+j-2n}-q^{\,i-(k+\ell)}}{1-q}.
	\]
	The coefficients $c_k(h;q)$ can also be computed by successive
	applications of the modular law.
\end{thmy}

When $H$ is abelian, every $x\in H^\perp$, viewed as a $2n\times 2n$ matrix, satisfies $x^2=0$, although the converse is not true.
In fact, we prove the following: for any Hessenberg space $H$ of type $C_n$ and index $j$, $\mathsf P_H(q)$ admits an expansion in the characters $\mathsf P_{H_{j,k}}(q)$ with $0\le k\le\min\{j,n-j\}$ if and only if $H^\perp$ consists of square-zero matrices. Whenever this expansion exists, it is unique, and its coefficients are given by the formula in Theorem~\ref{main_2}. See Theorems~\ref{thm_square_zero_L_reduction} and~\ref{thm_coeff}.

\bigskip

The second part is devoted to the calculation of ${\sf P}_{H_{j,k}}$ for any $0 \leq j \leq n$ and $0 \leq k \leq \min\{j, n-j\}$.
Let $\mathrm{Irr}(W)$ be the set of all irreducible characters of $W$.
For each $\chi\in \mathrm{Irr}(W)$, let $V_{\chi}$ be an irreducible representation with character $\chi$.
Write
\[
\mathsf{P}_{H}(q) =\sum_{\chi \in \mathrm{Irr}(W)} f_{\chi}^H(q) V_{\chi},
\]
where $f_{\chi}^H(q) \in \mathbb Z_{\geq 0}[q]$ is the graded multiplicity of $V_\chi$ in $\coh^*(X_H(s))$.

To describe which irreducible characters can occur,
we use the Springer correspondence, an injective  (but not necessarily surjective) map from   $\mathrm{Irr}(W)$   to the set $\Theta$ of pairs $(\mathcal O, \mathcal E)$ of a nilpotent $G$-orbit $\mathcal O$ in $\mathfrak g$ and a $G$-equivariant irreducible local system $\mathcal E$ on it.
Here, we take the convention that the zero nilpotent orbit corresponds to the trivial representation.

For $H$ abelian, the multiplicity $f_\chi^H(q)$ can be nonzero only if the nilpotent orbit in the Springer pair corresponding to $\chi$ has Jordan type $2^a1^{2n-2a}$ for some $0\le a\le n$ (Theorem~\ref{thm PS} and Lemma~\ref{lemma_abelian_starts_at_most_2}). The component group of this orbit is $\mathbb Z/2\mathbb Z$ when $a$ is positive and even, and is trivial otherwise.
Let $\phi_0$ denote its trivial character and $\phi_1$ its nontrivial character when it exists.
Denote by $\chi_r$ the irreducible character of $W$ corresponding to $(\mathcal O_{2^r1^{2n-2r}}, \mathcal E_{\phi_0})$ and by $\chi_{2t}'$ the irreducible character of $W$ corresponding to $(\mathcal O_{2^{2t}1^{2n-4t}}, \mathcal E_{\phi_1})$.

In terms of bipartitions of $n$ (see Proposition~\ref{prop_Springer_correspondence}), we have 
\[
	\chi_0=\chi_{((n), \emptyset)} , \quad  \chi_{2b} = \chi_{((n-b),(b))} , \quad  \chi_{2b-1}=\chi_{((b-1),  (n-b+1))}, \quad \chi'_{2b}=\chi_{((n-b,b), \emptyset)}.
\]
Here, $1\le b\le\lfloor n/2\rfloor$ for $\chi_{2b}$ and $\chi'_{2b}$, whereas $1\le b\le\lceil n/2\rceil$ for $\chi_{2b-1}$.

Precup--Sommers~\cite{PreSom25} relate the graded multiplicities $f^H_{\chi}$ to the action of the component groups on the cohomology of Hessenberg ideal fibers.
The entries of the coefficient matrix in the resulting linear system are Green functions of $G$ (see Section~\ref{s green functions} and Section~\ref{s preliminaries ii}).

Using the Hessenberg ideal fibers for $H_{j,k}$, we solve for these Green functions and the unknown multiplicities simultaneously.
The linear systems associated with $H_{a,0}$ and $H_{a-1,1}$ suffice to determine the Green functions needed to compute $f^H_\chi$ for all abelian Hessenberg spaces $H$.  
The multiplicities for $H_{a,0}$ and $H_{a-1,1}$ are given in the following theorem.

\begin{thmy}[Propositions~\ref{thm_horizontal}, \ref{thm_L_shaped}, and \ref{prop F to f}] \label{main_1} Assume that $G$ is of type $C_n$, and let $1 \le a \le n$.
	\begin{enumerate}
		\item Let $P_a$ denote the stabilizer of $H_{a,0}$ in $G$. Then
		\[
		\begin{aligned}
			f^{H_{a,0}}_{\chi_r}(q)
			&= q^{r(n-a)}p_{P_a/B}(q)\binom{2n-a-r}{a-r}_q
			&&\text{for }0\le r\le a,\\
			f^{H_{a,0}}_{\chi'_{2t}}(q)
			&= 0
			&&\text{for }1\le t\le\lfloor a/2\rfloor,
		\end{aligned}
		\]
		where  $p_{P_a/B}(q) = [a]_q! [2n-2a]_q!!$ is the Poincar\'{e} polynomial of $P_{a}/B$.
		
		\item Assume $a\ge 2$, and let $Q_a$ denote the stabilizer of $H_{a-1,1}$ in $G$. Then,
		we have
		\[
		\begin{split}
			f^{H_{a-1,1}}_{\chi_r}(q)&=q^{r(n-a)+1}  p_{Q_a/B}(q) [a-1]_q  {2n-a-r \choose a-r}_q  \quad \text{ for }~ 1 \le r \le a,
			\\
			f^{H_{a-1,1}}_{\chi_0}(q)&=   p_{Q_a/B}(q)  \left(q[a-1]_q  {2n-a  \choose a }_q  +{2n-a+1 \choose a}_q \right),
			\\
			f^{H_{a-1,1}}_{\chi_{2t}'}(q) & =
			q^{t(2n-2a+1)} p_{Q_a/B}(q)  {2n+1-a-2t \choose a-2t}_q \quad \text{for } 1 \le t \le \lfloor a/2 \rfloor,
		\end{split}
		\]
		where  $p_{Q_a/B}(q) = [a-1]_q! [2n-2a]_q!!$ is the Poincar\'{e} polynomial of $Q_{a}/B$.
		
	\end{enumerate}
\end{thmy}

\medskip
For general $H_{j,k}$, we use the Green functions obtained in the proof of Theorem~\ref{main_1} to reduce the computation of the graded multiplicities to rank $m\colonequals j+k$. Indeed, by fixing $j$ and $k$ and comparing the component group actions on the cohomology of Hessenberg ideal fibers across ranks, we obtain an explicit relation between the graded multiplicities in ranks $n$ and $m$.  
Then the criterion in~\cite{HLL} shows that $H_{j,k}$ arises from a smooth Schubert variety, so the character formula in~\cite{BHL26} applies.

To indicate the dependence on the rank $n$, we write
\[
f^{(n)}_\chi(q)\colonequals f^{H_{j,k}}_\chi(q),
\]
where $\chi \in \{\chi_r\}_{0 \leq r \leq m} \cup \{\chi_{2t}' \}_{2 \leq 2t \leq m}$.
The multiplicity formulas at rank $m$ involve the sums
\[
S^{(m)}_{k,b}(q)
\colonequals
\sum_{d=0}^{k}
q^{\binom{d+1}{2}}
\binom{k}{d}_q
K_b(q^{-d};q,m;q),
\]
where $K_b(x;q,m;q)$ is the \emph{$q$-Krawtchouk polynomial} defined in \eqref{def Krawtchouk}.
By Proposition~\ref{p poly form},
\[
[m]_q!S^{(m)}_{k,b}(q) =    [j]_q! \frac{[m-b]_q!}{[j-b]_q!} \prod_{i=1}^k (q^b + q^i)  \text{ for } 0 \leq b \leq j
\]
and $S^{(m)}_{k,b}(q) =0$ for $j <b \leq m$.

\begin{thmy} [Theorem \ref{t H char exact} and Proposition \ref{p transport f}] \label{thm_main4} Let $1 \leq j\leq n  $ and $0 \leq k \leq \min\{j,n-j\}$. Set $m=j+k$. Then we have $f^{(m)}_{\chi_{0}}(q) = [m]_q! S^{(m)}_{k,0}(q) $  and
	\[
	\begin{split}
		&f^{(m)}_{\chi_{2b}} (q)=f^{(m)}_{\chi_{2b-1}} (q) = \frac{1}{2}[m]_q! \left(S_{k,b}^{(m)}  (q)+ S_{k,m-b+1}^{(m)}(q) \right) \quad \text{ for } 1 \leq b \leq \lfloor \frac{m}{2} \rfloor,\\
		& f^{(m)}_{\chi'_{2b}}(q) =\frac{1}{2}[m]_q! \left(S_{k,b}^{(m)}  (q)-S_{k,m-b+1}^{(m)}(q) \right)  \qquad \text{ for } 1 \leq b \leq \lfloor \frac{m}{2} \rfloor.
	\end{split}
	\]
	When $m$ is odd, $f^{(m)}_{\chi_{m}}(q) =[m]_q!S^{(m)}_{k,(m+1)/2}(q)$. All other coefficients vanish.
	
	Furthermore, for $n \geq m$, we have
	\[
	f^{(n)} = f^{(m)} T^{(n)},
	\]
	where $f^{(i)}$ is the row vector with entries $f^{(i)}_\chi(q)$ for $i=n,m$, and $T^{(n)}$ is a matrix obtained from the Green functions in ranks $m$ and $n$ together with a diagonal matrix that records the change in the cohomology of the ideal fiber. The precise formula is  given in Proposition \ref{p transport T}.
\end{thmy}

The $q$-Krawtchouk polynomials in Theorem~\ref{thm_main4} arise as   {\it zonal spherical functions} for the Hecke algebra of $W(C_m)$ with respect to its parabolic subalgebra of type $A_{m-1}$~\cite{Stanton84,Koe00}. To compute the multiplicities at rank $m=j+k$, we use the factorization of the relevant Kazhdan--Lusztig element in Proposition~\ref{p KLdecomp} to express its character values as weighted sums of these spherical functions. This gives the sums $S^{(m)}_{k,b}(q)$ appearing in the theorem. For details, see the proof of Theorem~\ref{thm char ev}.

\medskip
Theorems~\ref{main_2} and~\ref{thm_main4} together give a closed formula for the graded character $\mathsf P_H(q)$ of every abelian Hessenberg space $H$ in type $C$, and, more generally, of every Hessenberg space  in type $C$ for which $H^{\perp}$ consists of square-zero nilpotent matrices.
Moreover, an interactive tool for exploring the graded multiplicities for the abelian case is available at
\begin{center}
	\url{https://eunjeonglee-math.github.io/Hess_abelian/}
\end{center}

\medskip

The notions of $M$-positivity and $M$-unimodality introduced in \cite[Section 9]{BHL26} generalize the notions of positivity and unimodality discussed above in type $A$. In Corollary~\ref{cor_M_positivity}, we prove $M$-positivity and $M$-unimodality for the two families in Theorem~\ref{main_1}.
In forthcoming work, we will study $M$-positivity in much greater generality.

\medskip
The paper is organized as follows.
After establishing the notation and framework in Section~\ref{s pre}, we give an algorithm in Section~\ref{s algorithm} to expand $\mathsf P_H(q)$ in the characters $\mathsf P_{H_{j,k}}(q)$ and prove the formula in Theorem~\ref{main_2} for the coefficients $c_k(h;q)$.
In Section~\ref{s preliminaries ii}, we use the decomposition theorem to derive a linear system whose coefficient matrix consists of Green functions and whose solution consists of graded characters of Hessenberg spaces.
In Section~\ref{s comp geometric}, we solve this system for the two subfamilies $H_{a,0}$ and $H_{a-1,1}$ and obtain the graded multiplicities
in Theorem~\ref{main_1}. We then compare Hessenberg ideal fibers across ranks to reduce the calculation for $H_{j,k}$ to rank $m=j+k$
(Propositions~\ref{p transport f} and~\ref{p transport T}).
In Section~\ref{subsec_regular_semisimple_Lusztig}, we use regular semisimple Lusztig varieties to compute the characters at rank $m$, completing the proof of Theorem~\ref{thm_main4}.
Appendix~\ref{s app identities} collects the polynomial identities used in these calculations.

\medskip
\subsection*{Acknowledgements}
J.~Hong was supported by the Institute for Basic Science (IBS-R032-D1).
D.~Lee was supported by the Institute for Basic Science (IBS-R032-D1) and the KIAS Individual Grant (HP109201).
E.~Lee was supported by the National Research Foundation of Korea (NRF) grant funded by the Korea government (MSIT) (No.\ RS-2026-25490065). All authors contributed equally to this work.

\subsection*{AI disclosure}
Without AI assistance, the authors identified the distinguished family $\{H_{j,k}\}$, developed the algorithm based on the modular law, and used the geometry of Hessenberg ideal fibers to transform character calculation into systems of linear equations from which Green functions can be obtained at the same time. The authors further reduced the character calculation to the case $n=j+k$, where  the criterion in~\cite{HLL} ensures that the character formula in~\cite{BHL26} applies.
Together with existing algorithms for evaluating Hecke algebra characters on Kazhdan--Lusztig basis elements, these results suffice to compute $\mathsf P_H(q)$ for every abelian Hessenberg space $H$ in type $C$ at any fixed rank. Moreover, the authors use AI to generate HTML files for visualizing data.

Based on the authors' algorithm, ChatGPT (OpenAI) suggested the closed formula for the coefficients $c_k(h;q)$ in Theorem~\ref{main_2}, which the authors subsequently proved.
To obtain closed formulas for the Hecke algebra character values in Section~\ref{s hecke char}, the authors used spherical functions at the suggestion of ChatGPT. ChatGPT also assisted with the identities in Appendix~\ref{s app identities}, which were used to  get closed formulas for the Green functions and graded multiplicities in Theorem~\ref{main_1},  and to evaluate the resulting $q$-Krawtchouk sums and derive the closed multiplicity formulas in Theorem~\ref{thm_main4} for $n=j+k$.
The authors also used ChatGPT to edit the manuscript for clarity, correct typos, and identify minor errors in the calculations.


\section{Preliminaries}  \label{s pre}
Let $G$ be an adjoint simple  group over $\mathbb C$  of rank $n$. Fix a Borel subgroup $B$ and the maximal torus $T$ in $B$. Let $U$ be the unipotent radical of $B$. Let $\mathfrak g, \mathfrak b, \mathfrak t, \mathfrak u$ denote the Lie algebras of $G, B,T, U$, respectively.
Let $W$ be the Weyl group of $G$.

Denote by $\Phi  $ the set of roots and by $\Phi^+$ the set of positive roots. Then  $\mathfrak g = \mathfrak t \oplus \left( \bigoplus_{\alpha \in \Phi} \mathfrak g_{\alpha}\right)$ and $\mathfrak u =\bigoplus_{\alpha \in \Phi^+}\mathfrak g_{\alpha}$.
Let  $\Delta=\{\alpha_1, \dots, \alpha_{n}\}$ be the set    of simple roots.

\subsection{Hessenberg  varieties}\label{subsec_Hess_var}

A subspace $H$ of $\mathfrak g$ is said to be a \emph{Hessenberg space} if it is $B$-stable and contains $\mathfrak b$.
Let $\mathcal Hess$ be the set of Hessenberg spaces.  For  $H \in \mathcal Hess$   we set
\[
\Phi_H^+ \colonequals \{\alpha \in \Phi^+ \mid \mathfrak{g}_{-\alpha} \subset H\}.
\]
We equip $\Phi^+$ with the partial order:
$\alpha\succeq\beta$ if and only if $\alpha-\beta$ is a nonnegative integral linear combination of simple roots.
With respect to this order, $\Phi_H^+$ is a lower order ideal, that is,
if $\alpha \in \Phi_H^+$ and $\alpha - \beta \in \Phi^+$ for some $\beta \in \Phi^+$, then $\alpha - \beta \in \Phi_H^+$.

Let $G\times^BH$ be the quotient of $G\times H$ by the $B$-action $(g,z)\cdot b=(gb,\Ad(b^{-1})z)$.
Define a map
\[
\mu_H:G \times ^B H \rightarrow \mathfrak g
\]
by sending $[g,z]$ to $\Ad(g)z$.
\begin{definition}
	Define the \emph{Hessenberg variety associated with $H \in \mathcal Hess$ and $x \in \mathfrak g$} by
	\[
	X_H(x)\colonequals\{gB \mid \Ad(g^{-1})(x) \in H \} \subset G/B.
	\]
	This is isomorphic to $\mu_H^{-1}(x)$ for $x \in \mathfrak g$.
\end{definition}

\subsection{Hessenberg ideal fibers}\label{subsec_Hess_fibers}
We call a subset $\mathcal I\subseteq\Phi^+$ an \emph{upper order ideal}, or simply an \emph{ideal}, if it is an upper order ideal with respect to $\succeq$, that is, if whenever $\alpha \in \mathcal I$ and $\alpha + \beta \in \Phi^+$ for some $\beta \in \Phi^+$, then $\alpha + \beta \in \mathcal I$.
An ideal $\mathcal I$ is called \emph{abelian} if  $\alpha + \beta \notin \Phi^+$ for any $\alpha, \beta \in \mathcal I$.

Let $\Id$ denote the set of all $B$-stable subspaces of $\mathfrak u$.
For  an ideal $\mathcal I$, let $I = I(\mathcal I)\colonequals\bigoplus _{\alpha \in \mathcal I} \mathfrak g_{\alpha}$. Then $I \in \Id$.
Conversely, for $I \in \Id$, we set
\[
\Phi_I ^+ \colonequals \{\alpha \in \Phi^+ \mid \mathfrak{g}_{\alpha} \subset I\}.
\]
Then $\Phi_I^+$ is an upper order ideal.
Thus, $\Id$ is naturally in bijection with the upper order ideals of~$\Phi^+$.
We call $I\in\Id$ \emph{abelian} if $[I,I]=0$, or equivalently, if the corresponding upper order ideal $\Phi_I^+$ is abelian, since
$[\mathfrak g_{\alpha}, \mathfrak{g}_{\beta}] \neq 0$ precisely when $\alpha+\beta \in \Phi^+$.

For $I \in \Id$, consider the orthogonal complement $I^{\perp} \subset \mathfrak{g}$ of $I$ with respect to the Killing form. Then $I^{\perp}$ is a $B$-stable subspace  of $\mathfrak g$ containing $\mathfrak{b}$, and hence is a  Hessenberg space.
Conversely, for any Hessenberg space $H$, its orthogonal complement $H^{\perp}$ is a $B$-stable subspace of $\mathfrak u$.
Thus, there is a bijective correspondence between $\Id$ and $\mathcal Hess$:
\[
\begin{tikzcd}[row sep = 0cm]
	\mathcal Hess \arrow[r, <->, "1:1"] & \Id \\
	H \arrow[r, mapsto] & H^{\perp} \\
	I^{\perp} & I \arrow[l, mapsto]
\end{tikzcd}
\]
We call a Hessenberg space $H$ \emph{abelian} if its orthogonal complement $H^{\perp}$ is abelian.

Let $\mathcal  N$ be the variety of nilpotent elements of $\mathfrak g$.
For $I \in \Id$, define a map
\[
\mu_I\colon G \times ^B I \rightarrow \mathcal N
\]
sending $[g,z]$ to $\Ad(g)z$.
\begin{definition}
	Define the \emph{Hessenberg ideal fiber $\mathcal B_x^I$ associated with $I \in \Id$ and $x \in \mathcal N$} by
	\[
	\mathcal B_x^I \colonequals \mu_I^{-1}(x)= \{gB \mid \Ad(g^{-1})(x) \in I\} \subset G/B.
	\]
	When $I = \mathfrak{u}$, the Hessenberg ideal fiber $\mathcal B_x\colonequals\mathcal B_x^{\mathfrak u}$ is the Springer fiber over $x \in \mathcal N$.
\end{definition}

For each $I\in\Id$, there is a unique nilpotent orbit
$\mathcal O_I$ such that
\[
\operatorname{Im}(\mu_I) = \overline{\mathcal O_I}.
\]
We call $\mathcal O_I$ the \emph{associated \textup{(}nilpotent\textup{)} orbit} of $I$. The intersection $\mathcal O_I\cap I$ is dense in $I$.
We will study these orbits for abelian ideals in type $C$ and relate them to Weyl group representations via the Springer correspondence.

\subsection{Precup--Sommers' support theorem and Green functions} \label{s green functions}	

Let $H \in \mathcal Hess$ and $I=H^{\perp}$.
Let $\mathfrak g^{rs}\subset \mathfrak g$ be the Zariski open subset of regular semisimple elements.
For $s\in\mathfrak g^{rs}$, the monodromy action on $\coh^*(X_H(s))$ factors through the natural surjection $\pi_1(\mathfrak g^{rs},s)\twoheadrightarrow W$, and the resulting $W$-action agrees with Tymoczko's dot action \cite{Tym08,BroCho18,BalCro24}.

For $x\in\overline{\mathcal O}_I$, the centralizer $C_G(x)$ acts on $\mathcal B_x^I$. Since $C_G(x)^\circ$ acts trivially on cohomology, this induces an action of the component group $A(x)\colonequals C_G(x)/C_G(x)^\circ$ on $\coh^*(\mathcal B_x^I)$.
We recall how Precup and Sommers~\cite{PreSom25} relate the graded multiplicities of these two actions.

Let $N_I\colonequals \dim (G \times ^B I)$ and $N_H\colonequals \dim (G \times ^B H)$.
By the decomposition theorem, we have
\begin{equation*}
	R\mu_{I*}\underline{\mathbb C}_{G\times^BI}[N_I] \simeq \bigoplus_{ (\mathcal O, \mathcal E) \in \Theta} \mathrm{IC}_{\mathcal O}(\mathcal E) \otimes A_{(\mathcal O, \mathcal E)}
\end{equation*}
in the $G$-equivariant derived category of constructible sheaves on $\mathcal N$,
where $\mathrm{IC}_{\mathcal O}(\mathcal E)$ is the intersection complex associated with a pair $(\mathcal O, \mathcal E)$ and $A_{(\mathcal O, \mathcal E)}$ is a graded vector space over $\mathbb C$.
In particular,
$A_{(\mathcal O, \mathcal E)} \not=0$ implies $\mathcal O \subset \overline{\mathcal O}_I$.
For a graded vector space $A =\bigoplus_{j\in \mathbb Z} A^j$, write 
\[
	p_{A}(q)\colonequals \sum_j \dim A^j q^{j/2} \in \mathbb Z[q^{\pm 1/2}].
\]

When $\chi \in \mathrm{Irr}(W)$ corresponds to $(\mathcal O, \mathcal E)\in \Theta$ via the Springer correspondence, the Fourier transform maps $\mathrm{IC}_{\mathcal O}(\mathcal E)$ to $\mathrm{IC}_{\mathfrak g^{rs}} (\mathcal M_{\chi})$, where $\mathcal M_{\chi}$ is the local system on $\mathfrak g^{rs}$ associated to $\chi$.

A key ingredient is the following property (\cite[Theorem 1.1]{PreSom25}):
\[
	A_{(\mathcal O, \mathcal E)} \not=0 \text{ implies that } (\mathcal O, \mathcal E) \text{ corresponds to }  \chi \text{ for some } \chi \in \mathrm{Irr}(W).
\]
Denote by $\Theta_{sp}$ the set of pairs $(\mathcal O, \mathcal E)\in \Theta$ lying in the image of the Springer correspondence.
We use the Springer convention specified in
Remark~\ref{rmk_convention_Springer_corre} below, in which the zero orbit
corresponds to the trivial representation.

\begin{theorem}[{\cite[Theorem 5.1, Proposition 5.2]{PreSom25}}] \label{thm PS} Let $H \in \mathcal Hess$ and $I=H^{\perp}$. Then
	\begin{align}
		R\mu_{I*}\underline{\mathbb C}_{G\times^BI}[N_I] &\simeq \bigoplus_{ (\mathcal O, \mathcal E) \in \Theta_{sp}} \mathrm{IC}_{\mathcal O}(\mathcal E) \otimes A_{(\mathcal O, \mathcal E)}, \label{e dec I} \\
		R\mu_{H*}\underline{\mathbb C}_{G\times^BH}[N_H] &\simeq \bigoplus_{\chi \in \mathrm{Irr}(W) } \mathrm{IC}_{\mathfrak g^{rs}}(\mathcal M_{\chi}) \otimes V_{(\mathfrak g^{rs}, \mathcal M_{\chi})} \label{e dec H}
	\end{align}
	in the $G$-equivariant derived categories of constructible sheaves on $\mathcal N$ and $\mathfrak g$ respectively.
	When $\chi \in \mathrm{Irr}(W)$ corresponds to $(\mathcal O, \mathcal E)$ via the Springer correspondence,   $A_{(\mathcal O, \mathcal E)} $ is isomorphic to  $V_{(\mathfrak g^{rs}, \mathcal M_{\chi})}$ as a graded vector space so that we have
	\[
	f^H_{\chi}(q)=q^{\dim (H/\mathfrak b)/2}p_{A_{(\mathcal O, \mathcal E)}}(q).
	\]
\end{theorem}

Theorem \ref{thm PS} transforms the computation of $f^H_{\chi}$ into the computation of $p_{A_{(\mathcal O,\mathcal E)}}$. In particular,  $f_{\chi}^H$ is nonzero only for $\chi$ corresponding to some pair $(\mathcal O, \mathcal E) $ with $\mathcal O \subset \overline{\mathcal O}_I$.   This restricts   the irreducible representations appearing in $\mathsf{P}_H$.
For $x\in\mathcal O_I$, the fiber $\mu_I^{-1}(x)$ is nonempty,
so its zeroth cohomology is nonzero. Restricting~\eqref{e dec I} to the open orbit $\mathcal O_I$ of the image therefore shows that at least one summand has support $\overline{\mathcal O_I}$. By Theorem~\ref{thm PS}, the corresponding irreducible character occurs in $\mathsf P_H(q)$.

\begin{lemma}\label{lem_distinct_orbits_independent}
	Let $H_1,\ldots,H_r$ be Hessenberg spaces, and put $I_j=H_j^\perp$ for $j=1,\dots,r$.
	If the associated nilpotent orbits $\mathcal O_{I_1},\ldots,\mathcal O_{I_r}$
	are pairwise distinct, then the graded $W$-characters
	$\mathsf P_{H_1}(q),\ldots,\mathsf P_{H_r}(q)$ are linearly
	independent over $\mathbb Q(q)$.
\end{lemma}
\begin{proof}
	Suppose to the contrary that there is a nontrivial relation
	\[
	\sum_{a=1}^r c_a(q)\mathsf P_{H_a}(q)=0,
	\qquad c_a(q)\in\mathbb Q(q).
	\]
	Choose an index $a$ such that $c_a(q)\ne0$ and $\mathcal O_{I_a}$ is maximal with respect to the order given by the closure among the orbits with nonzero coefficients.
	Let $\chi$ be an irreducible character in $\mathsf P_{H_a}(q)$ whose Springer pair has orbit $\mathcal O_{I_a}$.
	If $\chi$ also occurred in $\mathsf P_{H_b}(q)$ for some $b\neq a$ with $c_b(q)\ne0$, then $\mathcal O_{I_a}\subseteq\overline{\mathcal O}_{I_b}$ by Theorem~\ref{thm PS}.
	Since the orbits are distinct, this would contradict the maximality of $\mathcal O_{I_a}$. Hence, the result follows.
\end{proof}

By taking a stalk at $x \in \overline{\mathcal O}_{I} $  in \eqref{e dec I} and taking the multiplicity of $\phi \in \mathrm{Irr}(A(x))$, we obtain
a system of linear equations for the polynomials $p_{A_{(\mathcal O, \mathcal E)}}$.
The rows and columns of the coefficient matrix are indexed by $\Theta_I\colonequals \{(\mathcal O,\mathcal E)\in\Theta_{sp} \mid \mathcal O\subseteq\overline{\mathcal O}_I\}$, and its entries are
\[
K_{(\mathcal O,\mathcal E),(x,\phi)}(q)
=\sum_j (\phi:\mathcal H_x^j(\mathrm{IC}_{\mathcal O}(\mathcal E)))q^{j/2}.
\]
Here, the column index $(x,\phi)$ denotes the pair $(G\cdot x,\mathcal E_\phi)\in\Theta_I$, where $\mathcal E_\phi$ is the equivariant local system corresponding to $\phi$.
We write $(\phi:V)$ for the multiplicity of $\phi$ in an $A(x)$-representation $V$, and $\mathcal H_x^j$ for the $j$th stalk cohomology at $x$.
These functions, called \emph{Green functions}, contain information on the action of $W\times A(x)$ on the cohomology of the Springer fiber $\mathcal B_x$ (cf.~\cite[Section~4]{PreSom25}).

\subsection{Hessenberg spaces and nilpotent orbits in type $C$}  \label{subsec_Hess_var C}
We fix our conventions for Hessenberg spaces and functions in type $C_n$. We also consider the associated nilpotent orbits, introduce $L$-shaped abelian ideals, and recall the relevant Springer correspondence.

\subsubsection{Hessenberg spaces and functions}
We realize the set of positive roots in type $C_n$ as
\[
\Phi^+ = \{ e_i + e_j \}_{1 \leq i \leq j \leq n} \cup \{e_i - e_j \}_{1 \leq i < j \leq n}.
\]
Here, $\{e_1,\dots,e_n\}$ is
the standard basis of $\mathbb{R}^n$.  We take
the simple roots to be $\alpha_i=e_i-e_{i+1}$ for $i=1,\dots,n-1$ and
$\alpha_n=2e_n$.

\begin{figure}[!hbt]
	\begin{subfigure}[t]{0.45\textwidth}
		\centering
		{
			\pgfmathtruncatemacro{\n}{5}%
			\pgfmathtruncatemacro{\twoN}{2*\n}%
			\begin{tikzpicture}[x=4mm,y=4mm]
				
				\foreach[count=\i from 1] \ai in {1,2,1,3,1}{%
					\ifnum\ai>0
					\foreach \y in {1, ..., \ai}{%
						\filldraw[gray!20]  (\i-1, \twoN - \y -\i + 1) rectangle  (\i, \twoN - \y -\i) ;
					}%
					\fi
					\draw[thick] (\i-1, \i-1)--(\i,\i-1)--(\i,\i);
					
				}%
				
				\draw[step=1,black!40] (0,0) grid (\n,\twoN);
				\draw[thick] (0,0) rectangle (\n,\twoN);		
				
				\foreach[count=\i from 1] \ai in {1,2,1,3,1}{%
					\draw[thick] (\i-1, \i-1)--(\i,\i-1)--(\i,\i);
					\draw[thick] (\i-1, \twoN-\i+1)--(\i-1,\twoN-\i)--(\i, \twoN-\i);
				}
				\foreach \x/\y in {1/1, 2/2, 3/3, 4/4, 5/5, 6/\bar{5}, 7/\bar{4}, 8/\bar{3}, 9/\bar{2}, 10/\bar{1}}{
					\node[left] at (0, \twoN-\x+0.5) {\small $\y$};
				}
				\foreach \x in {1,2,3,4,5}{
					\node[above] at (\x-0.5, \twoN) {\small $\x$};
				}
			\end{tikzpicture}%
		}
		\caption{Diagram for $H$}\label{fig_example_H_C}
	\end{subfigure}
	\begin{subfigure}[t]{0.45\textwidth}
		\centering
		{	\pgfmathtruncatemacro{\n}{10}%
			\pgfmathtruncatemacro{\twoN}{10}%
			\begin{tikzpicture}[x=4mm,y=4mm]
				\foreach[count=\i from 1] \ai in {1,2,1,3,2,1,2,1,1,0}{%
					\filldraw[gray!20]  (\i-1, \n) rectangle  (\i, \n-\ai-\i) ;
				}%
				
				\draw[step=1,black!40] (0,0) grid (\n,\n);
				\draw[thick] (0,0) rectangle (\n,\n);		
				
				\draw[dashed] (0,0) -- (\n, \n);
				\draw (0, \twoN) -- (\twoN, 0);
				
				\foreach \x/\y in {1/1, 2/2, 3/3, 4/4, 5/5, 6/\bar{5}, 7/\bar{4}, 8/\bar{3}, 9/\bar{2}, 10/\bar{1}}{
					\node[left] at (0, \twoN-\x+0.5) {\small $\y$};
					\node[above] at (\x -0.5, \twoN) {\small $\y$};
				}
			\end{tikzpicture}%
		}
		\caption{Diagram for $\widetilde{H}$} \label{fig_example_H_A}
	\end{subfigure}
	\caption{Diagrams for $H$ and $\widetilde{H}$  in Examples~\ref{example_H_C5} and~\ref{example_H_C5_lifting}}\label{fig_examples_H_and_lift}
\end{figure}
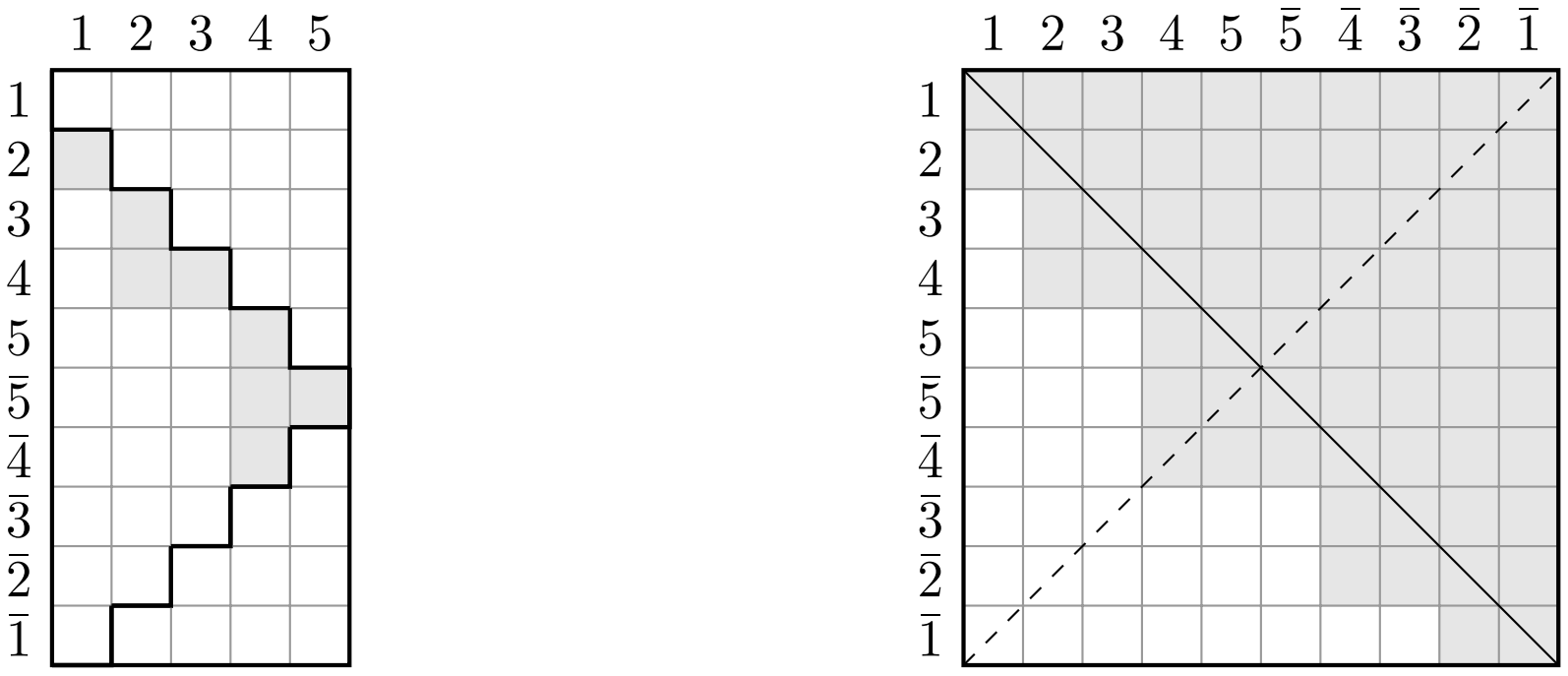

We identify the Weyl group $W=W(C_n)$ with the signed permutation group, and we use the total order $1 < 2 < \dots < n < \bar{n} < \dots < \bar{2} < \bar{1}$.
Moreover, for $1 \leq i \leq n$, we set $\bar{i}\colonequals 2n-i+1$, $\bar{\bar{i}} = i$, and $e_{\bar{i}} = -e_i$. With this convention, we can also write $\Phi^+ = \{e_i - e_j\}_{1 \leq i < j \leq 2n+1-i, 1 \leq i \leq n}$.
With this convention in mind, we   draw a Hessenberg space on a $2n \times n$ grid. Indeed, each position in $\{(j,i) \mid i < j \leq 2n-i+1, 1 \leq i \leq n\}$ (with matrix-style indexing) corresponds to the positive root $e_i - e_j$. See Figure~\ref{fig_example_H_C}.

We remark that this is compatible with the embedding of   $\mathfrak g=\mathfrak{sp}(2n)$ as a subalgebra of  $\widetilde{\mathfrak g}=\mathfrak{gl}(2n)$ consisting of all matrices
\[
\renewcommand{\arraystretch}{1.4}
\left(\begin{array}{c|c} X_{11} & X_{12} \\ \hline X_{21} & X_{22} \end{array} \right)
\]
such that
\begin{equation}\label{e sp1}
	\renewcommand{\arraystretch}{1.4}	
	\left(\begin{array}{c|c} X_{11} & 0 \\ \hline 0 & X_{22} \end{array} \right) \text{ is skew-symmetric}
	~\text{ and }~
	\left(\begin{array}{c|c} 0 & X_{12} \\ \hline X_{21} & 0 \end{array} \right) \text{ is symmetric}
\end{equation}    with respect to the antidiagonal.

Given a Hessenberg space $H$ of type $C_n$, define its \emph{type $A$ lift} $\widetilde H\subset\mathfrak{gl}(2n)$ by imposing the same prescribed zero entries as in $H$, without the symmetry conditions in \eqref{e sp1}.
Equivalently,
\[
\widetilde H = \{A\in\mathfrak{gl}(2n)\mid A_{j,i}=0\text{ whenever }X_{j,i}=0\text{ for every }X = (X_{j,i})\in H\}.
\]	
\begin{example}\label{example_H_C5}
	Let $\Phi_H^+ =\{\alpha_1, \alpha_2, \alpha_3, \alpha_4, \alpha_5, \alpha_2 + \alpha_3, \alpha_4 + \alpha_5, 2\alpha_4 + \alpha_5\}$.
	Then the roots in \(\Phi_H^+\) can be written in terms of the simple roots and the standard basis vectors as follows:
	\[
	\Phi_H^+ =
	\begin{array}{lllll}
		\alpha_1 \\
		& \alpha_2 \\
		& \alpha_2 + \alpha_3 & \alpha_3 \\
		&&& \alpha_4 \\
		&&& \alpha_4 + \alpha_5 & \alpha_5 \\
		&&& 2\alpha_4 + \alpha_5
	\end{array}
	=
	\begin{array}{lllll}
		e_1 - e_2 \\
		& e_2 - e_3 \\
		& e_2 - e_4 & e_3 - e_4 \\
		&&& e_4 - e_5\\
		&&& e_4 + e_5 & 2e_5 \\
		&&& 2e_4
	\end{array}
	\]
	Using the convention $e_{\bar{i}} = - e_i$, we have
	\[
	2e_5 = e_5 - (-e_5) = e_5 - e_{\bar{5}}; \quad e_4 + e_5 = e_4 - (-e_5) = e_4 - e_{\bar{5}}; \quad
	2e_4 = e_4 - (-e_4) = e_4 - e_{\bar{4}}.
	\]
	Accordingly, we obtain the diagram in Figure~\ref{fig_example_H_C} by coloring the corresponding positions.
	
	Its lift $\widetilde H\subset\mathfrak{gl}(10)$ consists of matrices $A$ satisfying $A_{j,i}=0$ whenever the corresponding box in Figure~\ref{fig_example_H_A} is uncolored.
\end{example}

\begin{definition}
	For a Hessenberg space $H$ in type $C_n$ with $I = H^{\perp}$, define the \emph{index} by
	\begin{equation}\label{eq_def_index}
		\ind(H) = \ind(I) \colonequals
		\max \left( \{i \in [n] \mid 2 e_i \in \Phi_I^+ \} \cup \{0\} \right).
	\end{equation}
\end{definition}
Thus the index is the last column of the diagram of $H$ that is not full. All columns strictly after the index are full.

For a Hessenberg space in type $C_n$ of index $j$, by counting colored boxes in each column of the diagram of $H$, we associate a function $h = h_H \colon [j] \to [2n]$.
\begin{definition}\label{def_short_hessenberg}
	Let $0 \leq j \leq n$. A \emph{Hessenberg function in type $C_n$} of index $j$ is a weakly increasing function $h \colon [j] \to [2n]$ satisfying $i \leq h(i) \leq 2n-i$ for $1 \leq i \leq j$.
	We write $h = (h(1),\dots,h(j))$. The corresponding Hessenberg space $H_h$ is determined by
	\[
	\Phi_{H_h}^+ = \{e_i - e_a \mid 1 \leq i \leq j, i < a \leq h(i)\}
	\cup \{e_i - e_a \mid j < i \leq n, i < a \leq 2n+1-i\}.
	\]
	For $j=0$, the function is empty and $H_h = \mathfrak g$. We write $\ind(h)=j$.
\end{definition}
Note that our convention is obtained from the type $C_n$ convention in~\cite[Section~10.4]{AHMMS20} by retaining only the first $j$ values, where $j$ is the index.
The omitted entries are $2n+1-i$ for $j<i\le n$.

There is a bijection between type $C_n$ Hessenberg spaces and the Hessenberg
functions.
If $H$ has index $j$, its function $h = h_H \colon [j] \to [2n]$ is given by
\[
h(i) = i + \#\{a\mid i<a\le 2n+1-i,\ e_i-e_a\in\Phi_H^+\}
\qquad(1\le i\le j).
\]

For a type $C_n$ Hessenberg function $h$, we denote by
$\widetilde h \colon [2n]\to[2n]$ the type $A_{2n-1}$ Hessenberg function of the lift $\widetilde H$ of $H=H_h$.

\begin{example}\label{example_H_C5_lifting}
	Let $H$ be the Hessenberg space in type $C_5$ considered in Example~\ref{example_H_C5}. Then the corresponding Hessenberg function $h $ is given by $(2,4,4)$ with index $3$. The corresponding Hessenberg function $\widetilde{h}$ in type $A$ is given by $(2,4,4,7,7,7,9,9,10,10)$. See Figure~\ref{fig_examples_H_and_lift}.
\end{example}

\subsubsection{Nilpotent orbits}\label{subsec_nil_orbits}
When $\mathfrak g$ is of type $A_{n}$, nilpotent orbits in $\mathfrak g$ are parameterized by the set of partitions of $n+1$.
When $\mathfrak g$ is of type $C_n$, nilpotent orbits in $\mathfrak g$
are parameterized by the set of symplectic partitions $\lambda$ of $2n$. Here, a partition is \emph{symplectic} if every odd part of~$\lambda$ appears an even number of times (see \cite[Section~5.1]{ColMcG93}).
For each such partition $\lambda$, let $\mathcal O_\lambda$
denote the nilpotent orbit of Jordan type $\lambda$.
For $I\in\Id$, let $\lambda_I$ be the partition corresponding
to its associated orbit $\mathcal O_I$, so that
$\mathcal O_I=\mathcal O_{\lambda_I}$.
Equivalently, $\lambda_I$ is the Jordan type of a generic
element of $I$.
We recall from \cite{Ger61,FenSom21} how to compute $\lambda_I$ in types $A$ and $C$.

Suppose first that $\mathfrak g$ is of type $A_n$. For $I\in\Id$, construct disjoint increasing sequences $S_1,\dots,S_k$ partitioning $[n+1]$ as follows.
Start with $R=[n+1]$. Each sequence begins with $\min R$. If its current last entry is $i$, append the smallest $m\in R$ such that $e_i-e_m\in\Phi_I^+$, if such an $m$ exists.
Otherwise, end the sequence, remove all its entries from $R$, and repeat until $R$ is empty.
Gerstenhaber's theorem gives $\lambda_I=(|S_1|,\dots,|S_k|)$ (see~\cite[Chapter~I, Section~1, Theorem~1]{Ger61} and~\cite[Section~6.1]{FenSom21}).

\begin{figure}[hbt!]
	\centering
	\begin{tikzpicture}[x=4mm,y=4mm]
		\pgfmathtruncatemacro{\twoN}{8}%
		\foreach[count=\i from 1] \ai in {3,5,5,5,7,7,8,8}{%
			\filldraw[gray!20] (\i-1, \twoN-\ai) rectangle (\i, \twoN);
		}%
		
		\draw[step=1,black!40] (0,0) grid (\twoN,\twoN);
		\draw[thick] (0,0) rectangle (\twoN,\twoN);		
		
		\draw[thick, red] (0.5, \twoN-0.5)--(0.5,\twoN-0.5-3) node[at start, above] {$1$}
		--(3.5,\twoN-3.5)--(3.5,\twoN-5.5) node[at start,above] {$4$}
		--(5.5,\twoN-5.5)--(5.5,0.5) node[at start, above] {$6$}
		--(\twoN-0.5,0.5) node [at end, above] {$8$};
		
		\draw[thick, blue] (1.5,\twoN-1.5) -- (1.5,1.5)node[at start, above] {$2$}
		--(6.5,1.5)
		node[at end, above] {$7$};
		
		\node[above, green!50!black] at (2.5, \twoN-2.5) {$3$};
		\node[above, purple] at (4.5, \twoN-4.5) {$5$};
		\draw[thick] (0,\twoN) -- (\twoN, 0);
		
	\end{tikzpicture}%
	\caption{The partition $\lambda_I$ associated to $h=(3,5,5,5,7,7,8,8)$ in Example~\ref{example_lambda_I}}
	\label{fig char seq}
\end{figure}
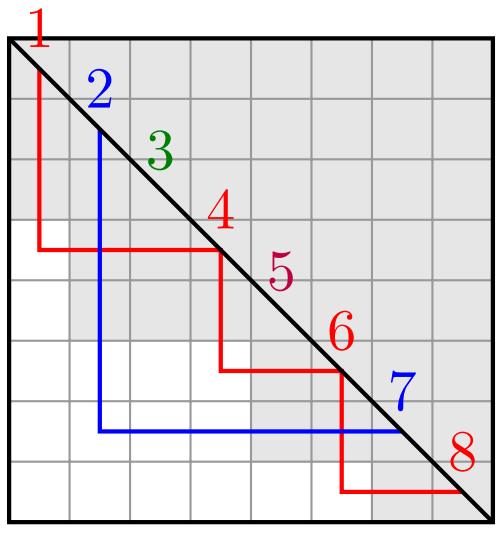

\begin{example} \label{example_lambda_I}
	Let $G$ be of type $A_7$, and let $h=(3,5,5,5,7,7,8,8)$.
	For $I=H_h^\perp$, the algorithm gives  $S_1=(1,4,6,8)$, $S_2=(2,7)$, $S_3=(3)$, and $S_4=(5)$.
	Thus $\lambda_I=(4,2,1,1)$ (see Figure~\ref{fig char seq}).
\end{example}

Now let $\mathfrak g$ be of type $C_n$, and put $H=I^\perp$.
Let $\widetilde H\subset\mathfrak{gl}(2n)$ be the lift of $H$, and set $\widetilde I=\widetilde H^\perp$.
Apply the type $A$ algorithm to $\widetilde I$, and write $\lambda_{\widetilde I}=(k_1,\dots,k_r)$.
For a partition $\lambda=(k_1,\dots,k_r)$ of even size, let $\lambda'$ denote its \emph{$C$-collapse}, namely the greatest symplectic partition in the dominance order satisfying $\lambda'\le_{\mathrm{dom}}\lambda$
\cite[Lemma~6.3.3]{ColMcG93}.
Here, for partitions $\mu$ and $\lambda$ of the same size,
write $\mu\le_{\mathrm{dom}}\lambda$, called the \emph{dominance order}, if
\[
\sum_{i=1}^s\mu_i\le\sum_{i=1}^s\lambda_i
\qquad\text{for all }s\ge1,
\]
where missing parts are taken to be zero.
The $C$-collapse $\lambda'$ can be computed recursively as follows
\cite[Chapter~II, Section~3, Proposition~5]{Ger61}.
\begin{itemize}
	\item Set $()'=()$ and $(k_1)'=(k_1)$.
	\item For $r\ge2$, set
	\[
	(k_1,\dots, k_r)'=
	\begin{cases}
		(k_1) \oplus (k_2, \dots, k_r)' & \text{ if } k_1 \text{ is even};\\
		(k_1,k_2) \oplus (k_3, \dots,k_r)' & \text{ if } k_1=k_2 ;\\
		(k_1-1)\oplus (k_2+1, k_3,\dots, k_r)' & \text{ if } k_1>k_2 \text{ and } k_1 \text{ is odd.}
	\end{cases}
	\]
\end{itemize}
Here $\oplus$ combines the parts of two partitions.

\begin{proposition}
	[{\cite[Theorem 1 of Chapter 1 and Chapter 2 in p. 537 and p. 561]{Ger61} }]\label{thm Gersten}  
	Let $\mathfrak g$ be of type $C_n$ and let $I\in\Id$.
	Then $\lambda_I = (\lambda_{\widetilde I})'$, that is, $\mathcal O_{I} = \mathcal O_{(\lambda_{\widetilde I})'}$.
\end{proposition}

\begin{example}
	Let $\mathfrak g$ be of type $C_6$, and let $h\colon [3]\to[12]$ be given by $h=(4,4,6)$.
	Its lift has Hessenberg function $\widetilde h=(4,4,6,9,9,9,10,10,12,12,12,12)$.
	The type $A$ algorithm gives $\lambda_{\widetilde I}=(3,3,3,1,1,1)$, whose $C$-collapse is $(3,3,2,2,1,1)$. Hence $\lambda_I=(3,3,2,2,1,1)$.	
\end{example}

\subsubsection{Abelian ideals in type $C$}
\begin{lemma}\label{lem_short_abelian}
	Let $h \colon [j]\to[2n]$ be a type $C_n$ Hessenberg function of index $j$, and put $I_h=H_h^\perp$.
	Then $I_h$ is abelian if and only if $j=0$ or $h(1)\ge n$.
\end{lemma}
\begin{proof}
	The case $j=0$ is immediate since $I_h=0$.
	Suppose that $j>0$.
	If $h(1)\ge n$, then $h(p)\ge n$ for all $p\in[j]$.
	Taking the complement of $\Phi_{H_h}^+$ in $\Phi^+$ and using $e_{\bar i} = - e_i $ gives
	\[
	\Phi_{I_h}^+ = \{ e_p + e_q \mid 1 \leq p \leq j, p \leq q \leq 2n - h(p)\}.
	\]
	The sum of two roots in this set is not a root, so we get $[I_h, I_h]=0$.
	
	Conversely, if $h(1)<n$, set $k=h(1)+1$. Then $\beta =  e_1-e_k\in\Phi_{I_h}^+$. Since $\Phi_{I_h}^+$ is an upper order ideal,
	$\gamma = \beta + 2e_k = e_1 + e_k$ also belongs to $\Phi_{I_h}^+$. Moreover, $\gamma + \beta = 2e_1$.
	Therefore,
	\[
	0 \neq [\mathfrak g_\beta, \mathfrak g_\gamma] = \mathfrak g_{2e_1} \subset[I_h, I_h].
	\]
	Hence $I_h$ is not abelian.
\end{proof}

\begin{lemma}\label{lemma_abelian_starts_at_most_2}
	Let $H$ be a Hessenberg space in type $C_n$ and put $I = H^{\perp}$.
	If $H$ is abelian, every part of $\lambda_I$ is at most $2$.
\end{lemma}
\begin{proof}
	Let $\widetilde{H}$ be the lift of $H$ and $\widetilde{I} = \widetilde{H}^{\perp}$.
	We denote by $S_1,\dots,S_k$ the disjoint increasing sequences of $\widetilde{I}$ constructed in Section~\ref{subsec_nil_orbits}.
	
	By Lemma~\ref{lem_short_abelian}, the roots of $I$ are
	of the form $e_p+e_q$ with $1\le p\le q\le n$.
	Hence
	\[
	\Phi_{\widetilde I}^+
	\subset
	\{e_a-e_b\mid 1\le a\le n<b\le 2n\}.
	\]
	Thus $e_a-e_b$ and $e_b-e_c$ cannot both belong to
	$\Phi_{\widetilde I}^+$.
	Hence each sequence $S_a$ has length at most $2$,
	so every part of $\lambda_{\widetilde I}$ is at most $2$.
	Since $\lambda_{\widetilde I}$ is a partition of $2n$,
	the multiplicity of $1$ is even.
	It is therefore already symplectic, and
	Proposition~\ref{thm Gersten} gives
	$\lambda_I=\lambda_{\widetilde I}$.
\end{proof}

\begin{definition}\label{def_L_shaped}
	For $0 \leq j \leq n$ and $0\leq k\leq n-j$, define a Hessenberg function $h_{j,k}$ of index $j$ by
	\[
	h_{j,k}(i)=2n - (j+k) \qquad (1\leq i\leq j).
	\]
	Let $H_{j,k}$ and $I_{j,k}=H_{j,k}^{\perp}$ be the corresponding
	Hessenberg space and ideal. We call them \emph{L-shaped}.
	When $k=0$, we call them \emph{horizontal}.
	For $j=0$, we have $H_{0,k}=\mathfrak g$ and $I_{0,k}=0$.
\end{definition}

\begin{figure}[hbt]
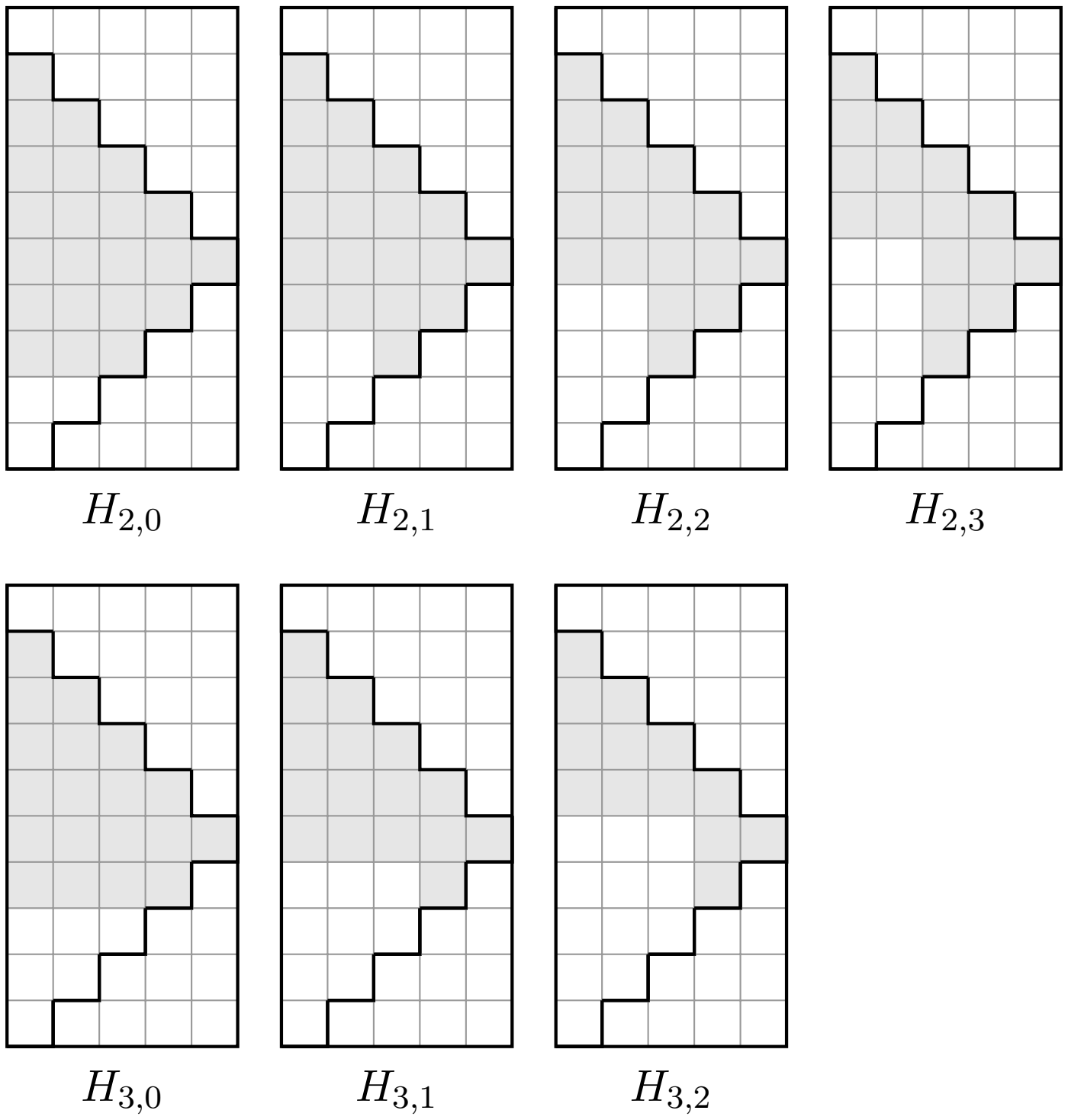

	\begin{tabular}{ccccc}
		\Cdiagram{5}{7,6,5,3,1}
		& \Cdiagram{5}{6,5,5,3,1}
		& \Cdiagram{5}{5,4,5,3,1} & \Cdiagram{5}{4,3,5,3,1}\\
		$H_{2,0}$ & $H_{2,1}$ & $H_{2,2}$ & $H_{2,3}$\\[1em]
		\Cdiagram{5}{6,5,4,3,1}
		& \Cdiagram{5}{5,4,3,3,1}
		& \Cdiagram{5}{4,3,2,3,1} \\
		$H_{3,0}$ & $H_{3,1}$ & $H_{3,2}$
	\end{tabular}
	\caption{$L$-shaped Hessenberg spaces $H_{j,k}$ for $n=5$ and $j=2,3$}\label{fig_L-shaped_examples}
\end{figure}

For $n=5$ and $j=2, 3$, we draw the $L$-shaped Hessenberg spaces in Figure~\ref{fig_L-shaped_examples}. Since their complements resemble the letter $L$, we call them $L$-shaped.

\begin{lemma}\label{l_lambda_Ijk}
	Let $G$ be of type $C_n$.
	For $0 \leq j\leq n$ and $0 \leq k \leq \min \{j, n-j\}$,
	let $I_{j,k}$ be the $L$-shaped ideal. Then we have
	\[
	\lambda_{I_{j,k}} = 2^{j+k} 1^{2n-2(j+k)}.
	\]
	Accordingly,
	\[
	\{ \lambda_{I_{j,k}} \mid 0 \leq k \leq \min \{j, n-j\}\}
	= \{ 2^p 1^{2n-2p} \mid j \leq p \leq \min \{2j,n\}\}.
	\]
\end{lemma}
\begin{proof}
	The case $j=0$ is immediate, since then $k=0$ and $I_{0,0}=0$.
	Considering the root set of $I_{j,k}$, we obtain
	\[
	\begin{split}
		\Phi_{\widetilde{I}_{j,k}}^+
		&= \{ e_p - e_q \mid 1 \leq p \leq j, 2n-(j+k) < q \leq 2n \} \\
		& \qquad \cup
		\{ e_p - e_q \mid j+1 \leq p \leq j+k, 2n-j < q \leq 2n \}.
	\end{split}
	\]
	Denote by $S_1,\dots,S_{\ell}$ the disjoint increasing sequences of $\widetilde I_{j,k}$ constructed in Section~\ref{subsec_nil_orbits}.
	For $1 \leq i \leq j$, the algorithm produces $S_i = (i, 2n-(j+k)+i)$.
	Since $k \leq j$, the next $k$ sequences are $S_{j+s} = (j+s, 2n-k+s)$ for $1 \leq s \leq k$. All remaining sequences are singletons.
	Hence $\lambda_{\widetilde I_{j,k}}=2^{j+k}1^{2n-2(j+k)}$.
	This partition is already symplectic, so Proposition~\ref{thm Gersten} gives the same partition for $I_{j,k}$.
\end{proof}

\subsubsection{Square-zero ideals}\label{subsec_square_zero_L_shapes}

We call a Hessenberg space $H$ \emph{square-zero} if every element of $I=H^\perp$ has square zero. This condition is weaker than the condition that $I$ be abelian.

\begin{lemma}\label{lem_square_zero_criterion}
	Let $h=(h(1),\ldots,h(j))$ be a type $C_n$ Hessenberg function of
	index $j$, and put $I_h=H_h^\perp$. The following conditions are
	equivalent:
	\begin{enumerate}
		\item Every $x\in I_h$ satisfies $x^2=0$.
		\item $\lambda_{I_h}=2^a 1^{2n-2a}$ for some $0\leq a \leq n$.
		\item Either $j\le1$, or $j\ge2$ and $h(1)+h(2)\ge2n$.
	\end{enumerate}
\end{lemma}
\begin{proof}
	The set $\mathcal N_2=\{x\in\mathfrak g \mid  x^2=0\}$ is closed and $G$-stable. Since
	$G\cdot I_h=\overline{\mathcal O}_{I_h}$, the inclusion
	$I_h\subseteq\mathcal N_2$ is equivalent to
	$\mathcal O_{I_h}\subseteq\mathcal N_2$. The latter condition says
	precisely that all parts of $\lambda_{I_h}$ are at most two.
	Indeed, for $x\in\mathcal O_{\lambda_{I_h}}$, there exists
	$P\in\mathrm{GL}_{2n}(\mathbb C)$ such that
	\[
	P^{-1}xP=\bigoplus_s J_{\lambda_{I_h}(s)}(0),
	\qquad
	P^{-1}x^2P=\bigoplus_s (J_{\lambda_{I_h}(s)}(0))^2.
	\]
	A nilpotent Jordan block $J_m(0)$ has square zero if and only if
	$m\le2$. This is because for $m\ge3$, its square has a nonzero $(1,3)$-entry.
	This proves (1)$\Longleftrightarrow$(2).
	
	We now prove the equivalence of (2) and (3).
	If $j=0$ or $h(1)\ge n$, then both conditions hold by
	Lemmas~\ref{lem_short_abelian} and~\ref{lemma_abelian_starts_at_most_2}.
	Thus we may assume that $j\ge1$ and $h(1)<n$.

	Let $\widetilde h$ be the type $A$ lift of $h$, and denote by
	$S_1,\ldots,S_\ell$ the disjoint increasing sequences of
	$\widetilde I_h$ constructed in Section~\ref{subsec_nil_orbits}.
	Put $b=h(1)+1$, so that $b\le n<\bar b$.
	By antidiagonal symmetry, $\bar b$ is the largest index $p$
	such that $\widetilde h(p)<2n$.
	Hence $S_1$ begins with $(1,b,c)$, where
	$c=\widetilde h(b)+1$.
	By the same symmetry, we have
	\[
	c=2n
	\quad\iff\quad
	\widetilde h(2)\ge\bar b
	\quad\iff\quad
	\textup{(3)}.
	\]
	Here $\widetilde h(2)=h(2)$ if $j\ge2$, while
	$\widetilde h(2)\ge\bar2\ge\bar b$ if $j=1$.
	
	Suppose first that $c=2n$.
	Then $S_1=(1,b,2n)$.
	The second entry of each remaining sequence, if it exists,
	is strictly greater than $\bar b$, so all remaining sequences
	have length at most two.
	Considering the $C$-collapse, \textup{(2)} holds.
	
	Suppose next that $c<2n$.
	If $c\le\bar b$, then $\widetilde h(c)<2n$,
	so $|S_1|\ge4$.
	Otherwise, $S_1=(1,b,c)$ and $b>2$ since
	$\widetilde h(2)<\bar b\le\widetilde h(b)$.
	Thus $S_2$ begins with $(2,d)$ for some $d\le\bar b$,
	as $\bar b$ is still available.
	Since $\widetilde h(d)<2n$ and $2n\notin S_1$,
	we have $|S_2|\ge3$.
	In either case, the $C$-collapse of $\lambda_{\widetilde I_h}$
	has a part of size at least three.
	Thus \textup{(2)} fails by Proposition~\ref{thm Gersten}.
	This proves the equivalence of \textup{(2)} and \textup{(3)}.
\end{proof}

\subsubsection{Springer correspondence}
\label{subsec_Springer_corresp}
The Springer correspondence gives an injective map from  \(\Irr(W)\) to the set of pairs \((\mathcal{O}, \mathcal{E})\), where \(\mathcal{O}\) is a nilpotent orbit and \(\mathcal{E}\) is an irreducible \(G\)-equivariant local system on \(\mathcal{O}\) (see \cite[Section~13]{Car93}, \cite{Shoji_Springer}, \cite{Lusztig_intersection}, and \cite[Section~1]{PreSom25}).
We use the convention in which the zero orbit with the trivial
local system corresponds to the trivial representation of $W$.
For our study of abelian Hessenberg spaces, we record below the
correspondence for orbits of the form
$\mathcal O_{2^a1^{2n-2a}}$ with $0\le a\le n$.

The irreducible characters of $W=W(C_n)$, denoted by \(\Irr(W)\), are indexed by bipartitions of $n$. Nilpotent orbits in \(\mathfrak{sp}(2n)\) are indexed by the symplectic partitions \(\lambda\) of \(2n\) (see Section~\ref{subsec_nil_orbits}).
Furthermore, only pairs of the form $(\mathcal O_{2^a1^{2n-2a}}, \mathcal E)$ are relevant (see Lemma~\ref{lemma_abelian_starts_at_most_2}).

Let $\omega$ be the symplectic form on $\mathbb C^{2n}$. For $x  \in \mathcal O_{2^a 1^{2n-2a}}$, where $1 \leq a \leq n$, define a symmetric bilinear form
$\mathsf{q}_x$ on $\mathrm{Im}\, x $ by \begin{equation} \label{e qx}
	\mathsf{q}_x(xv,xw)\colonequals \omega(v, xw)
\end{equation}
for $v,w \in \mathbb C^{2n}$.
It is well-defined and nondegenerate because $\mathrm{Im}\, x  \subset \mathrm{Ker}\, x  = (\mathrm{Im}\, x )^{\perp}$.  The component group $A(x)$ is given by  $\operatorname{O}(\mathsf{q}_x)/(\operatorname{SO}(\mathsf{q}_x)\cdot \{\pm 1\})$, where $\operatorname{O}(\mathsf{q}_x)$ is the orthogonal group associated with $\mathsf{q}_x$.  In particular, $A(x)$ is $\mathbb Z/2\mathbb Z$ if $a$ is even and is trivial if $a$ is odd (cf. \cite[Corollary~6.1.6]{ColMcG93}).

We write \(\phi_0\) for the trivial character of \(A(x)\).
When \(a\) is positive and even, we denote by \(\phi_1\) the unique nontrivial character of \(A(x)\).
For the pairs $(\mathcal O_{2^a1^{2n-2a}}, \mathcal E)$, the Springer correspondence is given as follows.

\begin{proposition}[{\cite[Section~13.3]{Car93}}]\label{prop_Springer_correspondence}
	Let $\mathfrak g$ be of type $C_n$ and let $0\le a\le n$.
	Under the Springer correspondence, the pair $(\mathcal O_{2^a 1^{2n-2a}}, \mathcal E)$ corresponds to the irreducible character of $W(C_n)$ of bipartition given as follows:
	\[
	\begin{aligned}
		(\mathcal O_{1^{2n}},\mathcal E_{\phi_0})
		&\longleftrightarrow ((n),\emptyset), && a=0,\\
		(\mathcal O_{2^a1^{2n-2a}},\mathcal E_{\phi_0})
		&\longleftrightarrow \left(\left(n-\frac{a}{2}\right), \left(\frac{a}{2}\right) \right), && a>0\text{ even},\\
		(\mathcal O_{2^a1^{2n-2a}},\mathcal E_{\phi_1})
		&\longleftrightarrow \left(\left(n-\frac{a}{2} ,  \frac{a}{2}\right), \emptyset\right), && a>0\text{ even},\\
		(\mathcal O_{2^a1^{2n-2a}},\mathcal E_{\phi_0})
		&\longleftrightarrow \left(\left(\frac{a-1}{2}\right), \left(n-\frac{a-1}{2}\right) \right), && a\text{ odd}.
	\end{aligned}
	\]
	Here, we identify the zero partition with the empty partition $\emptyset$.
\end{proposition}

\begin{remark}\label{rmk_convention_Springer_corre}
	Our Springer correspondence is obtained from the conventions in \cite[Section~13.3]{Car93}, \cite[Section~1]{PreSom25}, and
	\cite[Sections~2.5 and~4.2]{Kim18_total_Springer}
	by tensoring with the sign character.
	Thus a bipartition $(\mu,\xi)$ in our convention corresponds to
	$(\xi^t,\mu^t)$ in those conventions.
\end{remark}

\begin{example}
	For $n=5,6$, we display the irreducible characters of $W(C_n)$ corresponding to the pair $(\mathcal O_{2^a 1^{2n-2a}}, \mathcal E_{\phi})$ indexed by the bipartitions.
	\begin{itemize}
		\item For $n=5$, we have the following table:
		\begin{center}
			\begin{tabular}{c|cccccc}
				\toprule
				\diagbox{$\phi$}{$\lambda$} & $2^5$ & $2^4\,1^2$ & $2^3 \, 1^4$ & $2^2 \, 1^6$ & $2\,1^{8}$ & $1^{10}$ \\
				\midrule
				$\phi_0$ & $((2),(3))$ & $((3),(2))$ & $((1),(4))$ & $((4),(1))$ & $(\emptyset, (5))$ & $((5), \emptyset)$\\
				$\phi_1$ & & $((3,2),\emptyset)$ && $((4,1),\emptyset)$ && \\
				\bottomrule
			\end{tabular}
		\end{center}
		\item For $n=6$, we have the following table:
		\begin{center}
			\begin{tabular}{c|ccccccc}
				\toprule
				\diagbox{$\phi$}{$\lambda$} & $2^6$ & $2^5\,1^2$ & $2^4 \, 1^4$ & $2^3 \, 1^6$ & $2^2\,1^{8}$ & $2\,1^{10}$ & $1^{12}$ \\
				\midrule
				$\phi_0$ & $((3),(3))$ & $((2),(4))$ & $((4),(2))$ & $((1),(5))$ & $((5),(1))$ & $(\emptyset,(6))$ & $((6),\emptyset)$ \\
				$\phi_1$ & $((3,3),\emptyset)$ && $((4,2),\emptyset)$ && $((5,1),\emptyset)$\\
				\bottomrule
			\end{tabular}
		\end{center}
	\end{itemize}
\end{example}


\section{An algorithm for abelian Hessenberg spaces} \label{s algorithm}

In this section, we express the graded character associated with an abelian Hessenberg space as a linear combination of graded characters of $L$-shaped Hessenberg spaces.
In Section~\ref{sec_modular_law}, we recall the modular law of Precup and Sommers~\cite{PreSom25} and use Hessenberg functions to characterize modular triples in type~$C$.
In Section~\ref{subsec_expansions}, we give an algorithm based on this law for computing the expansion (Theorem~\ref{main_1_1}) and derive an explicit formula for its coefficients (Theorem~\ref{thm_coeff}).

\subsection{Modular law in type $C$}\label{sec_modular_law}
In this section, we recall the modular law from~\cite{PreSom25} and then interpret it pictorially in type~$C_n$.
For a simple root $\alpha \in \Delta$, let $P_{\alpha}$ be the minimal parabolic subgroup associated with $\alpha$ and containing $B$.

\begin{definition}[{\cite[Section~6]{PreSom25}}]\label{def_modular_triple}
	A triple $I_2 \subset I_1 \subset I_0$ of upper order ideals is called a \emph{modular triple} if there exist $\beta \in \Phi^+$ and $\alpha \in \Delta$ such that
	\begin{enumerate}
		\item $\langle \beta, \alpha^{\vee} \rangle = -1$;
		\item $I_0$ is $P_{\alpha}$-stable;
		\item $I_0 = I_1 \oplus \mathfrak{g}_{\beta}$ and $I_1 = I_2 \oplus \mathfrak{g}_{\alpha + \beta}$.
	\end{enumerate}
	A triple $H_2 \supset H_1 \supset H_0$ of Hessenberg spaces is a \emph{modular triple} if their complements $H_2^{\perp} \subset H_1^{\perp} \subset H_0^{\perp}$ form a modular triple.
\end{definition}
The second condition in Definition~\ref{def_modular_triple} is equivalent to saying that the set~$\Phi_{I_0}^+$ is invariant under the simple reflection $s_{\alpha} \in W$ associated with $\alpha$.

\begin{example}
	Assume that $G$ is of type $A$.
	Consider the triple of Hessenberg spaces $H_0, H_1,H_2$ given by
	$\Phi_{H_2^{\perp}}^+ = \{\alpha_1+\alpha_2+\alpha_3\}, \Phi_{H_1^{\perp}}^+ = \{\alpha_1+\alpha_2, \alpha_1+\alpha_2+\alpha_3\}, \Phi_{H_0^{\perp}}^+ = \{\alpha_1,\alpha_1+\alpha_2, \alpha_1+\alpha_2+\alpha_3\}$.
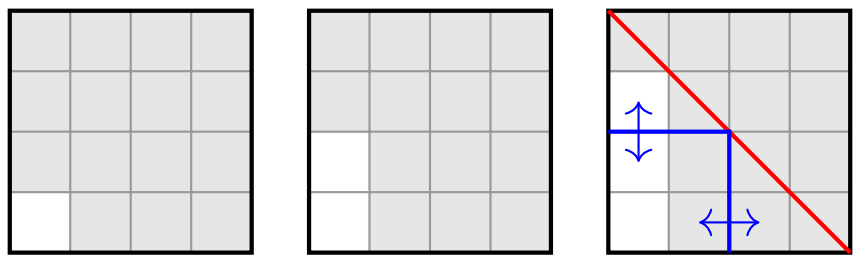
	\begin{center}
		\begin{tabular}{ccc}
			\Adiagram{4}{2,2,1,0}
			& \Adiagram{4}{1,2,1,0}
			& \begin{tikzpicture}[x=4mm,y=4mm]
				\foreach[count=\i from 1] \ai in {0,2,1,0}{%
					\filldraw[gray!20]  (\i-1, 4) rectangle  (\i, 4-\ai-\i) ;
				}%
				\draw[step=1,black!40] (0,0) grid (4,4);
				\draw[thick] (0,0) rectangle (4,4);		
				
				\draw[thick, red] (0,4)--(4,0);
				\draw[thick, blue] (0,2)--(2,2)--(2,0);
				\draw[blue, <->] (0.5, 1.5)--(0.5,2.5);
				\draw[blue, <->] (1.5, 0.5)--(2.5,0.5);	
				
			\end{tikzpicture} \\
			$H_2$ & $H_1$ & $H_0$
		\end{tabular}
	\end{center}	
	Take $\alpha = \alpha_2$. Since the simple reflection $s_{\alpha}$ interchanges the pairs of roots sharing the thick blue line as indicated by the arrows across, the Hessenberg space~$H_0$ is $P_{\alpha}$-stable. Moreover, taking $\beta = \alpha_1$, we have $\langle \beta, \alpha^{\vee}\rangle = -1$. Hence, the triple $H_2 \supset H_1 \supset H_0$ is a modular triple.
	As noted in~\cite[Section~6]{PreSom25}, the modular triples in type $A$ coincide with those introduced in~\cite{AN21} and~\cite{GP13modular}.
\end{example}

\begin{figure}
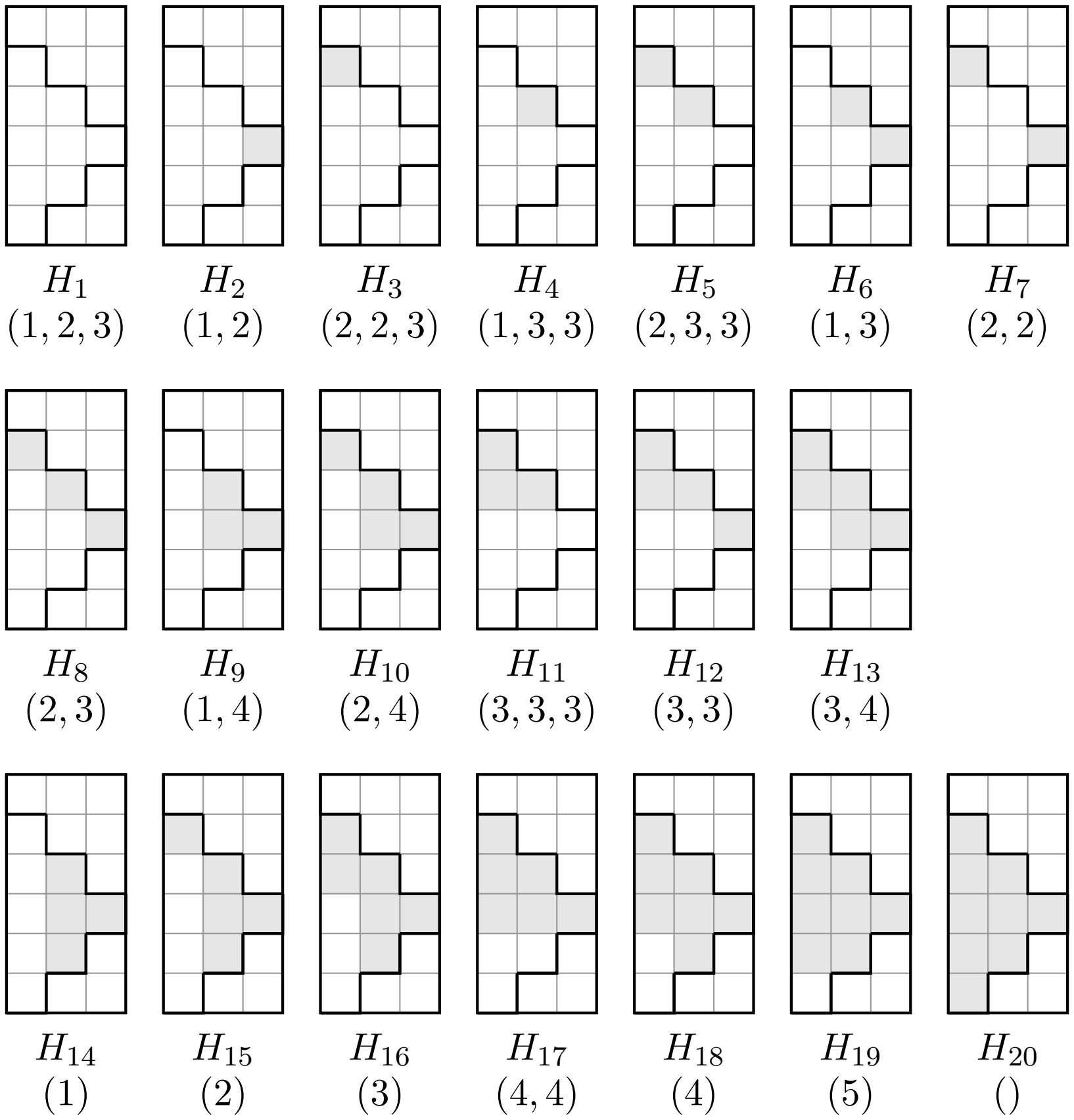

	\centering
	\begin{tabular}{ccccccc}
		\Cdiagram{3}{0,0,0} & \Cdiagram{3}{0,0,1} & \Cdiagram{3}{1,0,0} & \Cdiagram{3}{0,1,0} & \Cdiagram{3}{1,1,0}
		& \Cdiagram{3}{0,1,1} & \Cdiagram{3}{1,0,1} \\
		$H_1$ & $H_2$ & $H_3$ & $H_4$ & $H_5$ & $H_6$ & $H_7$ \\
		$(1,2,3)$ & $(1,2)$ & $(2,2,3)$ & $(1,3,3)$ &
		$(2,3,3)$ & $(1,3)$ & $(2,2)$\\[1em]
		\Cdiagram{3}{1,1,1} & \Cdiagram{3}{0,2,1} & \Cdiagram{3}{1,2,1} & \Cdiagram{3}{2,1,0} & \Cdiagram{3}{2,1,1} & \Cdiagram{3}{2,2,1}\\
		$H_8$ & $H_9$ & $H_{10}$ & $H_{11}$ & $H_{12}$ & $H_{13}$ \\
		$(2,3)$ & $(1,4)$ & $(2,4)$ & $(3,3,3)$ &
		$(3,3)$ & $(3,4)$\\[1em]
		\Cdiagram{3}{0,3,1} & \Cdiagram{3}{1,3,1} & \Cdiagram{3}{2,3,1} & \Cdiagram{3}{3,2,1} & \Cdiagram{3}{3,3,1} & \Cdiagram{3}{4,3,1} & \Cdiagram{3}{5,3,1} \\
		$H_{14}$ & $H_{15}$ & $H_{16}$ & $H_{17}$ & $H_{18}$ & $H_{19}$ & $H_{20}$ \\
		$(1)$ & $(2)$ & $(3)$ & $(4,4)$ & $(4)$ & $(5)$ & $()$
	\end{tabular}
	\caption{Hessenberg spaces and functions in type $C_3$}\label{fig_C3_H_list}
\end{figure}

\begin{example}\label{example_C3}
	When $G$ is of type  $C_3$, there are $20$ Hessenberg spaces, as shown in Figure~\ref{fig_C3_H_list}.
	Consider the Hessenberg spaces $H_{18}, H_{16}, H_{15}$. Take $\alpha = \alpha_3$ and $\beta = \alpha_1 +\alpha_2$.
	The root set $\Phi_{H_{15}^{\perp}}^+$ is invariant under $s_3$, and $\langle \beta, \alpha_3^{\vee} \rangle = -1$. Moreover,
	\[
	\Phi_{H_{16}}^+ = \Phi_{H_{15}}^+ \cup \{\beta\}, \quad
	\Phi_{H_{18}}^+ = \Phi_{H_{16}}^+ \cup \{\alpha_1+\alpha_2+\alpha_3\}.
	\]
	Thus this is a modular triple.
	
	Consider the Hessenberg spaces $H_{15} \supset H_{10} \supset H_{8}$. Then we obtain
	\[
	\Phi_{H_{15}}^+\setminus\Phi_{H_{10}}^+ =\{2\alpha_2+\alpha_3\},
	\quad \Phi_{H_{10}}^+\setminus\Phi_{H_8}^+ =\{\alpha_2+\alpha_3\}.
	\]
	However, since $\langle \alpha_2 + \alpha_3, \alpha_2^{\vee} \rangle = 2 - 2 = 0 \neq -1$, they do not form a modular triple. Indeed, $H_{8}$ is not $P_{\alpha_2}$-stable.
	In Table~\ref{table_C3_modular_triple}, we list the modular triples in type $C_3$ with respect to the numbering in Figure~\ref{fig_C3_H_list}.
\end{example}
\begin{table}
	\centering
	\begin{tabular}{c|ll || c| ll}
		\toprule
		Triple & $\alpha$ & $\beta$ & Triple & $\alpha$ & $\beta$ \\
		\midrule
		$(3,5,11)$ & $\alpha_1$ & $\alpha_2$ &	$(7, 8, 12)$ & $\alpha_1$ & $\alpha_2$ \\
		$(12, 13, 17)$ & $\alpha_1$ & $\alpha_2 + \alpha_3$ &&& \\
		\midrule
		$(4,5,11)$ & $\alpha_2$ & $\alpha_1$ & $(14, 15, 16)$ & $\alpha_2$ & $\alpha_1$ \\
		$(16, 18, 19)$ &$\alpha_2$ &$\alpha_1+\alpha_2+\alpha_3$  &&&  \\
		\midrule
		$(2,6,9)$ &$\alpha_3$& $\alpha_2$ & $(7,8,10)$ & $\alpha_3$ & $\alpha_2$\\
		$(10,13,17)$ & $\alpha_3$ & $\alpha_1 + \alpha_2$ & $(15, 16, 18)$ & $\alpha_3$ &  $\alpha_1+ \alpha_2$\\
		\bottomrule
	\end{tabular}
	\caption{Modular triples in type $C_3$}\label{table_C3_modular_triple}
\end{table}

Recall from~\eqref{eq_def_index} that the \emph{index} is the last nonfull column of the diagram, with index $0$ for~$\mathfrak g$.
For example, the spaces in Figure~\ref{fig_modular_law_H}(A) have index $2$, and those in Figure~\ref{fig_modular_law_H}(B) have index $5$.
Modular triples preserve this index.
\begin{lemma}\label{lemma_indices_are_preserved}
	Let $H_0, H_1, H_2$ be Hessenberg spaces in type $C$ forming a modular triple. Then we have
	\[
	\ind(H_0) = \ind(H_1) = \ind(H_2).
	\]
\end{lemma}
\begin{proof}
	In type $C$, a pair $\beta,\beta+\alpha$ with $\langle\beta,\alpha^\vee\rangle=-1$ consists of short roots. Hence a modular triple does not change the membership of any long root $2e_i$ in the lower order ideal. The result follows from the definition of the index.
\end{proof}

A modular triple can be used to compute the characters $\mathsf{P}_H(q) = \mathsf{P}_{X_H(s)}(q)$ of the cohomology of a regular semisimple Hessenberg variety $X_H(s)$.
\begin{theorem}[{\cite{AN21} for type $A$; \cite{PreSom25} for general type}]\label{thm_PS_modular}
	Let $H_2 \supset H_1 \supset H_0$ be Hessenberg spaces that form a modular triple. Then, we have
	\[
	(1+q) \mathsf{P}_{H_1}(q) = q\mathsf{P}_{H_0}(q) + \mathsf{P}_{H_2}(q).
	\]
\end{theorem}

As we saw in Example~\ref{example_C3}, not every triple of Hessenberg spaces satisfies the conditions required to be a modular triple. We now describe a pictorial way to check when a given triple is a modular triple.

\begin{figure}
	\begin{subfigure}[t]{0.45\textwidth}
		{\pgfmathtruncatemacro{\n}{6}%
			\pgfmathtruncatemacro{\twoN}{2*\n}%
			\begin{tikzpicture}[scale=1.5,x=4mm,y=4mm]
				
				\foreach \x/\y in {0/3, 1/3, 3/4, 3/5, 3/6, 3/7, 0/9, 1/9}{
					\filldraw[pattern color = gray!20, pattern = north east lines]  (\x, \y) rectangle  (\x + 1, \y + 1);
				}

				\draw[step=1,black!40] (0,0) grid (\n,\twoN);
				\draw[thick] (0,0) rectangle (\n,\twoN);		
				
				\foreach \i in {1,...,\n}{%
					\draw[thick] (\i-1, \twoN-\i+1)--(\i-1,\twoN-\i)--(\i, \twoN-\i);
					\draw[thick] (\i-1, \i-1)--(\i,\i-1)--(\i,\i);
					
				}%
				\foreach \x/\y in {1/1, 2/\vdots , 3/i, 4/i+1, 5/\vdots, 6/n, 7/\bar{n}, 8/\vdots, 9/\overline{i+1}, 10/\bar{i}, 11/\vdots, 12/\bar{1}}{
					\node[left] at (0, \twoN-\x+0.5) {\small $\y$};
				}
				\foreach \x/\y in {1/ 1, 2/ \cdots, 3/ i, 4/ i+1, 5/ \cdots, 6/ n}{
					\node[anchor=base] at (\x-0.5, \twoN+0.3) {\small $\y$};
				}
				
				\draw[very thick, blue] (0,3)--(3,3)--(3,9)--(0,9);
				
				\foreach \x in {1,2}{
					\draw[blue, <->] (\x - 0.5, 2.5)--(\x - 0.5,3.5);
					\draw[blue, <->] (\x - 0.5, 8.5)--(\x - 0.5,9.5);
				}
				
				\draw[dotted, thick] (0, \twoN)--(\n,\n)--(0,0);
				
				\foreach \y in {5,...,8}{
					\draw[blue, <->] (2.5, \y-0.5)--(3.5,\y-0.5);
				}
				\draw[blue, <->] (2.5,2.5)--(3.5,3.5);
			\end{tikzpicture}%
		}
		\caption{$i\neq n$}\label{fig_modular_law_stability_a}
	\end{subfigure} \quad %
	\begin{subfigure}[t]{0.45\textwidth}
		{\pgfmathtruncatemacro{\n}{6}%
			\pgfmathtruncatemacro{\twoN}{2*\n}%
			\begin{tikzpicture}[scale=1.5,x=4mm,y=4mm]
				
				\foreach \x in {0, ..., 4}{
					\filldraw[pattern color = gray!20, pattern = north east lines]  (\x, 6) rectangle  (\x + 1, 6 + 1);
				}
				
				\draw[step=1,black!40] (0,0) grid (\n,\twoN);
				\draw[thick] (0,0) rectangle (\n,\twoN);		
				
				\foreach \i in {1,...,\n}{%
					\draw[thick] (\i-1, \twoN-\i+1)--(\i-1,\twoN-\i)--(\i, \twoN-\i);
					\draw[thick] (\i-1, \i-1)--(\i,\i-1)--(\i,\i);
					
				}%
				\foreach \x/\y in {1/1, 2/\vdots , 5/\vdots, 6/n, 7/\bar{n}, 8/\vdots,  11/\vdots, 12/\bar{1}}{
					\node[left] at (0, \twoN-\x+0.5) {\small $\y$};
				}
				\foreach \x/\y in {1/ 1, 2/ \cdots,  5/ \cdots, 6/ n}{
					\node[anchor=base] at (\x-0.5, \twoN+0.3) {\small $\y$};
				}
				
				\draw[very thick, blue] (0,6)--(6,6);
				
				\foreach \x in {1,...,5}{
					\draw[blue, <->] (\x - 0.5, 5.5)--(\x - 0.5,6.5);
				}
				\draw[dotted, thick] (0, \twoN)--(\n,\n)--(0,0);
			\end{tikzpicture}%
		}
		\caption{$i = n$}\label{fig_modular_law_stability_b}
	\end{subfigure}
	\caption{$P_{\alpha_i}$-stability}\label{fig_modular_law_stability}
\end{figure}
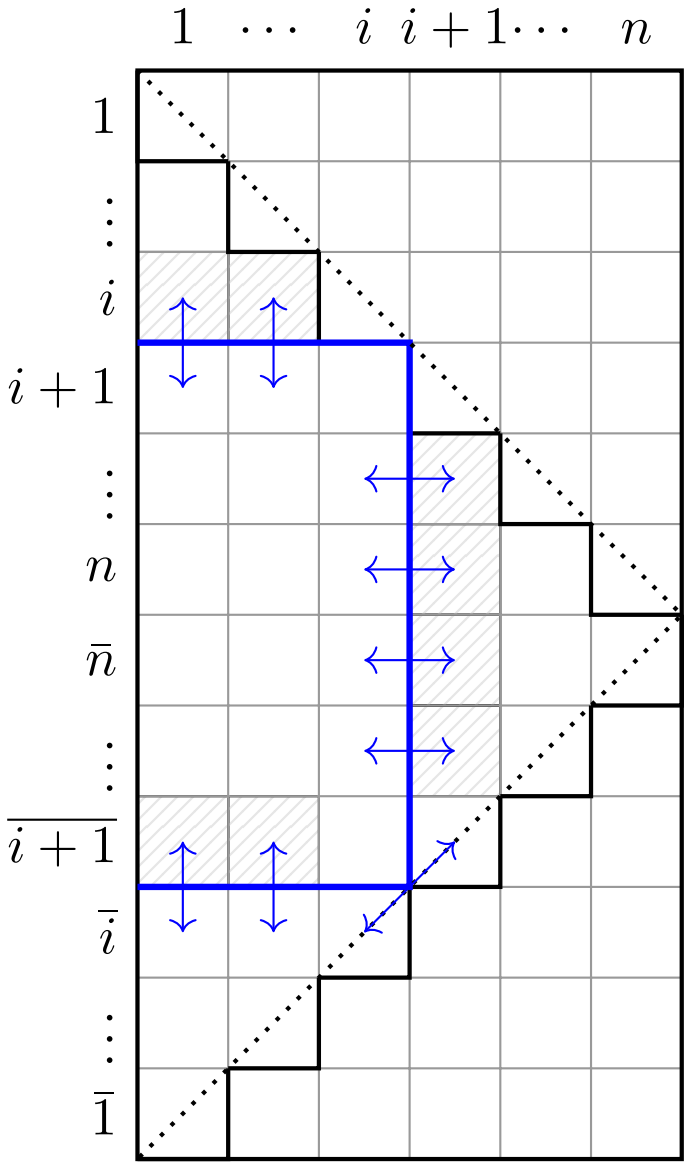
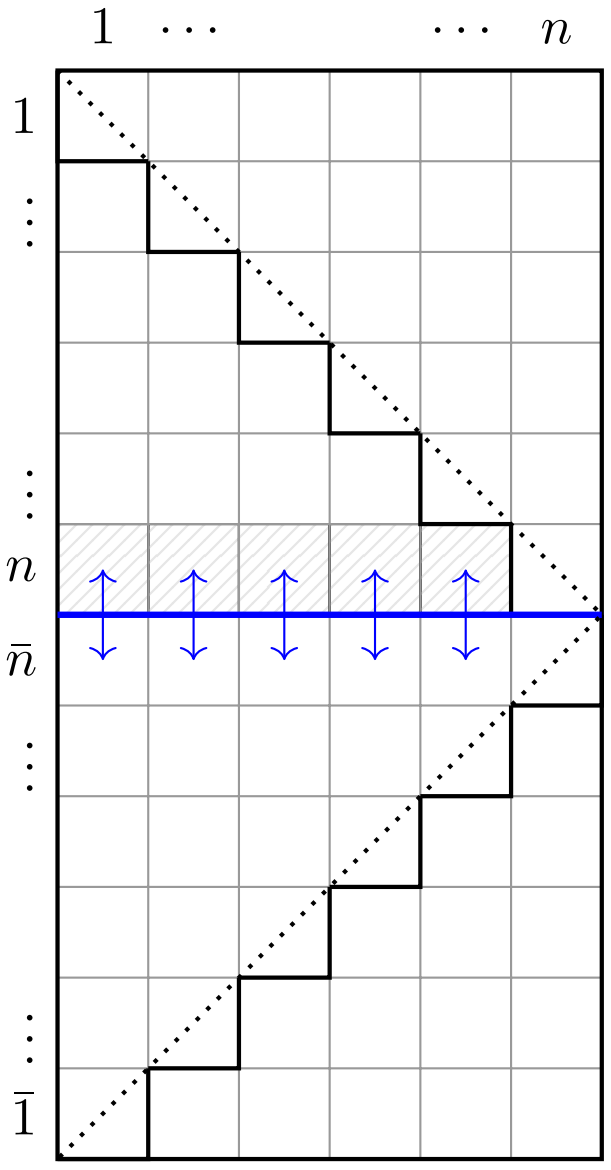

\begin{figure}
	\begin{subfigure}{0.95\textwidth}
		\centering
		\begin{tabular}{ccc}
			{\pgfmathtruncatemacro{\n}{6}%
				\pgfmathtruncatemacro{\twoN}{2*\n}%
				\begin{tikzpicture}[scale=1,x=4mm,y=4mm]
					\foreach[count=\i from 1] \ai in {5, 6, 7, 5,3,1}{%
						\filldraw[gray!20]  (\i-1, \twoN-\ai-\i) rectangle  (\i, \twoN-\i) ;
					}%
					
					\draw[step=1,black!40] (0,0) grid (\n,\twoN);
					\draw[thick] (0,0) rectangle (\n,\twoN);		
					
					\foreach \i in {1,...,\n}{%
						\draw[thick] (\i-1, \twoN-\i+1)--(\i-1,\twoN-\i)--(\i, \twoN-\i);
						\draw[thick] (\i-1, \i-1)--(\i,\i-1)--(\i,\i);
						
					}%
					\foreach \x/\y in { 3/i, 4/i+1,  9/\overline{i+1}, 10/\bar{i}}{
						\node[left] at (0, \twoN-\x+0.5) {\small $\y$};
					}
					
					\draw[very thick, blue] (0,3)--(3,3)--(3,9)--(0,9);
					
					\foreach \x in {1,2}{
						\draw[blue, <->] (\x - 0.5, 2.5)--(\x - 0.5,3.5);
						\draw[blue, <->] (\x - 0.5, 8.5)--(\x - 0.5,9.5);
					}
					\foreach \y in {5,...,8}{
						\draw[blue, <->] (2.5, \y-0.5)--(3.5,\y-0.5);
					}
					\draw[blue, <->] (2.5,2.5)--(3.5,3.5);
					
					\draw[very thick, dashed, red] (1,2)--(2,2)--(2,4)--(1,4)--cycle;
					
					\draw[dotted, thick] (0, \twoN)--(\n,\n)--(0,0);
					
				\end{tikzpicture}%
			}
			&
			{\pgfmathtruncatemacro{\n}{6}%
				\pgfmathtruncatemacro{\twoN}{2*\n}%
				\begin{tikzpicture}[scale=1,x=4mm,y=4mm]
					\foreach[count=\i from 1] \ai in {5, 7, 7, 5,3,1}{%
						\filldraw[gray!20]  (\i-1, \twoN-\ai-\i) rectangle  (\i, \twoN-\i) ;
					}%

					\draw[step=1,black!40] (0,0) grid (\n,\twoN);
					\draw[thick] (0,0) rectangle (\n,\twoN);		
					
					\foreach \i in {1,...,\n}{%
						\draw[thick] (\i-1, \twoN-\i+1)--(\i-1,\twoN-\i)--(\i, \twoN-\i);
						\draw[thick] (\i-1, \i-1)--(\i,\i-1)--(\i,\i);
						
					}%
					\foreach \x/\y in { 3/i, 4/i+1,  9/\overline{i+1}, 10/\bar{i}}{
						\node[left] at (0, \twoN-\x+0.5) {\small $\y$};
					}

					\draw[very thick, blue] (0,3)--(3,3)--(3,9)--(0,9);
					
					\foreach \x in {1,2}{
						\draw[blue, <->] (\x - 0.5, 2.5)--(\x - 0.5,3.5);
						\draw[blue, <->] (\x - 0.5, 8.5)--(\x - 0.5,9.5);
					}
					\foreach \y in {5,...,8}{
						\draw[blue, <->] (2.5, \y-0.5)--(3.5,\y-0.5);
					}
					\draw[blue, <->] (2.5,2.5)--(3.5,3.5);
					\draw[very thick, dashed, red] (1,2)--(2,2)--(2,4)--(1,4)--cycle;		
					\draw[dotted, thick] (0, \twoN)--(\n,\n)--(0,0);
					
				\end{tikzpicture}%
			}
			&
			{\pgfmathtruncatemacro{\n}{6}%
				\pgfmathtruncatemacro{\twoN}{2*\n}%
				\begin{tikzpicture}[scale=1,x=4mm,y=4mm]
					\foreach[count=\i from 1] \ai in {5, 8, 7, 5,3,1}{%
						\filldraw[gray!20]  (\i-1, \twoN-\ai-\i) rectangle  (\i, \twoN-\i) ;
					}%

					\draw[step=1,black!40] (0,0) grid (\n,\twoN);
					\draw[thick] (0,0) rectangle (\n,\twoN);		
					
					\foreach \i in {1,...,\n}{%
						\draw[thick] (\i-1, \twoN-\i+1)--(\i-1,\twoN-\i)--(\i, \twoN-\i);
						\draw[thick] (\i-1, \i-1)--(\i,\i-1)--(\i,\i);
						
					}%
					
					\foreach \x/\y in { 3/i, 4/i+1,  9/\overline{i+1}, 10/\bar{i}}{
						\node[left] at (0, \twoN-\x+0.5) {\small $\y$};
					}
					
					\draw[very thick, blue] (0,3)--(3,3)--(3,9)--(0,9);
					
					\foreach \x in {1,2}{
						\draw[blue, <->] (\x - 0.5, 2.5)--(\x - 0.5,3.5);
						\draw[blue, <->] (\x - 0.5, 8.5)--(\x - 0.5,9.5);
					}
					\foreach \y in {5,...,8}{
						\draw[blue, <->] (2.5, \y-0.5)--(3.5,\y-0.5);
					}
					\draw[blue, <->] (2.5,2.5)--(3.5,3.5);
					\draw[very thick, dashed, red] (1,2)--(2,2)--(2,4)--(1,4)--cycle;
					\draw[dotted, thick] (0, \twoN)--(\n,\n)--(0,0);
					
				\end{tikzpicture}%
			}\\
			$H_0$ & $H_1$ & $H_2$
		\end{tabular}
		\caption{Two successive changes in one column (Case~\ref{typeI})}
	\end{subfigure}
	\begin{subfigure}{0.95\textwidth}
		\centering
		\begin{tabular}{ccc}
			{\pgfmathtruncatemacro{\n}{6}%
				\pgfmathtruncatemacro{\twoN}{2*\n}%
				\begin{tikzpicture}[scale=1,x=4mm,y=4mm]
					\foreach[count=\i from 1] \ai in {5, 4, 3, 2,2,1}{%
						\filldraw[gray!20]  (\i-1, \twoN-\ai-\i) rectangle  (\i, \twoN-\i) ;
					}%
					
					\draw[step=1,black!40] (0,0) grid (\n,\twoN);
					\draw[thick] (0,0) rectangle (\n,\twoN);		
					
					\foreach \i in {1,...,\n}{%
						\draw[thick] (\i-1, \twoN-\i+1)--(\i-1,\twoN-\i)--(\i, \twoN-\i);
						\draw[thick] (\i-1, \i-1)--(\i,\i-1)--(\i,\i);
						
					}%
					\foreach \x/\y in { 3/i, 4/i+1,  9/\overline{i+1}, 10/\bar{i}}{
						\node[left] at (0, \twoN-\x+0.5) {\small $\y$};
					}
					
					\draw[very thick, blue] (0,3)--(3,3)--(3,9)--(0,9);
					
					\foreach \x in {1,2}{
						\draw[blue, <->] (\x - 0.5, 2.5)--(\x - 0.5,3.5);
						\draw[blue, <->] (\x - 0.5, 8.5)--(\x - 0.5,9.5);
					}
					\foreach \y in {5,...,8}{
						\draw[blue, <->] (2.5, \y-0.5)--(3.5,\y-0.5);
					}
					\draw[blue, <->] (2.5,2.5)--(3.5,3.5);
					
					\draw[very thick, dashed, red] (2,5)--(4,5)--(4,6)--(2,6)--cycle;
					\draw[dotted, thick] (0, \twoN)--(\n,\n)--(0,0);
					
				\end{tikzpicture}%
			}
			&
			{\pgfmathtruncatemacro{\n}{6}%
				\pgfmathtruncatemacro{\twoN}{2*\n}%
				\begin{tikzpicture}[scale=1,x=4mm,y=4mm]
					\foreach[count=\i from 1] \ai in {5, 4, 3, 3,2,1}{%
						\filldraw[gray!20]  (\i-1, \twoN-\ai-\i) rectangle  (\i, \twoN-\i) ;
					}%

					\draw[step=1,black!40] (0,0) grid (\n,\twoN);
					\draw[thick] (0,0) rectangle (\n,\twoN);		
					
					\foreach \i in {1,...,\n}{%
						\draw[thick] (\i-1, \twoN-\i+1)--(\i-1,\twoN-\i)--(\i, \twoN-\i);
						\draw[thick] (\i-1, \i-1)--(\i,\i-1)--(\i,\i);
						
					}%
					\foreach \x/\y in { 3/i, 4/i+1,  9/\overline{i+1}, 10/\bar{i}}{
						\node[left] at (0, \twoN-\x+0.5) {\small $\y$};
					}
					\draw[very thick, blue] (0,3)--(3,3)--(3,9)--(0,9);
					
					\foreach \x in {1,2}{
						\draw[blue, <->] (\x - 0.5, 2.5)--(\x - 0.5,3.5);
						\draw[blue, <->] (\x - 0.5, 8.5)--(\x - 0.5,9.5);
					}
					\foreach \y in {5,...,8}{
						\draw[blue, <->] (2.5, \y-0.5)--(3.5,\y-0.5);
					}
					\draw[blue, <->] (2.5,2.5)--(3.5,3.5);
					\draw[very thick, dashed, red] (2,5)--(4,5)--(4,6)--(2,6)--cycle;
					\draw[dotted, thick] (0, \twoN)--(\n,\n)--(0,0);
				\end{tikzpicture}%
			}
			&
			{\pgfmathtruncatemacro{\n}{6}%
				\pgfmathtruncatemacro{\twoN}{2*\n}%
				\begin{tikzpicture}[scale=1,x=4mm,y=4mm]
					\foreach[count=\i from 1] \ai in {5, 4, 4, 3,2,1}{%
						\filldraw[gray!20]  (\i-1, \twoN-\ai-\i) rectangle  (\i, \twoN-\i) ;
					}%

					\draw[step=1,black!40] (0,0) grid (\n,\twoN);
					\draw[thick] (0,0) rectangle (\n,\twoN);		
					
					\foreach \i in {1,...,\n}{%
						\draw[thick] (\i-1, \twoN-\i+1)--(\i-1,\twoN-\i)--(\i, \twoN-\i);
						\draw[thick] (\i-1, \i-1)--(\i,\i-1)--(\i,\i);
						
					}%
					
					\foreach \x/\y in { 3/i, 4/i+1,  9/\overline{i+1}, 10/\bar{i}}{
						\node[left] at (0, \twoN-\x+0.5) {\small $\y$};
					}
					
					\draw[very thick, blue] (0,3)--(3,3)--(3,9)--(0,9);
					
					\foreach \x in {1,2}{
						\draw[blue, <->] (\x - 0.5, 2.5)--(\x - 0.5,3.5);
						\draw[blue, <->] (\x - 0.5, 8.5)--(\x - 0.5,9.5);
					}
					\foreach \y in {5,...,8}{
						\draw[blue, <->] (2.5, \y-0.5)--(3.5,\y-0.5);
					}
					\draw[blue, <->] (2.5,2.5)--(3.5,3.5);
					\draw[very thick, dashed, red] (2,5)--(4,5)--(4,6)--(2,6)--cycle;
					\draw[dotted, thick] (0, \twoN)--(\n,\n)--(0,0);
					
				\end{tikzpicture}%
			}\\
			$H_0$ & $H_1$ & $H_2$
		\end{tabular}
		\caption{Two successive changes in two adjacent columns (Case~\ref{typeII})}
	\end{subfigure}
	\caption{Local configurations for modular triples in type $C$
		in Proposition~\ref{prop_modular_law_in_C}}
	\label{fig_modular_law_H}
\end{figure}
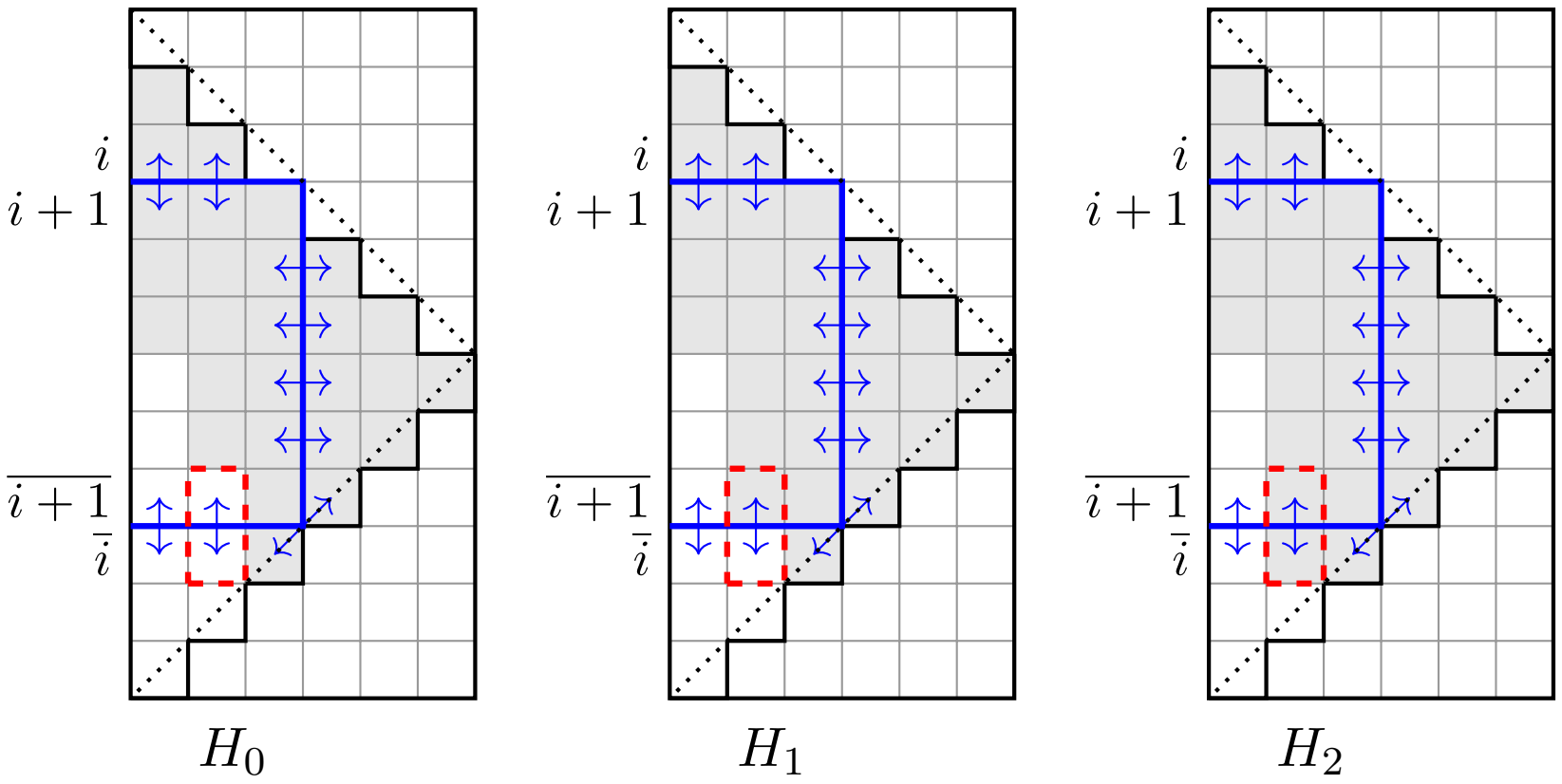
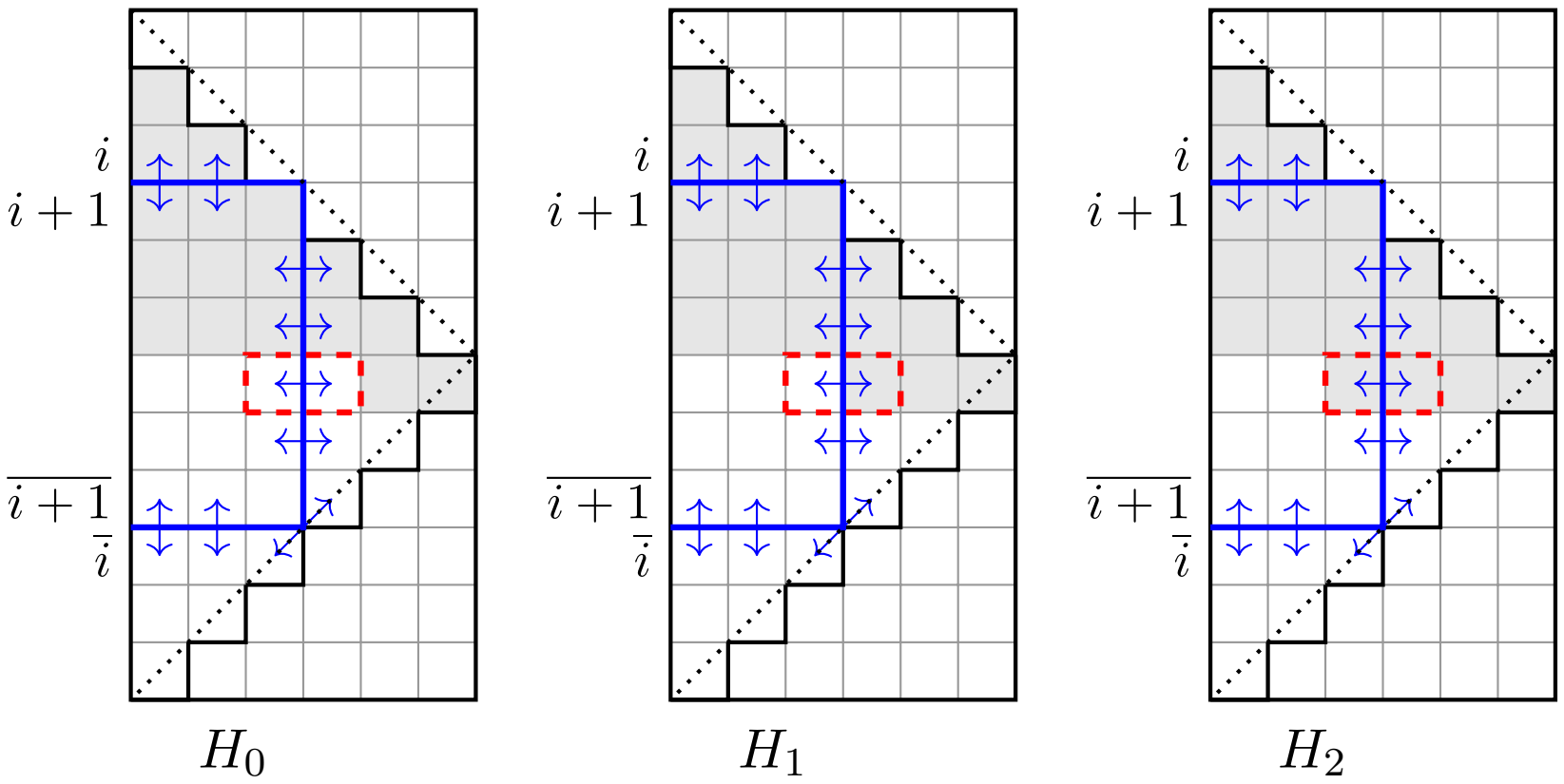

\smallskip
\noindent
\textsf{\underline{\underline{$P_{\alpha}$-stability}}}.  We begin by considering the stability condition.
Recall from Section~\ref{subsec_Hess_var C} that we identify $\Phi^+ = \{e_i - e_j\}_{1 \leq i < j \leq 2n+1-i, 1 \leq i \leq n}$.
Write $P_i = P_{\alpha_i}$ for $1 \leq i \leq n$.
For $1 \leq i < n$, the simple root is $\alpha_i = e_i - e_{i+1}$.
Its reflection $s_i$ swaps $e_i$ and $e_{i+1}$, and simultaneously swaps $e_{\bar i}$ and $e_{\overline{i+1}}$.
Pictorially, the simple reflection $s_{i}$ interchanges the pairs of roots symmetric with respect to the thick blue line, as indicated by the blue arrows in Figure~\ref{fig_modular_law_stability_a}.
For example, if $\beta = e_i - e_{\overline{i+1}}$, then
\[
s_i(\beta) = s_i(e_i + e_{i+1}) = e_{i+1} + e_i = \beta
\]
so $\beta$ is fixed. Moreover, for $\beta = e_{i+1} - e_{\overline{i+1}}$, we have
\begin{equation}\label{eq_s_i_beta}
	s_i(\beta) = s_i(2 e_{i+1}) = 2 e_i = e_i - e_{\overline{i}}.
\end{equation}
This produces the blue arrow joining the two positions $(\overline{i},i)$ and $(\overline{i+1},i+1)$ on the antidiagonal.

For a simple root $\alpha_n = 2e_n$, the simple reflection $s_n = s_{\alpha_n}$ swaps $e_n$ and $e_{\bar{n}}$. Therefore, pictorially, the simple reflection $s_n$ interchanges the pairs of roots sharing the horizontal thick blue line, as indicated by the arrows in Figure~\ref{fig_modular_law_stability_b}.

\smallskip
\noindent
\textsf{\underline{\underline{The pairing condition $\langle \beta, \alpha^{\vee} \rangle = -1$}}}. We now explain this condition pictorially.
The condition $\langle \beta, \alpha^{\vee} \rangle = -1$ is equivalent to $s_{\alpha}(\beta) = \alpha + \beta$. Accordingly, we will consider the pairs of roots corresponding to the blue arrows in Figure~\ref{fig_modular_law_stability}.

Suppose $i \neq n$, and let $(\beta, \gamma)$ be a pair of roots connected by a blue arrow, with $\beta < \gamma$. Then $\gamma = s_{i}(\beta) = \beta + \alpha_i$ unless $\beta = e_{i+1} - e_{\overline{i+1}}$. Indeed, for $\beta = e_{i+1} - e_{\overline{i+1}}$, we have
\[
s_i(\beta) = e_i - e_{\bar{i}} \neq (e_{i+1} - e_{\overline{i+1}}) + (e_i - e_{i+1})
\]
(cf.~\eqref{eq_s_i_beta}). In Figure~\ref{fig_modular_law_stability_a}, we fill the corresponding boxes with a gray striped pattern to indicate the roots $\beta$ satisfying $\langle \beta, \alpha_i^{\vee} \rangle = -1$.

Suppose $i = n$, and let $(\beta, \gamma)$ be a pair of roots connected by a blue arrow, with $\beta < \gamma$. Then $\beta = e_j-e_n$ and $\gamma = e_j - e_{\bar{n}}$ for some $1\leq j \leq n-1$. Hence
\[
s_n(\beta) = s_n(e_j - e_n) = e_j - e_{\bar{n}} = (e_j - e_n) + (2e_n).
\]
Therefore, every such pair $(\beta,\gamma)$ satisfies $s_{n}(\beta) = \gamma$. In Figure~\ref{fig_modular_law_stability_b}, we fill the corresponding boxes with a gray striped pattern to indicate the roots $\beta$.

These observations lead to the following proposition.
\begin{proposition}\label{prop_modular_law_in_C}
	Let $h_0, h_1, h_2 \colon [j] \to [2n]$ be Hessenberg functions in type $C_n$ with common index $j$, and let $H_0, H_1, H_2$ be the corresponding spaces. Set $h_1(0) = 0$ and $h_1(j+1) = 2n-j$. The Hessenberg spaces $H_2 \supset H_1 \supset H_0$ form a modular triple if and only if one of the following conditions holds:
	\begin{enumerate}
		\item \label{typeI} There exists $1 \leq i \leq \min\{j,n-1\}$ such that
		\[
		h_1(i-1)<h_1(i)<h_1(i+1),
		\]
		and $H_0$ is $P_{\tau(h_1(i))}$-stable, where $\tau \colon [2n-1] \to [n]$ is defined by
		\begin{equation}\label{eq_tau}
			\tau(k)=
			\begin{cases}
				k & \text{if } 1\leq k\leq n,\\
				2n-k & \text{if } n < k \leq 2n-1.
			\end{cases}
		\end{equation}
		Moreover, for $k \in \{0,2\}$, $h_k(l) = h_1(l)$ for every $l \in [j] \setminus \{i\}$, and
		\[
		h_k(i)=h_1(i)-1+k.
		\]
		
		\item \label{typeII} There exists $1 \leq i < j$ such that
		\[
		h_1(i+1)=h_1(i)+1,\qquad h_1(i+1)\neq \overline{i+1},
		\]
		and $H_0$ is $P_{i}$-stable.
		Moreover, for $k \in \{0,2\}$, $h_k(l)=h_1(l)$ for every $l \in [j] \setminus \{i,i+1\}$, and
		\[
		h_0(i)=h_0(i+1)=h_1(i),\qquad
		h_2(i)=h_2(i+1)=h_1(i+1).
		\]
	\end{enumerate}
\end{proposition}

\begin{remark}
	Figure~\ref{fig_modular_law_H} illustrates the two local configurations
	of a modular triple: the boxes corresponding to $\beta$ and
	$\beta+\alpha$ are added successively, either in one column or in
	two adjacent columns.
	In either case, the stability and pairing conditions in
	Definition~\ref{def_modular_triple} must be satisfied.
	
	Compared with the modular triples in type~$A$ considered
	in~\cite{AN21}, those in type~$C$ are very similar.
	One important difference is that modular triples in type~$C_n$
	cannot involve the boxes $(\bar{1},1),\ldots,(\bar{n},n)$
	on the antidiagonal, which correspond to long roots (see Lemma~\ref{lemma_indices_are_preserved}).
\end{remark}

We next consider a type $C$ analogue of a relation in~\cite[Proposition~2.4]{AN21}.
For a Hessenberg function $h$, recall that we denote by $\mathsf P_h(q) = \mathsf P_{H_h}(q)$ the character of the corresponding regular semisimple Hessenberg variety $X_{H_{h}}(s)$.

\begin{proposition}[{cf.~\cite[Proposition~2.4]{AN21}}]\label{prop_AN_triples}
	Let $h_1 \colon [j] \to [2n]$ be a Hessenberg function in type~$C_n$ with index $j$. Set $h_1(0)=0$ and $h_1(j+1) = 2n-j$.
	Suppose that $1 \leq x < y \leq \min\{j+1,n\}$ are integers such that
	\begin{enumerate}
		\item $h_1(x-1) < h_1(x)$,
		\item $y-1 < h_1(x)$,
		\item for some integer $0 \leq b \leq h_1(y) - h_1(x)$, the Hessenberg space $H_0$ corresponding to $h_0$ defined below is $P_{\tau(k)}$-stable for every $k \in [x,y-2] \cup [h_1(x), h_1(x)+b-1]$  \textup{(}see~\eqref{eq_tau} for the definition of $\tau$\textup{)}. Here, we set $[h_1(x), h_1(x)+b-1] = \emptyset$ if $b =0$.
	\end{enumerate}
	For $i\in[j]$, define
	\[
	\begin{split}
		h_0(i) & \colonequals
		\begin{cases}
			h_1(i)-1 & \text{ if } i = x,\dots,y-1, \\
			h_1(i) & \text{ otherwise};
		\end{cases} \\
		h_2(i) & \colonequals
		\begin{cases}
			h_1(i)-1 & \text{ if } i = x,\dots,y-2, \\
			h_1(i)+b & \text{ if } i = y-1, \\
			h_1(i) & \text{ otherwise}.
		\end{cases}
	\end{split}
	\]
	Then
	\[
	[b+1]_q \mathsf{P}_{h_1}(q) = [y-x]_q \mathsf{P}_{h_2}(q) + ([b+1]_q - [y-x]_q) \mathsf{P}_{h_0}(q).
	\]
\end{proposition}

\begin{proof}[Sketch of proof]
	Since we follow the proof of~\cite[Proposition~2.4]{AN21}, we briefly sketch the proof.
	Starting from $h_0$, we obtain $h_1$ by successively adding
	one box to each of the columns $y-1,y-2,\ldots,x$ in this order,
	and $h_2$ by successively adding $b+1$ boxes to column $y-1$.
	By conditions~(1)--(3) and Proposition~\ref{prop_modular_law_in_C}, any three
	consecutive Hessenberg functions in either sequence form
	a modular triple.
	Thus, by the modular law, the desired identity follows.
\end{proof}

\begin{figure}
	\begin{tikzpicture}[scale=0.4]
		\fill[color=gray!20] (0,2)--(5,2)--(5,3)--(0,3)--cycle;
		\draw[step=1,thin] (0,0) grid (5,3);		
		\draw[ultra thick] (0,3)--(0,2)--(5,2)--(5,0);
		
		\draw[decoration={brace,raise=5pt},decorate]
		(0,3) -- node[above=5pt] {$y-x$} (5,3);
		\draw[decoration={brace, raise=5pt},decorate]
		(5,3) -- node[right=5pt] {$b+1$} (5,0);

		\node at (2.5,-1) {$h_1$};
	\end{tikzpicture}
	\qquad
	\begin{tikzpicture}[scale=0.4]
		\draw[step=1,thin] (0,0) grid (5,3);		
		\draw[ultra thick] (0,3)--(5,3)--(5,0);
		
		\node at (2.5,-1) {$h_0$};
	\end{tikzpicture}
	\qquad
	\begin{tikzpicture}[scale=0.4]
		\fill[color=gray!20] (4,0)--(5,0)--(5,3)--(4,3)--cycle;
		\draw[step=1,thin] (0,0) grid (5,3);		
		\draw[ultra thick] (0,3)--(4,3)--(4,0)--(5,0);
		
		\node at (2.5,-1) {$h_2$};
	\end{tikzpicture}	
	\caption{The relevant pieces of the Hessenberg functions and their boundaries in Proposition~\ref{prop_AN_triples}}\label{fig_triples}
\end{figure}
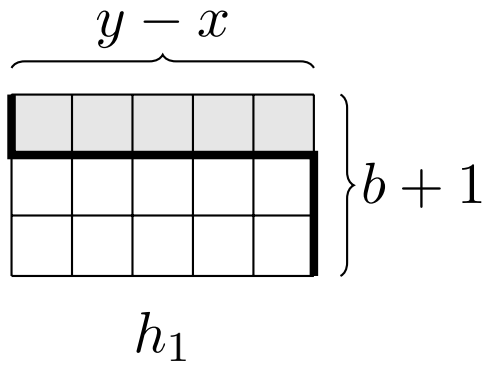

Proposition~\ref{prop_AN_triples} gives a type~$C$
analogue of the relation in~\cite[Proposition~2.4]{AN21}.
The local configurations of $h_0,h_1,h_2$ are illustrated
in Figure~\ref{fig_triples}
(cf.~\cite[Figure~2C]{AN21}).

\begin{example}
	Let $n=7$ and let $h_1=h = (4,8,8)$ of index $3$.
	Take $x=2, y=4$, and $b=2$, and put $h_0=(4,7,7)$ and $h_2=(4,7,10)$.
	The upper root ideal $\Phi_{H_0^\perp}^+$ is invariant under 	$s_2,s_5,s_6$.
	Since $[x,y-2] \cup [h_1(x), h_1(x)+b-1] =\{2\}\cup\{8,9\}$,
	and $\tau(2)=2$, $\tau(8)=6$, $\tau(9)=5$,
	the hypotheses of Proposition~\ref{prop_AN_triples} hold.
	Hence
	\[
	[3]_q\mathsf P_{h_1}(q) =[2]_q\mathsf P_{h_2}(q) +([3]_q-[2]_q)\mathsf P_{h_0}(q).
	\]
	
	The choice $b=3$ does not satisfy condition (3), since
	$H_0$ is not $P_4$-stable.
	Indeed, $e_1-e_5$ belongs to $\Phi_{H_0^\perp}^+$,
	whereas $s_4(e_1-e_5)=e_1-e_4$ does not. 	
	
	For comparison, the type $A_{13}$ lift of $h_1$ is $\widetilde{h} = (4,8,8,11,11,11,13,13,13,13,14,14,14,14)$.
	This lift satisfies the hypotheses of \cite[Proposition~2.4]{AN21}. The two diagrams are shown in Figure~\ref{fig_example_AN_modular}.
	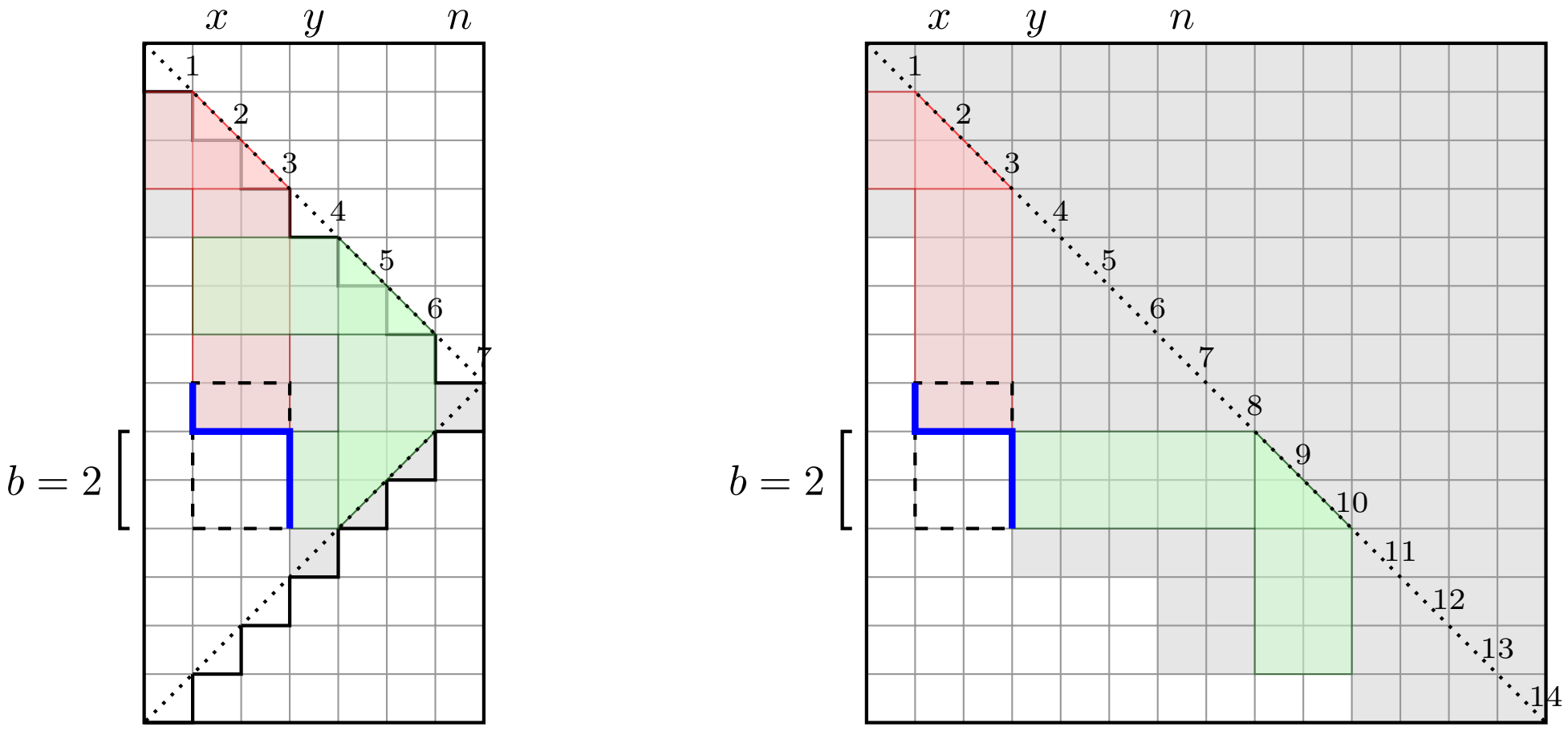
\begin{figure}
		\begin{subfigure}[t]{0.3\textwidth}
			\centering
			{\pgfmathtruncatemacro{\n}{7}%
				\pgfmathtruncatemacro{\twoN}{2*\n}%
				\begin{tikzpicture}[scale=1,x=4mm,y=4mm]
					\foreach[count=\i from 1] \ai in {3, 6, 5, 7,5,3,1}{%
						\filldraw[gray!20]  (\i-1, \twoN-\ai-\i) rectangle  (\i, \twoN-\i) ;
					}%
					
					\draw[step=1,black!40] (0,0) grid (\n,\twoN);

					\foreach \i in {1,...,\n}{%
						\draw[thick] (\i-1, \twoN-\i+1)--(\i-1,\twoN-\i)--(\i, \twoN-\i);
						\draw[thick] (\i-1, \i-1)--(\i,\i-1)--(\i,\i);
						
						\node[above] at (\i, \twoN-\i) {\tiny $\i$};
						
					}%
					\filldraw[draw=red, fill=red!20, opacity=0.5] (1,6)--(3,6)--(3,11)--(1,13)--cycle;
					\filldraw[draw=red, fill=red!20, opacity=0.5] (0,11)--(3,11)--(1,13)--(0,13)--cycle;
					
					\filldraw[draw=green!30!black, fill=green!20, opacity=0.5] (3,4)--(4,4)--(6,6)--(3,6)--cycle;
					\filldraw[draw=green!30!black, fill=green!20, opacity=0.5] (4,4)--(6,6)--(6,8)--(4,10)--cycle;
					\filldraw[draw=green!30!black, fill=green!20, opacity=0.5] (6,8)--(4,10)--(1,10)--(1,8)--cycle;
					
					\node[anchor=base] at (1.5,14.3) {\small $x$};
					\node[anchor=base] at (3.5,14.3) {\small $y$};
					\node[anchor=base] at (6.5,14.3) {\small $n$};

					\draw[dashed, black, thick] (1,4)--(3,4)--(3,7)--(1,7)--cycle;
					\draw[ultra thick, blue] (1,7)--(1,6)--(3,6)--(3,4);
					
					\draw[thick] (0,0) rectangle (\n,\twoN);		
					
					\draw[dotted, thick] (0, \twoN)--(\n,\n)--(0,0);
					\draw[thick] (-0.3, 4)--(-0.5, 4)--(-0.5,6) node[left, midway] {\small $b=2$} --(-0.3,6);
					
				\end{tikzpicture}%
			}
		\end{subfigure}%
		\begin{subfigure}[t]{0.65\textwidth}
			\centering
			{\pgfmathtruncatemacro{\n}{7}%
				\pgfmathtruncatemacro{\twoN}{2*\n}%
				\begin{tikzpicture}[scale=1,x=4mm,y=4mm]
					\foreach[count=\i from 1] \ai in {4,8,8,11,11,11,13,13,13,13,14,14,14,14}{%
						\filldraw[gray!20]  (\i-1, \twoN-\ai) rectangle  (\i, \twoN) ;
					}%
					
					\draw[step=1,black!40] (0,0) grid (\twoN,\twoN);
					
					\foreach \i in {1,...,\twoN}{
						\node[above] at (\i, \twoN-\i) {\tiny $\i$};
					}
					
					\filldraw[draw=red, fill=red!20, opacity=0.5] (1,6)--(3,6)--(3,11)--(1,13)--cycle;
					\filldraw[draw=red, fill=red!20, opacity=0.5] (0,11)--(3,11)--(1,13)--(0,13)--cycle;
					\filldraw[draw=green!30!black, fill=green!20, opacity=0.5] (3,6)--(8,6)--(10,4)--(3,4)--cycle;
					\filldraw[draw=green!30!black, fill=green!20, opacity=0.5] (8,6)--(10,4)--(10,1)--(8,1)--cycle;
					\draw[dashed, black, thick] (1,4)--(3,4)--(3,7)--(1,7)--cycle;
					
					\draw[ultra thick, blue] (1,7)--(1,6)--(3,6)--(3,4);
					\draw[thick] (0,0) rectangle (\twoN,\twoN);		
					
					\draw[dotted, thick] (0,\twoN)--(\twoN,0);

					\node[anchor=base] at (1.5,14.3) {\small $x$};
					\node[anchor=base] at (3.5,14.3) {\small $y$};
					\node[anchor=base] at (6.5,14.3) {\small $n$};
					
					\draw[thick] (-0.3, 4)--(-0.5, 4)--(-0.5,6) node[left, midway] {\small $b=2$} --(-0.3,6);
					
				\end{tikzpicture}%
			}
		\end{subfigure}
		\caption{Diagrams for $h = (4,8,8)$ and its type $A$ lift. It shows that $h$ is $P_2$ and $P_5$-stable.}\label{fig_example_AN_modular}
	\end{figure}
\end{example}

\subsection{Expansions in characters of $L$-shaped Hessenberg spaces}\label{subsec_expansions}
As we saw in Lemma~\ref{lemma_indices_are_preserved}, the main difference between modular triples in type $C$ and those in type $A$ is that the former cannot involve long roots. Because of this, one cannot apply the algorithm in type $A$ introduced in~\cite{AN21}.

In this subsection, we provide an algorithm for the abelian case in type $C$. More precisely, considering $L$-shaped Hessenberg spaces introduced in Definition~\ref{def_L_shaped}, we express the characters of abelian Hessenberg varieties. See Theorem~\ref{main_1_1}. Throughout this subsection, we will assume that $G$ is of type $C$.

Recall from Section~\ref{subsec_Hess_fibers} and
Lemma~\ref{lem_short_abelian} for abelian Hessenberg spaces and their
type~$C$ criterion.
Among the Hessenberg spaces of type $C_3$ shown in Figure~\ref{fig_C3_H_list}, precisely
\[
H_{11}, H_{12}, H_{13}, H_{16}, H_{17}, H_{18}, H_{19}, H_{20}
\]
are abelian.

We now prove that, at fixed index $j$, the characters $\mathsf P_{H_{j,k}}(q)$ with $0\leq k\leq\min\{j,n-j\}$ form a basis for the $\mathbb Q(q)$-span of the characters associated with abelian Hessenberg spaces of index $j$.
\begin{theorem}\label{main_1_1}
	Let $H$ be a type $C_n$ abelian Hessenberg space of index $j$.
	There exist unique rational functions
	$c_k(q)\in\mathbb Q(q)$ such that
	\[
	\mathsf P_H(q)
	=\sum_{k=0}^{\min\{j,n-j\}}c_k(q)\mathsf P_{H_{j,k}}(q).
	\]
	The coefficients can be computed by successive applications
	of the modular law.
\end{theorem}
\begin{proof}
	By Lemmas~\ref{lem_distinct_orbits_independent} and~\ref{l_lambda_Ijk}, the characters $\mathsf P_{H_{j,k}}(q)$ for $0\leq k\leq \min\{j,n-j\}$ are linearly independent over $\mathbb Q(q)$. Thus it remains to construct the expansion.
	If $j=0$, then $H=\mathfrak g=H_{0,0}$, so assume $j>0$. Let $h \colon [j]\to[2n]$ be the function corresponding to $H$.

	\medskip
	\textsf{Step 1.}
	Suppose first that $h$ is nonconstant. Choose $y$ such that
	\[
	h(1)=\cdots=h(y-2)<h(y-1).
	\]
	Take $x=1$ and $b=h(y-1)-h(1)-1$. Setting $h_2=h$ and defining
	\[
	h_{k}(i)=
	\begin{cases}
		h(1)+k,&1\leq i\leq y-1,\\
		h(i),&y\le i\le j,
	\end{cases}
	\qquad k\in\{0,1\},
	\]
	gives a triple $(h_0, h_1, h_2)$ satisfying the hypotheses of Proposition~\ref{prop_AN_triples}.
	For this triple, the stability condition is automatic in the abelian case. See Figure~\ref{fig_modular_law_step_1}.
	The blue dots mark the corners whose movement is tracked during this procedure.
	Rearranging the relation gives
	\begin{equation}\label{eq_modular_law_step1}
		\mathsf P_{h_2}(q) = \frac{[b+1]_q}{[y-1]_q}\mathsf P_{h_1}(q) 	+ 	\frac{[y-1]_q-[b+1]_q}{[y-1]_q}\mathsf P_{h_0}(q).
	\end{equation}
	
	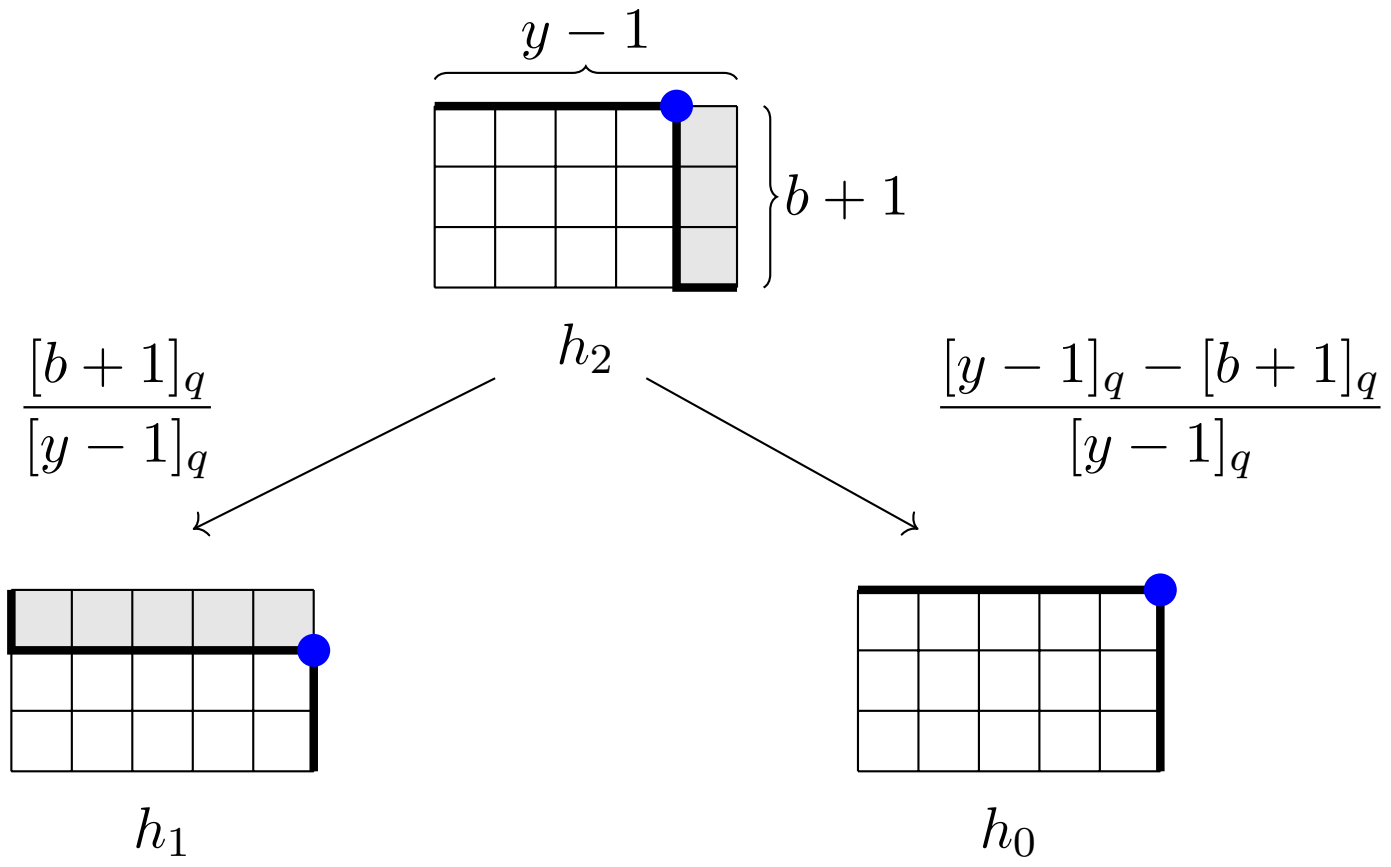
\begin{figure}
		\begin{tikzpicture}[scale=0.4]
			\begin{scope}
				\fill[color=gray!20] (4,0)--(5,0)--(5,3)--(4,3)--cycle;
				\draw[step=1,thin] (0,0) grid (5,3);		
				\draw[ultra thick] (0,3)--(4,3)--(4,0)--(5,0);
				
				\node[circle, fill=blue, inner sep = 0.2em] at (4,3) {};
				
				\node at (2.5,-1) {$h_2$};
				
				\draw[decoration={brace,raise=5pt},decorate]
				(0,3) -- node[above=5pt] {$y-1$} (5,3);
				
				\draw[decoration={brace,raise=5pt},decorate]
				(5,3) -- node[right=5pt] {$b+1$} (5,0);

			\end{scope}
			
			\begin{scope}[xshift = -7cm, yshift=-8cm]
				\fill[color=gray!20] (0,2)--(5,2)--(5,3)--(0,3)--cycle;
				\draw[step=1,thin] (0,0) grid (5,3);		
				\draw[ultra thick] (0,3)--(0,2)--(5,2)--(5,0);
				
				\node[circle, fill=blue, inner sep = 0.2em] at (5,2) {};
				
				\node at (2.5,-1) {$h_1$};
				
			\end{scope}
			
			\begin{scope}[xshift=7cm, yshift=-8cm]
				\draw[step=1,thin] (0,0) grid (5,3);		
				\draw[ultra thick] (0,3)--(5,3)--(5,0);
				
				\node[circle, fill=blue, inner sep = 0.2em] at (5,3) {};

				\node at (2.5,-1) {$h_0$};
				
			\end{scope}

			\draw[->] (1,-1.5) -- (-4cm, -4cm) node[midway, above, xshift=-1.5cm, yshift=-0.3cm] {$\displaystyle \frac{[b+1]_q}{[y-1]_q}$};
			\draw[->] (3.5,-1.5) -- (8cm, -4cm) node[midway, above, xshift=2.5cm, yshift=-0.3cm] {$\displaystyle \frac{[y-1]_q - [b +1]_q}{[y-1]_q}$};
		\end{tikzpicture}
		\caption{A triple $(h_0,h_1,h_2)$ used in \textsf{Step 1} of the proof of Theorem~\ref{main_1_1}}\label{fig_modular_law_step_1}
	\end{figure}
	
	For both $h_0$ and $h_1$, the initial constant interval is strictly longer than that of $h_2$, and the first value does not decrease.
	Repeating this procedure for each nonconstant function, we see that every branch terminates at a constant function.
	Such a function corresponds to an $L$-shape $H_{j,k}$, with
	\[
	0\le k\le 2n-j-h(1)\le n-j.
	\]
	If $h$ is initially constant, this conclusion is immediate.
	In particular, when $h(1) \geq 2n - 2j$, all the resulting indices satisfy $k\le\min\{j,n-j\}$.
	
	\medskip
	\textsf{Step 2.}
	It remains to reduce the $L$-shapes $H_{j,k}$
	with $j<k\le n-j$.
	For $0\le w\le j$ and $0\le k\le n-j$, define
	\[
	h^w_{j,k}(i)=
	\begin{cases}
		2n-j-k,&1\le i\le w,\\
		2n-j,&w<i\le j,
	\end{cases}
	\]
	and let $H^w_{j,k}$ be the corresponding Hessenberg space,
	called an \emph{extended $L$-shape}. See Figure~\ref{fig_L-shaped_examples_w}.
	Thus $H^j_{j,k}=H_{j,k}$ and $H^0_{j,k}=H_{j,0}$.
	\begin{figure}[b]
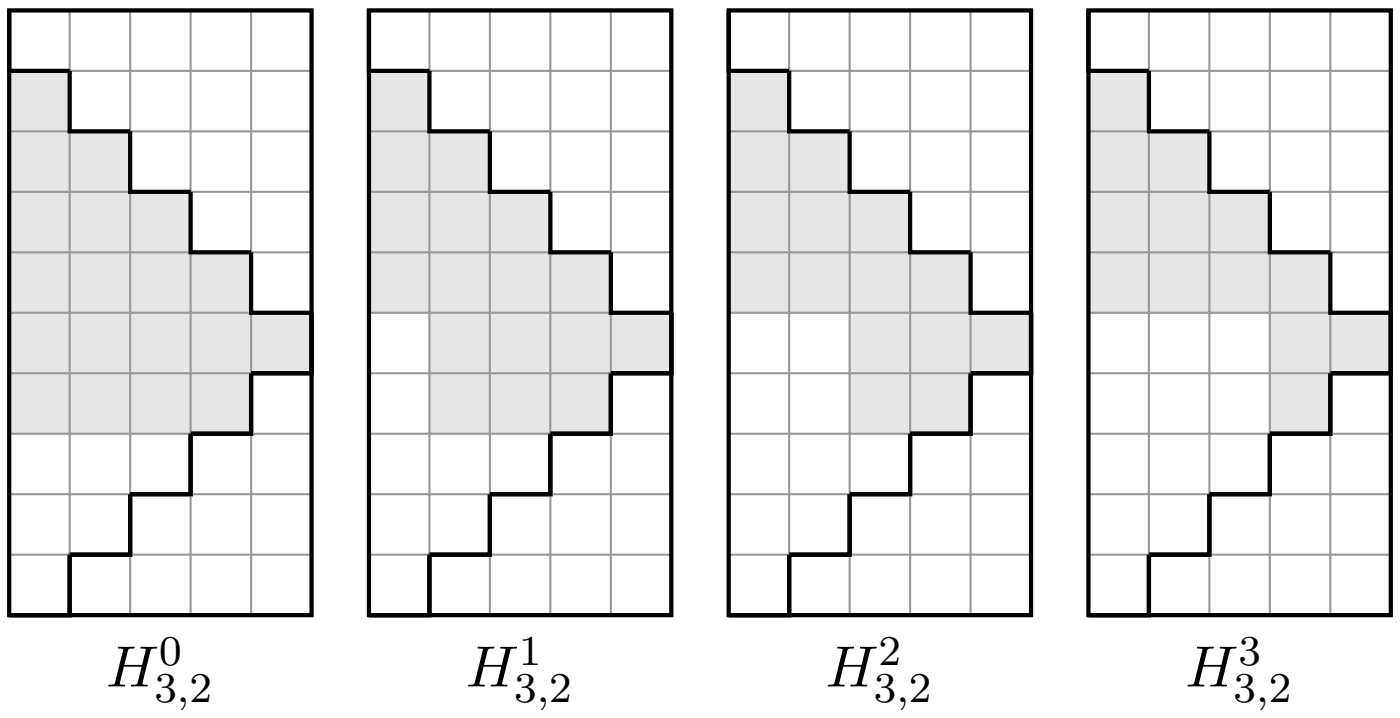

		\centering
		\begin{tabular}{cccc}
			\Cdiagram{5}{6,5,4,3,1}
			& \Cdiagram{5}{4,5,4,3,1}
			& \Cdiagram{5}{4,3,4,3,1}
			& \Cdiagram{5}{4,3,2,3,1} \\
			$H_{3,2}^0$ & $H_{3,2}^1$ & $H_{3,2}^2$ & $H_{3,2}^3$
		\end{tabular}
		\caption{Extended $L$-shaped Hessenberg spaces $H_{j,k}^w$ for $n=5$ and $j=3$}\label{fig_L-shaped_examples_w}
	\end{figure}
	
	For $1\le w\le j<k\le n-j$, apply Proposition~\ref{prop_AN_triples} with
	\[
	(h_0,h_1,h_2) = (h^w_{j,k},h^w_{j,k-1},h^{w-1}_{j,k}),
	\qquad
	x=1,\quad y=w+1,\quad b=k-1.
	\]
	See Figure~\ref{fig_modular_law_step_2}.
	Here, the stability condition is again automatic for this abelian triple.
	We obtain
	\begin{equation}\label{eq_H_jkw}
		\mathsf P_{H^w_{j,k}}(q)
		= \frac{[k]_q}{[k]_q-[w]_q} \mathsf P_{H^w_{j,k-1}}(q)
		- \frac{[w]_q}{[k]_q-[w]_q} \mathsf P_{H^{w-1}_{j,k}}(q).
	\end{equation}
	The denominator is nonzero because $k>j\ge w$, and both branches decrease $k+w$.
	Hence this procedure terminates when either $w=0$ or $k\le j$.
	If $w=0$, the resulting space is $H_{j,0}$. If $k\le j$ and $w>0$, then $h^w_{j,k}(1)=2n-j-k\ge2n-2j$, so the first stage reduces its character to the required $L$-shapes.
	This completes the construction.
	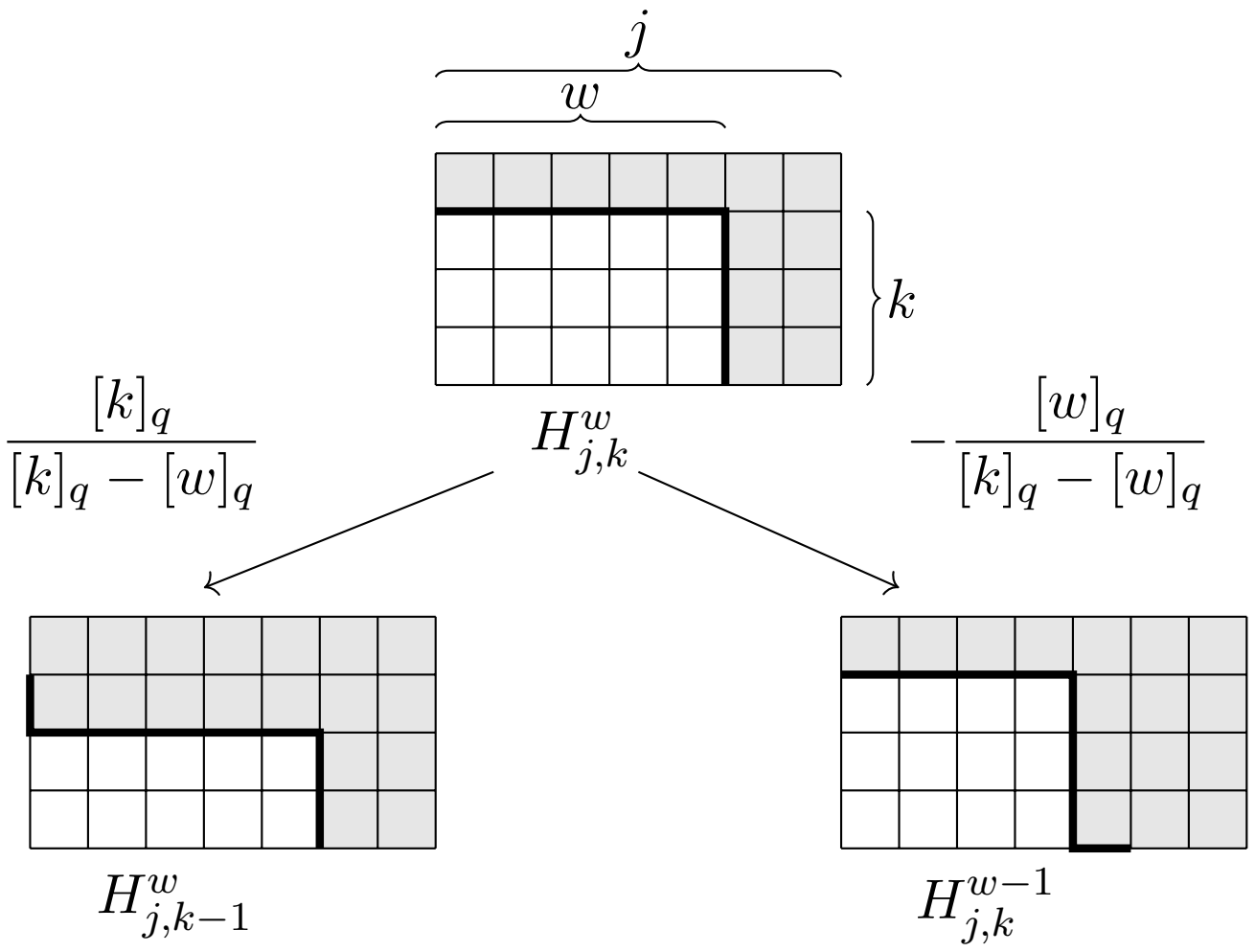
\begin{figure}
		\begin{tikzpicture}[scale=0.4]
			\begin{scope}
				
				\fill[color=gray!20] (0,3)--(5,3)--(5,0)--(7,0)--(7,4)--(0,4)--cycle;
				\draw[step=1,thin] (0,0) grid (7,4);		
				\draw[ultra thick] (0,3)--(5,3)--(5,0);
				
				\node at (2.5,-1) {$H_{j,k}^w$};

				\draw[decoration={brace,raise=5pt},decorate]
				(0,4) -- node[above=5pt] {$w$} (5,4);
				\draw[decoration={brace,raise=15pt},decorate]
				(0,4) -- node[above=15pt] {$j$} (7,4);

				\draw[decoration={brace,raise=5pt},decorate]
				(7,3) -- node[right=5pt] {$k$} (7,0);

			\end{scope}
			
			\begin{scope}[xshift = -7cm, yshift=-8cm]
				\fill[color=gray!20] (0,2)--(5,2)--(5,0)--(7,0)--(7,4)--(0,4)--cycle;
				\draw[step=1,thin] (0,0) grid (7,4);		
				\draw[ultra thick] (0,3)--(0,2)--(5,2)--(5,0);

				\node at (2.5,-1) {$H_{j,k-1}^w$};
				
			\end{scope}
			
			\begin{scope}[xshift=7cm, yshift=-8cm]
				\fill[color=gray!20] (4,0)--(7,0)--(7,4)--(0,4)--(0,3)--(4,3)--cycle;
				\draw[step=1,thin] (0,0) grid (7,4);		
				\draw[ultra thick] (0,3)--(4,3)--(4,0)--(5,0);

				\node at (2.5,-1) {$H_{j,k}^{w-1}$};
				
			\end{scope}

			\draw[->] (1,-1.5) -- (-4cm, -3.5cm) node[midway, above, xshift=-1.5cm] {$\displaystyle \frac{[k]_q}{[k]_q - [w]_q}$};
			\draw[->] (3.5,-1.5) -- (8cm, -3.5cm) node[midway, above, xshift=2cm] {$\displaystyle - \frac{[w]_q}{[k]_q - [w]_q}$};
		\end{tikzpicture}
		\caption{A triple $(h_0,h_1,h_2)$ used in \textsf{Step 2} of the proof of Theorem~\ref{main_1_1}}\label{fig_modular_law_step_2}
	\end{figure}
\end{proof}

\begin{remark}\label{rmk_first_stage_network}
	The first step can be encoded by a weighted planar network. Let $h \colon [j]\to[2n]$ be a nonconstant abelian Hessenberg function of index $j$, and put
	\[
	m=\min\{i\in[j-1]\mid h(i) < h(i+1)\}
	\]
	be the length of the initial constant interval of $h$.
	The initial vertex is $(h(m),m)$. Each vertex $(u,v)$ represents the Hessenberg function
	\[
	(\underbrace{u,\dots,u}_v,h(v+1),\dots,h(j)).
	\]
	Define
	\begin{equation}\label{eq_axy}
		a_{u,v}=\max\{h(v)-u+1,0\}
		\qquad(u\ge n+1,\ 1\le v\le j).
	\end{equation}
	At a vertex $(u,v)$ with $v<j$, the edges
	\[
	\begin{aligned}
		(u,v)&\longrightarrow(u+1,v+1),
		&\quad&\frac{[a_{u+1,v+1}]_q}{[v+1]_q},\\
		(u,v)&\longrightarrow(u,v+1),
		&&\frac{[v+1]_q-[a_{u+1,v+1}]_q}{[v+1]_q}
	\end{aligned}
	\]
	carry the indicated weights.
	At every vertex $(u,v)$ with $v<j$ reachable from the initial vertex by a path of nonzero weight, we have $n\le u\le h(v+1)$.
	If $u<h(v+1)$, the two weights are precisely the
	coefficients in~\eqref{eq_modular_law_step1}, with
	$x=1$ and $b=h(v+1)-u-1$.
	If $u=h(v+1)$, only the edge to $(u,v+1)$ remains,
	with weight $1$, and the represented function is unchanged.
	Every terminal state $(u,j)$ represents $H_{j,k}$
	with $k=2n-j-u$.
	Its coefficient is the sum of the weights of all
	paths from the initial vertex to that terminal vertex,
	where a path weight is the product of its edge weights.
\end{remark}

We illustrate the proof of Theorem~\ref{main_1_1} for $j=4$ and $n=10$ in the following example.
\begin{example}\label{example_planar_network_1}
	Let $n=10$ and let $h:[4]\to[20]$ be of index $4$ given by
	$h=(11,12,13,14)$.
	Let $H$ be the corresponding Hessenberg space.
	For $u\ge11$ and $1\le v\le4$, the values of $a_{u,v}$
	are as follows.	
	\begin{center}
		\begin{tabular}{c|cccc}
			\backslashbox{$u$}{$v$}
			&\makebox[3em]{$1$}&\makebox[3em]{$2$}&\makebox[3em]{$3$}
			&\makebox[3em]{$4$}\\
			\hline
			$11$ & $1$ & $2$ & $3$ & $4$ \\
			$12$ & $0$ & $1$ & $2$ & $3$\\
			$13$ & $0$ & $0$ & $1$ & $2$\\
			$14$ & $0$ & $0$ & $0$ & $1$\\
			$\vdots$ & $0$ & $0$ & $0$ & $0$ \\
		\end{tabular}
	\end{center}%
	For instance, $a_{13,3} = \max\{h(3)-13+1,0\} = 1$, $a_{14,1} = \max\{h(1)-14+1,0\} = 0$. This leads to the planar network in Figure~\ref{fig_planar_network1}.
	Since $h(1) < h(2)$, we start at $(h(1),1) = (11,1)$. We place the weight of each step above the corresponding arrow.
	\begin{figure}
		{\pgfmathtruncatemacro{\n}{10}%
			\pgfmathtruncatemacro{\twoN}{2*\n}%
			\begin{tikzpicture}[scale=1.7]
				\foreach \x in {10, 11, 12, 13, 14, 15, 16}{
					\draw[gray] (-0.5, \twoN-\x) -- (4.5, \twoN -\x) node[at start, left] {$\x$};
				}
				\foreach \y in {0,1,2,3,4}{
					\draw[gray] (\y, 3.5)--(\y, 10.5) node[at end, above] {$\y$};
				}
				
				\draw[ultra thick] (0,10)--(0,9)--(1,9)--(1,8)--(2,8)--(2,7)--(3,7)--(3,6)--(4,6)--(4,4);
				
				\draw[->, thick, blue] (1,9)--(2,8) node[midway, color=red,above] {$\frac{[1]_q}{[2]_q}$};
				\draw[->, blue, thick] (1,9)--(2,9) node[midway, color=red,above] {$\frac{[2]_q - [1]_q}{[2]_q}$};
				
				\draw[->, blue, thick] (2,9)--(3,8) node[midway, color=red,above] {$\frac{[2]_q}{[3]_q}$};
				\draw[->, blue, thick] (2,9)--(3,9) node[midway, color=red,above] {$\frac{[3]_q - [2]_q}{[3]_q}$};
				
				\draw[->, blue, thick] (3,9)--(4,8) node[midway, color=red,above] {$\frac{[3]_q}{[4]_q}$};
				\draw[->, blue, thick] (3,9)--(4,9) node[midway, color=red,above] {$\frac{[4]_q - [3]_q}{[4]_q}$};
				
				\draw[->, blue, thick] (2,8)--(3,7) node[midway, color=red,above] {$\frac{[1]_q}{[3]_q}$};
				\draw[->, blue, thick] (2,8)--(3,8) node[midway, color=red,above] {$\frac{[3]_q - [1]_q}{[3]_q}$};
				
				\draw[->, blue, thick] (3,8)--(4,7) node[midway, color=red,above] {$\frac{[2]_q}{[4]_q}$};
				\draw[->, blue, thick] (3,8)--(4,8) node[midway, color=red,above] {$\frac{[4]_q-[2]_q}{[4]_q}$};
				
				\draw[->, blue, thick] (3,7)--(4,6) node[midway, color=red,above] {$\frac{[1]_q}{[4]_q}$};
				\draw[->, blue, thick] (3,7)--(4,7) node[midway, color=red,above] {$\frac{[4]_q - [1]_q}{[4]_q}$};
				
				\node[circle, inner sep =0.2em, fill=black, label={0:$\mathsf{P}_{H_{4,2}}$}] at (4,6) {};
				\node[circle, inner sep =0.2em, fill=black, label={0:$\mathsf{P}_{H_{4,3}}$}] at (4,7) {};
				\node[circle, inner sep =0.2em, fill=black, label={0:$\mathsf{P}_{H_{4,4}}$}] at (4,8) {};
				\node[circle, inner sep =0.2em, fill=black, label={0:$\mathsf{P}_{H_{4,5}}$}] at (4,9) {};
		\end{tikzpicture}}
		\caption{The planar network for the Hessenberg function $h = (11, 12, 13, 14)$}\label{fig_planar_network1}
	\end{figure}
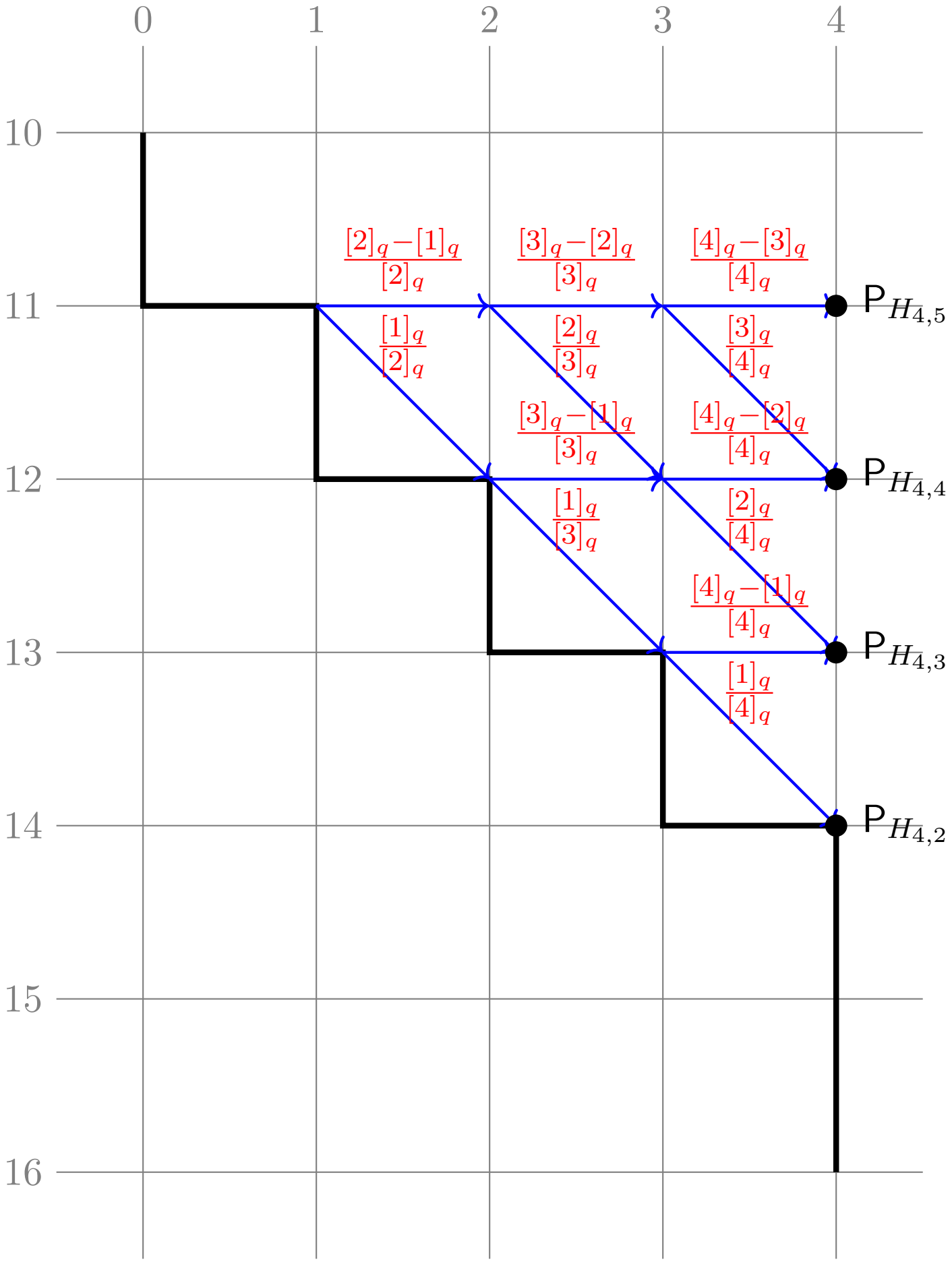
	Therefore, we have
	\[
	\begin{split}
		\mathsf{P}_{H}(q)
		&  =
		\frac{[2]_q-[1]_q}{[2]_q}
		\bigg\{
		\frac{[3]_q - [2]_q}{[3]_q}
		\left(
		\frac{[4]_q - [3]_q}{[4]_q} \mathsf{P}_{H_{4,5}}(q)
		+ \frac{[3]_q}{[4]_q} \mathsf{P}_{H_{4,4}}(q)
		\right) \\
		& \qquad \qquad \qquad + \frac{[2]_q}{[3]_q}
		\left(
		\frac{[4]_q - [2]_q}{[4]_q} \mathsf{P}_{H_{4,4}}(q)
		+ \frac{[2]_q}{[4]_q} \mathsf{P}_{H_{4,3}}(q)
		\right)
		\bigg\} \\
		& \qquad +
		\frac{[1]_q}{[2]_q}
		\bigg\{
		\frac{[3]_q-[1]_q}{[3]_q}
		\left(
		\frac{[4]_q - [2]_q}{[4]_q} \mathsf{P}_{H_{4,4}} (q)
		+ \frac{[2]_q}{[4]_q} \mathsf{P}_{H_{4,3}}(q)
		\right) \\
		& \qquad \qquad \qquad + \frac{[1]_q}{[3]_q}
		\left(
		\frac{[4]_q-[1]_q}{[4]_q} \mathsf{P}_{H_{4,3}} (q)
		+ \frac{[1]_q}{[4]_q} \mathsf{P}_{H_{4,2}}(q)
		\right)
		\bigg\}.
	\end{split}
	\]
	Repeated application of~\eqref{eq_H_jkw} expresses
	$\mathsf P_{H_{4,5}}(q)$ as a linear combination of
	$\mathsf P_{H^w_{4,4}}(q)$ for $0\le w\le4$,
	as shown in Figure~\ref{fig_H_jkw_example}.
	Applying the first stage to these terminal extended shapes
	then gives an expansion in
	$\mathsf P_{H_{4,k}}(q)$ for $0\le k\le4$.
	\begin{figure}
		\centering
		\begin{tikzpicture}[yscale=2.3, xscale=2.3]
			\node (454) at (0,0) {$H_{4,5}^4$};
			\node (444) at (0,-1) {$H_{4,4}^4$};
			\node (453) at (1,0) {$H_{4,5}^3$};
			\draw[->] (454)--(444) node[pos=0.3, left] {\scriptsize $\frac{[5]_q}{[5]_q - [4]_q}$};
			\draw[->] (454)--(453) node[pos=0.3, above] {\scriptsize $\frac{-[4]_q}{[5]_q - [4]_q}$};
			
			\node (443) at (1,-1) {$H_{4,4}^3$};
			\draw[->] (453)--(443) node[pos=0.3, left] {\scriptsize$\frac{[5]_q}{[5]_q - [3]_q}$};
			\node (452) at (2,0) {$H_{4,5}^2$};
			\draw[->] (453)--(452) node[pos=0.3, above] {\scriptsize$\frac{-[3]_q}{[5]_q - [3]_q}$};

			\node (442) at (2,-1) {$H_{4,4}^2$};
			\draw[->] (452)--(442) node[pos=0.3, left] {\scriptsize$\frac{[5]_q}{[5]_q - [2]_q}$};
			\node (451) at (3,0) {$H_{4,5}^1$};
			\draw[->] (452)--(451) node[pos=0.3, above] {\scriptsize$\frac{-[2]_q}{[5]_q - [2]_q}$};
			\node (441) at (3,-1) {$H_{4,4}^1$};
			\draw[->] (451)--(441) node[pos=0.3, left] {\scriptsize$\frac{[5]_q}{[5]_q - [1]_q}$};
			\node (450) at (4,0) {$H_{4,5}^0 = H_{4,0}$};
			\draw[->] (451)--(450) node[pos=0.3, above] {\scriptsize$\frac{-[1]_q}{[5]_q - [1]_q}$};
		\end{tikzpicture}
		\caption{Computation of $\mathsf{P}_{H_{4,5}}(q)$ in Example~\ref{example_planar_network_1}}\label{fig_H_jkw_example}
	\end{figure}
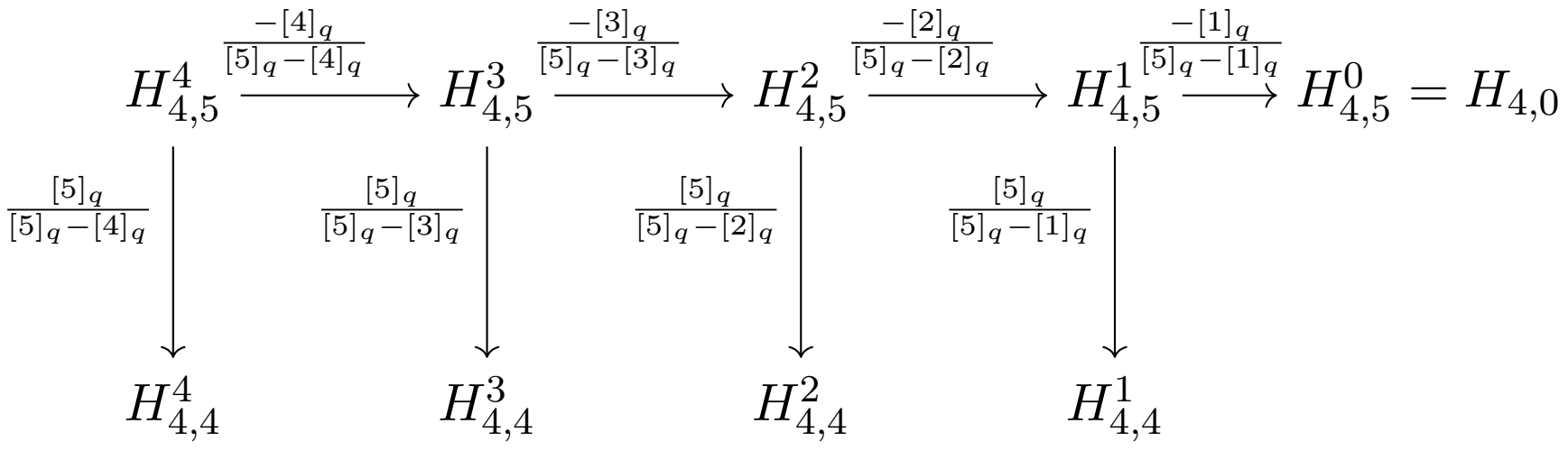
\end{example}

We now reduce the nonabelian square-zero case to two abelian
Hessenberg spaces of the same index by varying only the first entry of the Hessenberg function.
Hence, using Theorem~\ref{main_1_1}, we can extend the calculations to the square-zero ideals.

\begin{lemma}\label{lem_square_zero_abelianization}
	Let $H_h$ be square-zero but not abelian, of index $j$.
	For $h(1)\le t\le n+1$, define
	\[
	h^{(t)}=(t,h(2),\ldots,h(j)),
	\]
	where $h^{(t)}=(t)$ if $j=1$.
	These functions all have index $j$, and
	\begin{equation}\label{eq_square_zero_abelianization}
		\mathsf P_h(q)
		=q^{-(n-h(1))}\bigl([n-h(1)+1]_q\mathsf P_{h^{(n)}}(q)
		-[n-h(1)]_q\mathsf P_{h^{(n+1)}}(q)\bigr).
	\end{equation}
	Both spaces on the right are abelian and have index $j$.
\end{lemma}

\begin{proof}
	Nonabelianness and Lemma~\ref{lem_square_zero_criterion} give
	$1\le j\le h(1)<n$. If $j\ge2$, the same lemma gives
	$h(2)\ge2n-h(1)\ge n+1$; if $j=1$, we use $n+1\le2n-1$.
	Thus all $h^{(t)}$ are Hessenberg functions of index $j$.
	Moreover, the first entries of $h^{(n)}$ and $h^{(n+1)}$ are at least
	$n$, so both are abelian.
	
	The set $\Phi_{I_h}^+$ is
	$s_k$-stable for every $h(1)<k\le n$: for $k<n$, the reflection
	exchanges $e_k,e_{k+1}$, while $s_n$ exchanges $e_1-e_n,e_1+e_n$;
	in both cases it preserves the remaining root set and fixes $\Phi_{I_h}^+$.
	Hence $I_h$, and therefore $H_h=I_h^\perp$, is
	$P_{\alpha_k}$-stable for these $k$.
	Hence, by Proposition~\ref{prop_AN_triples}, the result follows.
\end{proof}

\begin{theorem}\label{thm_square_zero_L_reduction}
	Let $H$ be a type $C_n$ Hessenberg space of index $j$, and put
	$I=H^\perp$. The following conditions are equivalent:
	\begin{enumerate}
		\item $\lambda_I=2^r1^{2n-2r}$ for some $0\le r\le n$.
		\item There uniquely exist $c_k(q)\in\mathbb Q(q)$ such that
		\begin{equation}\label{eq_square_zero_L_expansion}
			\mathsf P_H(q)
			=\sum_{k=0}^{\min\{j,n-j\}}c_k(q)\mathsf P_{H_{j,k}}(q).
		\end{equation}
		\item $\mathsf P_H(q)$ belongs to the $\mathbb Q(q)$-span of
		\[
		\{\mathsf P_{H_{j, k}}(q):0\le j\le n,\ 0\le k\le n-j\}.
		\]
	\end{enumerate}
	When these conditions hold, the coefficients in
	\eqref{eq_square_zero_L_expansion} are unique and can be computed
	by finitely many applications of the modular law without changing
	the index.
\end{theorem}

\begin{proof}
	Assume that (1) holds. Lemma~\ref{lem_square_zero_criterion} says that $H$
	is square-zero. If $H$ is abelian, (2) follows from Theorem~\ref{main_1_1}.
	Otherwise, Lemma~\ref{lem_square_zero_abelianization}
	expresses $\mathsf P_H(q)$ in terms of two abelian Hessenberg
	spaces of the same index $j$.
	By Lemma~\ref{l_lambda_Ijk}, the associated orbits of the $H_{j,k}$
	in (2) are pairwise distinct. Therefore,  Lemma~\ref{lem_distinct_orbits_independent} gives uniqueness of the coefficients.
	Thus (1) implies (2).
	The implication (2)$\implies$(3) is immediate.

	For (3)$\implies$(1), assume that (3) holds.
	By Theorem~\ref{thm PS}, there exists an irreducible character $\chi$ occurring in $\mathsf P_H(q)$ whose Springer orbit is $\mathcal O_I$.
	By (3), $\chi$ must occur in $\mathsf P_{H_{j,k}}(q)$ for some $(j,k)$.
	The support property in Theorem~\ref{thm PS} gives
	\[
	\mathcal O_I\subseteq\overline{\mathcal O_{(H_{j,k})^{\perp}}}
	\subseteq\mathcal N_2.
	\]
	Here, the second inclusion holds since $(H_{j,k})^{\perp}$ consists of square-zero matrices. Lemma~\ref{lem_square_zero_criterion} now gives (1).
\end{proof}

\begin{theorem}\label{thm_coeff}
	Let $H$ be a Hessenberg space of index $j$ with Hessenberg function $h$, and suppose that $x^2=0$ for every $x\in H^\perp$.
	For $0\leq k\leq \min \{j, n-j\}$, the coefficients in~\eqref{eq_square_zero_L_expansion} are given by
	\begin{equation}\label{eq_coeff}
		c_k(q)=c_k(h;q)=q^{jk}\sum_{\ell=0}^{\min\{j,n-j\}-k}(-1)^\ell
		q^{\binom{\ell}{2}}\qbinom{j+1}{\ell}\,\frac{1}{[j]_q!}
		\prod_{i=1}^{j}\frac{q^{\,h(i)+j-2n}-q^{\,i-(k+\ell)}}{1-q}.
	\end{equation}
\end{theorem}

\begin{proof}
	Fix \(0\le k\le \min\{j,n-j\}\). By Theorem~\ref{thm_square_zero_L_reduction},
	the expansion~\eqref{eq_square_zero_L_expansion} is obtained by
	successive applications of the modular law at fixed index \(j\).
	Comparing the coefficients of \(\mathsf P_{H_{j,k}}(q)\) in the modular
	law of Theorem~\ref{thm_PS_modular} for each triple in this reduction gives
	\[
	(1+q)c_k(h_1;q)=q\,c_k(h_0;q)+c_k(h_2;q).
	\]
	On the basis $L$-shapes, uniqueness gives \(c_k(h_{j,t};q)=\delta_{kt}\).
	It therefore suffices to show that the right-hand side of~\eqref{eq_coeff}
	\textup{(i)} satisfies this modular law and \textup{(ii)} equals
	\(\delta_{kt}\) at \(h_{j,t}\) for every \(0\le t\le \min\{j,n-j\}\).
	
	\smallskip\textsf{Step 1. Modular law.}
	For fixed \(\ell\), the factor outside the product in~\eqref{eq_coeff}
	and all denominators are independent of \(h\). We check the numerators
	\(q^{h(i)+j-2n}-q^{i-k-\ell}\) at the entries that change.
	By Proposition~\ref{prop_modular_law_in_C}, either entry \(i\)
	increases twice (Case 1), or entries \(i,i+1\) start equal and increase once each,
	first at \(i+1\) and then at \(i\) (Case 2). Set \(x=q^{h_0(i)+j-2n}\) and
	\(y=q^{i-k-\ell}\). The products of the numerators at the changing entries
	are as follows.
	\begin{center}
		\begin{tabular}{l|ccc}
			Case (entries) & $h_0$ & $h_1$ & $h_2$ \\ \midrule
			Case 1 ($i$)    & $x-y$ & $qx-y$ & $q^2x-y$ \\
			Case 2 ($i, i+1$) & $(x-y)(x-qy)$ & $q(x-y)^2$ & $q(x-y)(qx-y)$
		\end{tabular}
	\end{center}
	The first row satisfies \(q(x-y)+(q^2x-y)=(1+q)(qx-y)\).
	For the second row, multiply
	\((x-qy)+(qx-y)=(1+q)(x-y)\) by \(q(x-y)\).
	Multiplying by the common factors and summing over \(\ell\) proves
	\textup{(i)}.
	
	\smallskip\noindent\textsf{Step 2. L-shapes.}
	Let \(h=h_{j,t}\), where \(0\le t\le \min\{j,n-j\}\). Then \(h(i)+j-2n=-t\) for
	\(1\le i\le j\), so
	\[
	\frac{1}{[j]_q!}
	\prod_{i=1}^{j}\frac{q^{-t}-q^{\,i-k-\ell}}{1-q}=
	\begin{cases}
		q^{-jt}\qbinom{j+t-k-\ell}{j}, & k+\ell\le t,\\[3pt]
		0, & k+\ell>t.
	\end{cases}
	\]
	In the case $k+\ell > t$, the factor with \(i=k+\ell-t\) vanishes.
	Thus the right-hand side of~\eqref{eq_coeff} is zero if \(t<k\).
	If \(t\ge k\), only the terms
	with \(0\le\ell\le t-k\) contribute, and the right-hand side of~\eqref{eq_coeff} becomes
	\begin{align*}
		&q^{j(k-t)}\sum_{\ell=0}^{t-k}(-1)^\ell q^{\binom{\ell}{2}}
		\qbinom{j+1}{\ell}\qbinom{j+t-k-\ell}{j}\\
		&\qquad=q^{j(k-t)}[z^{t-k}]\left(\prod_{i=0}^{j}(1-q^i z)\right)
		\left(\sum_{p\ge0}\qbinom{j+p}{j}z^p\right)\\
		&\qquad=q^{j(k-t)}[z^{t-k}]\,1=\delta_{kt}.
	\end{align*}
	Here \([z^{t-k}]\) denotes the coefficient of \(z^{t-k}\), and the two factors
	are reciprocal by the \(q\)-binomial theorem. This proves \textup{(ii)}
	and hence~\eqref{eq_coeff}.
\end{proof}

The following example shows that an expansion coefficient \(c_k(h;1)\) can be negative even when \(H\) is abelian.
\begin{example}
	In type \(C_3\), the Hessenberg function \(h=(3)\) of index \(j=1\)
	corresponds to the abelian Hessenberg space \(H_{1,2}\).
	Since \(h(1)+j-2n=-2\) and \(\min\{j,n-j\}=1\),
	formula~\eqref{eq_coeff} gives
	\begin{align*}
		c_0(h;q)
		&= \frac{q^{-2}-q}{1-q}
		- [2]_q\frac{q^{-2}-1}{1-q}
		= \frac{[3]_q-[2]_q^2}{q^2}
		= -\frac{1}{q},\\
		c_1(h;q)
		&= q\,\frac{q^{-2}-1}{1-q}
		= \frac{1+q}{q}.
	\end{align*}
	In particular, \(c_0(h;1)=-1\) and \(c_1(h;1)=2\) (cf.~\eqref{eq_H_jkw}).
\end{example}


\section{Green functions and a system of linear equations}
\label{s preliminaries ii}

For $G$ of type $C_n$, the algorithm of Theorem~\ref{main_1_1} expresses the graded character of each abelian Hessenberg space as a linear combination of characters of $L$-shaped Hessenberg spaces. In the remaining sections, we compute these characters $\mathsf P_{H_{j,k}}(q)$ for $0\le j\le n$ and $0\le k\le\min\{j,n-j\}$.

When $j=0$, we necessarily have $k=0$.
In this case, $H_{0,0}=\mathfrak g$ and
$X_{H_{0,0}}(s)=G/B$.
Since the dot action of $W$ on $H^*(G/B)$ is trivial, $\mathsf P_{H_{0,0}}(q)=p_{G/B}(q)\chi_0$.
We therefore assume $j\geq 1$ in the calculations.

We first derive a system of linear equations relating the graded multiplicities in \(\mathsf P_{H_{j,k}}(q)\) to the cohomology of Hessenberg ideal fibers.
We then describe the Green functions that form the coefficient matrix of this system, beginning with the column indexed by the zero orbit, whose entries are determined by the fake degrees of \(W(C_n)\). We also give an explicit formula for the inverse of the normalized matrix.

\subsection{A linear system for graded multiplicities}
\label{s system}

By Lemma~\ref{l_lambda_Ijk}, the orbit associated with $I_{j,k}$ is
$\mathcal O_{2^{j+k}1^{2n-2(j+k)}}$ for $0\le k\le\min\{j,n-j\}$.
Every orbit in its closure consists of square-zero elements.
We therefore consider the orbits $\mathcal O_{2^a1^{2n-2a}}$
for $0\le a\le n$.

\begin{proposition}  For $0 \leq a \leq n$, let $d_a$ denote the dimension of the orbit $\mathcal O_{2^a1^{2n-2a}}$. Then
	\[
	d_a = a(2n+1)-a^2.
	\]
\end{proposition}

\begin{proof}
	For $x\in\mathcal O_{d_1\cdots d_N}$, by \cite[Theorem~6.1.3]{ColMcG93}, we have
	\[
	\dim C_G(x)
	=\frac{1}{2}\left(\sum_i s_i^2+\sum_{i\text{ odd}} r_i\right),
	\]
	where $s_i\colonequals |\{j\mid d_j\ge i\}|$ and $r_i\colonequals |\{j\mid d_j=i\}|$.
	For $x\in\mathcal O_{2^a1^{2n-2a}}$, we have
	$\dim C_G(x)=2n^2+n-2an+a^2-a$. Thus
	\[
	\dim\mathcal O_{2^a1^{2n-2a}}
	=2n^2+n-\dim C_G(x)
	=a(2n+1)-a^2. \qedhere
	\]
\end{proof}

Set $m=j+k$, $H=H_{j,k}$, and $I=I_{j,k}=H_{j,k}^{\perp}$, and let
$P$ be the stabilizer of $H$ in $G$.
By Lemma~\ref{l_lambda_Ijk}, the map
\[
\mu \colon G \times ^PI \rightarrow \mathcal N
\]
has image \(\overline{\mathcal O}_{2^m1^{2n-2m}}\). Write
\[
\begin{split}
	c&=c_{j,k}=\dim I=\binom{j+1}{2}+jk,\qquad
	e=e_{j,k}=\dim(P/B),\\
	N&=N_{j,k}=\dim(G\times^P I)=n^2-e+c.
\end{split}
\]

Let $\mu_{I,B}\colon G\times^B I\to\mathcal N$ be the map of
Section~\ref{subsec_Hess_fibers}.
It factors through $\mu$ via the projection
$\pi\colon G\times^B I\to G\times^P I$ with fiber $P/B$.
By~\cite[(6.5)]{PreSom25},
\[
R(\mu_{I,B})_*\mathbb C[N+e]
\simeq R\mu_*\mathbb C[N]\otimes H^*(P/B)[e].
\]
Consequently, every simple perverse constituent for $\mu$ also
occurs, up to shift, for $\mu_{I,B}$. By Theorem~\ref{thm PS} and the
description of the image of $\mu$, the decomposition theorem gives
\begin{equation} \label{e decomp I}
	R\mu_* \underline{\mathbb C}[N ] \simeq \left(\bigoplus _{0 \leq s \leq m} \mathrm{IC}_{\mathcal O_{2^s1^{2n-2s}}} (\mathcal E_{\phi_0})\otimes A_{I,s} \right) \oplus \left(\bigoplus _{\substack{2 \leq s \leq m\\[3pt] s  \text{ even }}} \mathrm{IC}_{\mathcal O_{2^s1^{2n-2s}}}(\mathcal E_{\phi_1}) \otimes A'_{I,s} \right)
\end{equation}
in the $G$-equivariant derived category of constructible sheaves on $\mathcal N$. Here, \(A_{I,s} = \bigoplus_i A_{I,s}^i \) is a graded vector space for
\(0\le s\le m\), and \(A'_{I,2t} = \bigoplus_i (A'_{I,2t})^i\) is a graded vector space for
\(2\le 2t\le m\).
Define
\[
F_{I,s}(q)=\sum_i\dim A_{I,s}^i q^{i/2},
\quad
F'_{I,2t}(q)=\sum_i\dim (A'_{I,2t})^i q^{i/2}.
\]
Then $F_{I,s}$ and $F'_{I,2t}$ are palindromic with respect to  zero.

For  $x \in \mathcal O_{2^r1^{2n-2r}}$, the component group $A(x)$ is $\mathbb Z/2\mathbb Z$ if $r$ is positive and even, and is trivial otherwise (cf. Section~\ref{subsec_Springer_corresp}).
Let $\phi_0 \in \mathrm{Irr}(A(x))$ denote the  trivial character, and denote by $\phi_1 \in \mathrm{Irr}(A(x))$   the  nontrivial character when $r$ is positive and even.
As in Section~\ref{s introduction},
denote by $\chi_r$ the irreducible character of $W$ corresponding to $(\mathcal O_{2^r1^{2n-2r}}, \mathcal E_{\phi_0})$ and by $\chi_{2t}'$ the irreducible character of $W$ corresponding to $(\mathcal O_{2^{2t}1^{2n-4t}}, \mathcal E_{\phi_1})$.
The factor $H^*(P/B)[e]$ in the comparison above contributes
$q^{-e/2}p_{P/B}(q)$. Thus Theorem~\ref{thm PS} gives
\begin{equation} \label{e F to f}
	\begin{split}
		f_{\chi_r}^H(q) &= q^{\dim (H/\mathfrak b)/2} q^{-e/2} p_{P/B}(q) F_{I,r}(q)\quad (0 \le r \le m)\\
		f_{\chi_{2t}'}^H(q) &= q^{\dim (H/\mathfrak b)/2} q^{-e/2} p_{P/B}(q) F_{I,2t}'(q) \quad (2 \le 2t \le m).
	\end{split}
\end{equation}
Here, $\dim (H/\mathfrak b) = n^2 - c$.

Set
\begin{equation} \label{e variables}
	\begin{split}
		& X_r\colonequals  (\mathcal O_{2^r1^{2n-2r}}, \mathcal E_{\phi_0})  \quad (0 \leq r \leq n), \\
		& X_{2t}'\colonequals (\mathcal O_{2^{2t}1^{2n-4t}}, \mathcal E_{\phi_1})   \quad (2 \leq  2t \leq n).
	\end{split}
\end{equation}

For $0 \le r \le n$, take $x \in \mathcal O_{2^r1^{2n-2r}}$ and define
\begin{equation} \label{e def K1}
	\begin{split}
		K_{X_s, X_r}
		&\colonequals \sum_{  j  } (\phi_0:  \mathcal H^{j}_x( \mathrm{IC}_{\mathcal O_{2^s1^{2n-2s}}}(\mathcal E_{\phi_0})) )q^{j/2} \quad (r \le s \le n), \\
		K_{X_{2t}', X_r} &\colonequals
		\sum_{  j  } (\phi_0:  \mathcal H^{j}_x( \mathrm{IC}_{\mathcal O_{2^{2t}1^{2n-4t}}}(\mathcal E_{\phi_1}) ))q^{j/2} \quad (r \le 2t \le n \text{ with }t \ge 1).
	\end{split}
\end{equation}
Here, the sum is over $j \in [-d_s, -d_r)$ for $s>r$  and over $j \in [-d_{2t}, -d_r)$ for $2t>r$, respectively. The diagonals are given by \begin{equation} \label{e diagonal 1}
	K_{X_s,X_s}=q^{-d_s/2}\end{equation}
because the IC stalk occurs in degree $-d_{s}$.

For $2 \le 2u \le n$, take $x \in \mathcal O_{2^{2u}1^{2n-4u}}$ and  define
\begin{equation} \label{e def K2}
	\begin{split}
		K_{X_s, X_{2u}'} &\colonequals \sum_{  j  } (\phi_1:  \mathcal H^{j}_x( \mathrm{IC}_{\mathcal O_{2^s1^{2n-2s}}}(\mathcal E_{\phi_0}))  )q^{j/2} \quad (2u \le s \le n),\\
		K_{X_{2t}', X_{2u}'}  &\colonequals \sum_{  j  } (\phi_1:  \mathcal H^{j}_x( \mathrm{IC}_{\mathcal O_{2^{2t}1^{2n-4t}}}(\mathcal E_{\phi_1})  )) q^{j/2} \quad (2u \le 2t \le n).
	\end{split}
\end{equation}
Here, the sum is over $j \in [-d_s, -d_{2u})$ for $s >2u$  and over $j \in [-d_{2t}, -d_{2u})$  for $t>u$, respectively. The diagonals are given by \begin{equation} \label{e diagonal 2}
	K_{X_{2t}',X_{2t}'}=q^{-d_{2t}/2}
\end{equation}
because the IC stalk occurs in degree $-d_{2t}$.

We order the row and column labels by decreasing orbit rank, placing $X_{2t}$ immediately before $X'_{2t}$ at each positive even rank $2t$. With this ordering, $K$ is upper triangular.

For $x \in \mathcal N$, write
\[
\mathcal P_x^I \colonequals \mu^{-1}(x)
= \{ gP \in G/P \mid \operatorname{Ad}(g^{-1}) x \in I \}.
\]
Define
\begin{align*}
	G_{I,r}(q)
	&=\sum_i(\phi_0:H^i(\mathcal P_x^I))q^{i/2}
	&&(x\in\mathcal O_{2^r1^{2n-2r}}, 0\le r\le m),\\
	G'_{I,2u}(q)
	&=\sum_i(\phi_1:H^i(\mathcal P_x^I))q^{i/2}
	&& (x\in\mathcal O_{2^{2u}1^{2n-4u}}, 2\le 2u\le m).
\end{align*}
The projection \(\mathcal B_x^I\to\mathcal P_x^I\) has fiber \(P/B\). Hence, the corresponding graded multiplicities for~\(\mathcal B_x^I\) are \(p_{P/B}(q)G_{I,r}(q)\) and
\(p_{P/B}(q)G'_{I,2u}(q)\), respectively.

From \eqref{e decomp I}, we get a system of linear equations in $F_{I,s}$ for $0 \leq s \leq m$, and $F_{I,2t}'$ for $2 \leq 2t\leq m$:

\begin{align}
	q^{-N/2}G_{I,r} &= \sum_{s=r}^m K_{X_s, X_r} F_{I,s} + \sum_{\substack{1 \le t \le \lfloor m/2 \rfloor \\
			2t \ge r}} K_{X_{2t}', X_r}F_{I,2t}' && (0 \leq r \leq  m),  \label{e system I}  \\
	q^{-N/2}G_{I,2u}' &=\sum_{s=2u}^m K_{X_s, X_{2u}'} F_{I,s} + \sum_{t=u}^{\lfloor m/2 \rfloor} K_{X_{2t}', X_{2u}'}F_{I,2t}' && (2 \leq 2u\leq  m).  \label{e system2 I}
\end{align}

The entries of \(K\) are independent of \(I\) (see \cite[Remark~4.5]{PreSom25}). In Sections~\ref{s Hor} and~\ref{s L shape}, we apply~\eqref{e system I} and
\eqref{e system2 I} to \(I_{a,0}\) and \(I_{a-1,1}\), respectively.
Once the left-hand sides are known, the degree bounds for the IC stalks on smaller orbits and the symmetry of \(F_{I,s}\) and
\(F'_{I,2t}\) determine the multiplicities and the Green functions simultaneously (see Lemmas~\ref{l KK vanishing} and~\ref{l K unique}).

\subsection{Green functions for square-zero orbits} \label{s fake degree}

We begin with the column of \(K\) indexed by the Springer pair
\(X_0\) of the zero orbit.
Its entries are determined by the fake degrees of \(W(C_n)\)
(see \cite{Car93}).
The \emph{fake degree} of $\rho\in \mathrm{Irr}(W)$ is
the polynomial whose coefficient of $q^d$ is the multiplicity of $\rho$
in the degree-$d$ component of the coinvariant algebra of $W$.

For a partition $\alpha=(\alpha_1,\dots,\alpha_m)$ of $a$, define
\[
\begin{split}
	b(\alpha) \colonequals \sum_{i=1}^m (i-1)\alpha_i \quad \text{ and }\quad
	\SYT(\alpha)(q) \colonequals \frac{q^{b(\alpha)}[a]_q!}{\prod_{c \in \alpha}[h_c]_q}.
\end{split}
\]
Here, we identify $\alpha$ with the Young diagram of shape $\alpha$, and for each box  $c$ in $\alpha $, $h_c$ denotes the hook length of $c$.

\begin{example} Let $\alpha = (2,2,2,1,1,1) = 2^3 1^3$, a partition of $9$. Then $b(\alpha)= 1 \times 2 + 2 \times 2 + 3 \times 1 + 4\times 1+ 5\times 1=18$.  The hook length $h_c$ for each box $c$ in $\alpha$ and $\SYT(\alpha)$ are given as follows: 	
\[
\ytableausetup{centertableaux, mathmode} \begin{ytableau}
	7&3\\
	6&2\\
	5&1\\
	3\\
	2\\
	1
\end{ytableau}
	\qquad \SYT(\alpha)(q) = \frac{q^{18}[9]_q!}{[7]_q[6]_q[5]_q[3]_q![3]_q!}.
\]
\end{example}

For a bipartition $\lambda=(\alpha,\beta)$ of $n$, define
\[
I_{\lambda}(q) \colonequals \qbinom{n}{|\alpha|}  \,\SYT(\alpha)(q) \,\SYT(\beta)(q) 
	\quad\text{ and }\quad 
\overline{I}_{\lambda}(q) \colonequals q^{-b(\alpha)-b(\beta)}I_{\lambda}(q).
\]
Since transposition preserves hook lengths, we have $\overline{I}_{\lambda}(q) = \overline{I}_{\lambda^{t}}(q)$, where $\lambda^t=(\beta^t,\alpha^t)$.

For bipartitions $\lambda$ of the form $(1^a,1^{n-a})$ or $(\emptyset, 2^t1^{n-2t})$, we have
\begin{equation} \label{e hook}
	\begin{split}
		\overline{I}_{(1^a, 1^{n-a})}(q) = \qbinom{n}{a} \quad
		\text{ and }\quad \overline{I}_{(\emptyset, 2^t1^{n-2t})}(q) =\frac{[n]_q![n-2t+1]_q}{[t]_q![n-t+1]_q!}.
	\end{split}
\end{equation}

\begin{proposition}[{\cite[Theorem~5.3]{St89}}]\label{p stalk at zero}
	Let $\lambda=(\alpha,\beta)$ be a bipartition of $n$.
	The fake degree of the irreducible $W(C_n)$-representation indexed
	by $\lambda$ is $q^{|\beta|}I_\lambda(q^2)$.
\end{proposition}

We now give formulas for the entries of the Green function matrix \(K\)
indexed by the Springer pairs in~\eqref{e variables}. Set
\begin{align}
	A^{(n)}  _{s,r}(q) &\colonequals {n-r \choose {\lfloor \frac{s-r}{2} \rfloor}}_{q}  && (n \geq s \geq r  \geq 0),  \label{e def A}  \\
	B^{(n)}_{t,u}(q) &\colonequals   \frac{[n-2u]_q![n-2t+1]_q}{[t-u]_q![n-t-u+1]_q!} && \left(\lfloor \frac{n}{2} \rfloor \geq t \geq u \geq 0 \right). \label{e def B}
\end{align}
Note that $A ^{(n)}_{s,r}(q) =A^{(n-r)}_{s-r,0}(q)$ and $B^{(n)}_{t,u}(q) =B^{(n-2u)}_{t-u,0}(q) = \overline{I}_{(\emptyset, 2^{t-u}1^{n-2t})}(q)$.

\begin{theorem}\label{main_3} In type $C_n$, the matrix $K$ is given as follows.
	\begin{align*}
		K_{X_s,X_r} &= q^{-d_s/2}A^{(n)} _{s,r}(q^2)
		&& (n \geq s\geq r  \geq 0), \\
		K_{X_{2t}',X_{2u}'} &=q^{-d_{2t}/2}q^{t-u} B^{(n)}_{t,u}(q^2)
		&& (n \geq 2t \geq 2u \geq 2), \\
		K_{X_{2t}', X_0}  & = q^{-d_{2t}/2}q^tB ^{(n)}_{t,0}(q^2)
		&& (n \geq 2t   \geq 2).
	\end{align*}
	Furthermore,
	\begin{align*}
		K_{X_{2t}',X_s} &=0 && (n \geq 2t  \geq s \geq 1), \\
		K_{X_r, X_{2u}'} &=0 && (n \geq r \geq 2u \geq 2).
	\end{align*}
\end{theorem}

We will prove Theorem \ref{main_3} in Propositions~\ref{thm_horizontal} and \ref{thm_L_shaped}.

\begin{remark}
	The stalk at the zero orbit,   $K_{X_r, X_0}, K_{X_{2t}',X_0}$,  is given by fake degrees (\cite{Car93}) and thus the result is compatible with Proposition \ref{p stalk at zero}. Then   $K_{X_{s},X_r}$ can also be obtained from \cite[Theorems~5.1--5.3]{CVX20}.
\end{remark}

Write the matrix $K$ as the product $D \overline{K}$, where $D$ is the diagonal matrix defined by
\[
D_{X_s,X_s} =q^{-d_s/2} \text{ and } D_{X_{2t}',X_{2t}'}=q^{-d_{2t}/2}.
\]
By \eqref{e diagonal 1} and \eqref{e diagonal 2}, the diagonal entries of $\overline{K}$ are 1.
\begin{example}
	In type \(C_3\), order the rows and columns by \(X_3,X_2,X'_2,X_1,X_0\).
	Then Theorem~\ref{main_3} gives
	\[
	\begin{split}
		\overline{K}
		&= \begin{pmatrix}
			1 & \overline{K}_{X_3,X_2} & \overline{K}_{X_3,X_2'} & \overline{K}_{X_3,X_1} & \overline{K}_{X_3,X_0} \\
			0 & 1 & \overline{K}_{X_2,X_2'} & \overline{K}_{X_2,X_1} & \overline{K}_{X_2,X_0} \\
			0 & 0 & 1 & \overline{K}_{X_2',X_1} & \overline{K}_{X_2',X_0} \\
			0 & 0 & 0 & 1 & \overline{K}_{X_1,X_0} \\
			0 & 0 & 0 & 0 & 1
		\end{pmatrix}
		\\
		&=
		\begin{pmatrix}
			1 & A_{3,2}^{(3)}(q^2) & 0 & A_{3,1}^{(3)}(q^2) & A_{3,0}^{(3)}(q^2) \\
			0 & 1 & 0 & A_{2,1}^{(3)} (q^2) & A_{2,0}^{(3)}(q^2) \\
			0 & 0 & 1 & 0 & q B_{1,0}^{(3)}(q^2) \\
			0 & 0 & 0 & 1 & A_{1,0}^{(3)}(q^2) \\
			0 & 0 & 0 & 0 & 1
		\end{pmatrix}
		=
		\begin{pmatrix}
			1 & 1 & 0 & 1+q^2 & 1+q^2+q^4 \\
			0 & 1 & 0 & 1     & 1+q^2+q^4 \\
			0 & 0 & 1 & 0     & q+q^3     \\
			0 & 0 & 0 & 1     & 1         \\
			0 & 0 & 0 & 0     & 1
		\end{pmatrix}.
	\end{split}
	\]
\end{example}

The inverse of $\overline{K}$ is given as follows.
\begin{proposition} \label{p K inverse}  In type $C_n$, the inverse matrix $\overline{L}$ of $\overline{K}$ is given as follows:
	\begin{equation} \label{e L inverse of K}
		\begin{split}
			\overline{L}_{X_s,X_r} & =
			\begin{cases}
				\displaystyle  (-1)^k q^{2\binom{k+1}{2}} \binom{n-r-k}{k}_{q^2} &\text{ if } s-r=2k, \\[5 pt]
				\displaystyle (-1)^{k+1} q^{2\binom{k+1}{2}} \binom{n-r-k-1}{k}_{q^2} &\text{ if } s-r=2k+1,
			\end{cases}     \\
			\overline{L}_{X_{2t}',X_{2u}'} & = (-1)^{t-u}q^{(t-u)^2} \binom{n-t-u}{t-u}_{q^2}, \\
			\overline{L}_{X_{2t}',X_{0}} &= (-1)^{t}q^{t^2} \binom{n-t}{t}_{q^2}.
		\end{split}
	\end{equation}
	The first formula applies for $n \ge s \ge r \ge 0$, the second for $n \ge 2t \ge 2u \ge 2$, and the third for $n \ge 2t \ge 2$.
	All remaining entries vanish.
\end{proposition}

\begin{proof}
	This follows from Lemma \ref{l K inverse}.
\end{proof}

\begin{example}
	With the ordering $X_3, X_2, X_2', X_1, X_0$ in type \(C_3\), formula~\eqref{e L inverse of K} gives
	\[
	\overline{L}=
	\begin{pmatrix}
		1 & -1 & 0 & -q^2 & q^2       \\
		0 &  1 & 0 & -1   & -q^2-q^4  \\
		0 &  0 & 1 &  0   & -q-q^3    \\
		0 &  0 & 0 &  1   & -1        \\
		0 &  0 & 0 &  0   & 1
	\end{pmatrix}.
	\]
	In the first row, the cases \(s-r=2\) and \(s-r=3\) give
	\(\overline{L}_{X_3,X_1} = -q^2\) and
	\(\overline{L}_{X_3,X_0} = q^2\), respectively.
\end{example}


\section{Hessenberg ideal fibers and graded multiplicities}
\label{s comp geometric}

We use the same notation  as in Section \ref{s preliminaries ii}. In this section, we solve the system of linear equations \eqref{e system I} and \eqref{e system2 I} for $I=I_{j,k}$.  Sections~\ref{s Hor} and~\ref{s L shape} deal with the cases when $(j,k)=(a,0)$ or $ (a-1,1)$, respectively.
In doing so, we determine the Green
functions in Theorem~\ref{main_3}. In Section~\ref{s L shape}, we deduce Theorem~\ref{main_1} and prove $M$-positivity for these two families.
Section~\ref{s general Hjk} describes solutions for general $j$ and $k$.   After fixing $j$ and $k$ and increasing the rank from $m=j+k$ to $n$, we compare the component group actions on the Hessenberg ideal fibers and reduce the computations of the graded multiplicities $f^{H_{j,k}}_{\chi}$ in rank $n $ to  those in rank $m$ (Section~\ref{s from m to n}).

\subsection{The family $H_{a,0}$}\label{s Hor}
In this section, we solve the system of equations \eqref{e system I} and \eqref{e system2 I} for $I=I_{a,0}$, where $1 \leq a \leq n$.
In this case, $P$ is the maximal parabolic subgroup of $G$ associated to the simple root $\alpha_a$ and the image of $\mu$ is $\overline{\mathcal O}_{2^{a}1^{2n-2a}}$ and $N$ is equal to $d_a$.

Put $F_{a,s}\colonequals F_{I,s}$, $F_{a,2t}'\colonequals F_{I,2t}'$, $G_{a,r}\colonequals G_{I,r}$, and $G_{a,2u}'\colonequals G_{I,2u}'$.
Then \eqref{e system I} and \eqref{e system2 I} read

\begin{align}
	q^{-d_a/2}G_{a,r} &= \sum_{s = r}^a K_{X_s, X_r} F_{a,s} + \sum_{\substack{1 \le t \le \lfloor a/2 \rfloor \\ 2t \ge r}} K_{X_{2t}', X_r}F_{a,2t}' && (0 \leq r \leq  a), \label{e system} \\
	q^{-d_a/2}G_{a,2u}' &=\sum_{s = 2u}^a K_{X_s, X_{2u}'} F_{a,s} + \sum_{t=u}^{\lfloor a/2 \rfloor}  K_{X_{2t}', X_{2u}'}F_{a,2t}' && (2 \leq 2u\leq  a). \label{e system2}
\end{align}

\begin{proposition}\label{thm_horizontal}
	For $1 \le a \le n$, we get
	\[
	\begin{split}
		F_{a,s} &= q^{-(a-s)(n-a)}  \qbinom{2n-a-s}{a-s} \quad (0 \le s \le a),\\
		F'_{a,2t} &=0 \quad (2 \le 2t \le a).
	\end{split}
	\]
	Furthermore, we get
	\begin{equation}\label{eq_Ksr}
		\overline{K}_{X_s,X_r} = \begin{cases}
			\displaystyle \binom{n-r}{\lfloor \frac{s-r}{2} \rfloor}_{q^2} & \text{ if } s \geq r, \\
			0 & \text{ if } s < r,
		\end{cases}
	\end{equation}
	and $\overline{K}_{X_s, X_{2u}'}=0$ for all $0 \le s \le n$ and $1 \le u \le \lfloor n/2 \rfloor$.
\end{proposition}
We begin the proof of Proposition~\ref{thm_horizontal} with the following lemma, which determines the left-hand sides of~\eqref{e system} and~\eqref{e system2}.

\begin{lemma} \label{l G Hor}
	Let $I = I_{a,0}$ with $1 \le a \le n$, and let $x \in \mathcal O_{2^r1^{2n-2r}}$ with $0 \le r \le n$. If $r \le a$, then $\mu^{-1}(x)$ is isomorphic to $\IGr(a-r, \mathbb C^{2n-2r})$, the isotropic Grassmannian of $(a-r)$-subspaces in $\mathbb C^{2n-2r}$, and  the action of $A(x)$ on its cohomology is trivial. If $r > a$, then $\mu^{-1}(x)$ is empty.
\end{lemma}
\begin{proof}
	For $x \in \mathcal O_{2^r1^{2n-2r}}$,
	the fiber $\mu ^{-1}(x)$ is isomorphic to 
	\[
		\{F_a \mid  x F_{2n} \subset F_a\} \subset \IGr(a,  2n )  
	\]
	because the condition $x F_{2n-a} =0$ is equivalent to the condition $x F_{2n} \subset F_a$.
	Since \(\dim (x F_{2n})=r\), this fiber is empty if \(r>a\).
	Thus  $\mu ^{-1}(x)$ is isomorphic to $\IGr(a-r, 2n-2r)$ if $r \le a$.
	Since $\operatorname{Im}x$ is isotropic, its stabilizer $P(x)$ in $G$ is parabolic and hence is connected. By the above description of the fiber, $P(x)$ acts on $\mu^{-1}(x)$ by $F_a\mapsto gF_a$ for $g\in P(x)$. Since $C_G(x)\subseteq P(x)$, the induced action of $A(x)$ on the cohomology of $\mu^{-1}(x)$ is trivial.
\end{proof}

\begin{lemma} \label{l vanishing}
	For each $1 \le a \le n$, we have $F'_{a,2t}=0$ for every $1 \le t \le \lfloor a/2 \rfloor$.
\end{lemma}
\begin{proof}
	Fix an integer \(u\) with \(2\le 2u\le a\).
	By Lemma~\ref{l G Hor}, we have \(G'_{a,2u}=0\).
	By definition, the coefficients of the entries of $K$ are multiplicities, and those of $F_{a,s}$ and $F'_{a,2t}$ are dimensions of graded components.
	Thus every summand on the right-hand side of~\eqref{e system2} has nonnegative coefficients. Since their sum is zero, each summand vanishes. In particular, taking $t=u$ in the second sum, we obtain
	\[
	0=K_{X'_{2u},X'_{2u}}F'_{a,2u} =q^{-d_{2u}/2}F'_{a,2u}.
	\]
	Hence the result follows.
\end{proof}

To illustrate the proof of Lemma~\ref{l vanishing}, suppose \(n\ge 4\) and take \(a=4\).
By Lemma~\ref{l G Hor}, we have $G'_{4,2} = G'_{4,4}=0$. Thus, the two equations in~\eqref{e system2}, corresponding to the columns $X'_2$ and $X'_4$, respectively, read
\[
\begin{tikzcd}[
	column sep=0pt, row sep=.7ex,
	cells={anchor=base east, inner sep=0pt, outer sep=0pt},
	/tikz/column 6/.style={anchor=base west}
	]
	0={}
	& K_{X_2,X'_2}F_{4,2}+{}
	& K_{X_3,X'_2}F_{4,3}+{}
	& K_{X_4,X'_2}F_{4,4}+{}
	& K_{X'_4,X'_2}F'_{4,4}
	& {}+q^{-d_2/2}F'_{4,2}, \\
	0={}
	&
	&
	& K_{X_4,X'_4}F_{4,4}+{}
	& q^{-d_4/2}F'_{4,4}
	& .
\end{tikzcd}
\]
Since every summand on the right-hand side of each equation has nonnegative coefficients, the last term in each equation must vanish. Thus \(F'_{4,2}=F'_{4,4}=0\).

Now by Lemmas~\ref{l G Hor} and~\ref{l vanishing}, equations \eqref{e system} and \eqref{e system2}
get simpler:
\begin{align}
	q^{-d_a/2}G_{a,r} &= \sum_{s=r}^a K_{X_s,X_r}F_{a,s}
	&&   (0 \leq r \leq  a),\label{e system s}  \\
	0 &=\sum_{s=2u}^a K_{X_s,X_{2u}'}F_{a,s}
	&& (2 \leq 2u\leq  a). \label{e system2 s}
\end{align}

\begin{lemma} \label{l KK vanishing}
	The system \eqref{e system s}, \eqref{e system2 s} of equations determines $K_{X_s,X_r}$, $K_{X_s,X_{2u}'}$,  and $F_{a,s}$ uniquely. In particular,
	$F_{s,s}=1$ for all $s$.
\end{lemma}
\begin{proof} By Lemma~\ref{l G Hor}, we know the LHS of \eqref{e system s}.
	We will show that due to the restrictions on the degree of $K_{X_s,X_r}$ and the palindromicity of $F_{a,s}$, \eqref{e system s}  determine $K_{X_s,X_r}$  and $F_{a,s}$ simultaneously. For simplicity, put $K_{s,r}\colonequals K_{X_s,X_r}$.

	\medskip
	Let $a=0$. Then $K_{0,0}=1$.
	
	\medskip
	Let $a=1$. Then $d_1=2n$ and \eqref{e system s} becomes
	\begin{eqnarray*}
		q^{-n}(1+\dots +q^{2n-1}) &=& K_{1,0} F_{1,1} + K_{0,0}F_{1,0}, \\
		q^{-n}&=& K_{1,1}F_{1,1}.
	\end{eqnarray*}
	Thus $F_{1,1}=1$, $K_{1,1} =q^{-n}$ and
	\[
		q^{-n}(1+\dots +q^{2n-1})= K_{1,0}   +   F_{1,0}.
	\]
	The LHS is $q^{-n} + \dots + q^{n-1}$. Since the support of $K_{1,0}$ is contained in $[-d_1/2, 0) =[-n,0)$ and $F_{1,0}$ is palindromic, we get
	$  F_{1,0} =q^{-n+1} + \dots + q^{n-1} $ and $    K_{1,0} =q^{-n}$.
	In summary, we compute
	\[
	\begin{pmatrix}
		K_{1,1} & K_{1,0} \\
		0	& K_{0,0}
	\end{pmatrix} =
	\begin{pmatrix}
		q^{-n} & q^{-n} \\
		0	& 1
	\end{pmatrix} =
	\begin{pmatrix}
		q^{-d_1/2} & 0\\
		0	& q^{-d_0/2}
	\end{pmatrix}
	\begin{pmatrix}
		1 & 1 \\
		0	&1
	\end{pmatrix}.
	\]
	
	Assume that the entries \(K_{s,r}\) with \(r\le s<a\) are known. Since \(G_{a,a}=1\) and \(K_{a,a}=q^{-d_a/2}\), the equation at \(r=a\) gives \(F_{a,a}=1\). Now proceed downwards from \(r=a-1\) to \(r=0\).
	Using \(F_{a,a}=1\), we move the terms with \(r<s<a\) in~\eqref{e system s} to the left and divide both sides by the diagonal entry \(K_{r,r}=q^{-d_r/2}\) to obtain
	\[
	q^{d_r/2}\left(q^{-d_a/2}G_{a,r}
	-\sum_{r<s<a}K_{s,r}F_{a,s}\right)
	=q^{d_r/2}K_{a,r}+F_{a,r}.
	\]
	By Lemma~\ref{l G Hor}, \(G_{a,r}\) is known. Moreover, for each \(r<s<a\), the factor \(K_{s,r}\) is known by induction on \(a\), and \(F_{a,s}\) has already been determined by descending induction on \(r\).
	Hence, the left-hand side is known.
	
	For each $0 \leq r \leq a-1$, the support of $K_{r,r}^{-1}K_{a,r}=q^{d_r/2}K_{a,r}$ is contained in $(-\infty, 0)$.
	Hence the coefficients on the left-hand side in nonnegative degrees are precisely those of $F_{a,r}$ in these degrees. Since $F_{a,r}$  is palindromic with respect to zero, these coefficients determine $F_{a,r}$ uniquely. Subtracting $F_{a,r}$ then gives $q^{d_r/2}K_{a,r}$ and hence determines $K_{a,r}$.
	
	Finally, for \(2\le 2u\le a\), the summands in~\eqref{e system2 s} have nonnegative coefficients and sum to zero. In particular, the term with \(s=a\) vanishes, so \(K_{X_a,X'_{2u}}=0\) since \(F_{a,a}=1\).
\end{proof}

\begin{proof}[Proof of Proposition~\ref{thm_horizontal}]   By  Lemma~\ref{l G Hor}, we get
	\[
	G_{a,r}= p_{\IGr(a-r, 2n-2r)}=\frac{[2n-2r]_{q}!!}{[a-r]_{q}![2n-2a]_{q}!!} \quad (0 \le r \le a),
	\]
	and $G_{a,2u}'=0$ ($2 \le 2u \le a$).
	By  Lemmas~\ref{l vanishing} and~\ref{l KK vanishing},
	it suffices to show that $K_{X_s, X_r} $ and $F_{a,s}$ in Proposition \ref{thm_horizontal} satisfy \eqref{e system s} and \eqref{e system2 s}.    To show \eqref{e system s}, apply Lemma \ref{l even odd} with $N=n-r$, $L=a-r$, $t=s-r$. Then we  get
	\[
	\frac{[2n-2r]_q!!}{[a-r]_q! \, [2n-2a]_q!!} =
	\sum_{s=r}^{a}
	q^{(a-s)(a-s+1)/2}
	\qbinom{2n-a-s}{a-s}
	\binom{n-r}{\left\lfloor\frac{s-r}{2}\right\rfloor}_{q^2}.
	\]
	Similarly, the vanishing of $K_{X_s, X'_{2u}}$ for $u \geq 1$ follows from \eqref{e system2 s} and $F_{s,s}=1$.
\end{proof}

\subsection{The family $H_{a-1,1}$} \label{s L shape}
In this section, we solve the system of equations \eqref{e system I} and \eqref{e system2 I} for $I=I_{a-1,1}$ for $2 \leq a \leq n$.
In this case, $P$ is the   parabolic subgroup of $G$ associated to the set of  simple roots $\alpha_{a-1}, \alpha_a$ and the image of $\mu$ is $\overline{\mathcal O}_{2^{a}1^{2n-2a}}$ and $N$ is equal to $\d_a\colonequals d_a+a-2$.
($N= n^2 -e +c$, where $e=\frac{(a-1)(a-2)}{2} + (n-a)^2$ and $c=\frac{(a-1)(a+2)}{2}$.)

For $I=I_{a-1,1}$, put
\[
\F_{a,s}\colonequals F_{I,s}, \quad \F_{a,s}'\colonequals F_{I,s}', \quad
\G_{a,r}\colonequals G_{I,r}, \quad \G_{a,r}'\colonequals G_{I,r}'.
\]
We will use the same notation $F_{a,s}, F_{a,s}', G_{a,r}, G_{a,r}'$ as in Section~\ref{s Hor} for $I_{a,0}$.

By Proposition~\ref{thm_horizontal}, $K_{X_s,X_{2u}'}$ vanishes.  Thus, \eqref{e system I} and \eqref{e system2 I} become
\begin{align}
	q^{-\d_a/2}\G_{a,r} &= \sum_{s = r}^a K_{X_s,X_r}\F_{a,s} + \sum_{\substack{1 \le t \le \lfloor a/2 \rfloor \\ 2t \ge r}} K_{X_{2t}', X_r}\F_{a,2t}'
	&&  (0 \leq r \leq  a), \label{e system LL} \\
	q^{-\d_a/2}\G_{a,2u}' &=  \sum_{t=u}^{\lfloor a/2 \rfloor} K_{X_{2t}',X_{2u}'}\F_{a,2t}'
	&& (2 \leq 2u\leq  a).\label{e system2 LL}
\end{align}
Here, we remark that $K_{X_s,X_r}$ has already been determined by Proposition~\ref{thm_horizontal}.

\begin{proposition}\label{thm_L_shaped}
	For $2 \le a \le n$, we get
	\begin{equation*}
		\begin{split}
			\F_{a,s} &=  q^{-(a-2)/2}[a-1]_q F_{a,s}  \quad (1 \le s \le a),\\
			\F_{a,0} &=  q^{-(a-2)/2}[a-1]_qF_{a,0} + q^{-a(2n-2a+1)/2}\qbinom{2n-a+1}{a},\\
			\F'_{a,2t}&=
			q^{-(a-2t)(2n-2a+1)/2} \qbinom{2n-a-2t+1}{a-2t}   \quad (2 \le 2t \le a). \\
		\end{split}
	\end{equation*}
	Furthermore,
	\begin{enumerate}
		\item
		for $1\le p\le t\le\lfloor n/2\rfloor$, the entries of the
		matrix $\overline K'=(\overline K_{X'_{2t},X'_{2p}})$ are given by
		\begin{equation}\label{eq_Ksr L}
			\overline{K}_{X_{2t}',X_{2p}'}  =  q^{t-p} \overline I_{(\emptyset, 2^{t-p}1^{n-2t})}(q^2).
		\end{equation}
		
		\item $K _{X_{2t}',X_r} =0$ for all $ r \geq 1$, and $\overline{K}_{X_{2t}',X_0} =q^t\overline{I}_{(\emptyset, 2^t1^{n-2t})}(q^2)$.
	\end{enumerate}
\end{proposition}
\noindent Here, for the notation $\overline{I}_{(\emptyset, 2^{t-p}1^{n-2t})}(q^2)$ see Section~\ref{s fake degree}.

Note that $\F_{a,s}$ and $\F'_{a,2t} $ in Proposition~\ref{thm_L_shaped}  are palindromic with respect to zero. Moreover,    $\overline I_{(\emptyset, 2^{t-p}1^{n-2t})}(q^2) $ is equal to
\[
\frac{[n-2p]_{q^2}![n-2t+1]_{q^2}}{[t-p]_{q^2}![n-t-p+1]_{q^2}!} =  \left({n-2p \choose t-p}_{q^2} -q^{2(n-2t+1)}{n-2p \choose t-p-1}_{q^2} \right)
\]
and thus $ q^{d_{2p}/2} K_{X_{2t}',X_{2p}'}=q^{(d_{2p}-d_{2t})/2}q^{t-p} \overline I_{(\emptyset, 2^{t-p}1^{n-2t})}(q^2) $ has support in $(-\infty,0)$ for $p < t$.
As in the proof of Proposition~\ref{thm_horizontal}, it suffices to show the following:

\begin{lemma} \label{l G L shaped}
	For $x \in \mathcal O_{2^r1^{2n-2r}}$, where $0 \leq r \leq a$, $\mu^{-1}(x)$ is given by a fiber bundle over $\IGr(a-r, \mathbb C^{2n-2r})$   with fiber isomorphic to a (singular) quadric of rank $r$ in $\mathbb  P^{a-1}$.
	Furthermore, the action of $A(x)$ on the cohomology of the fiber  is trivial except when $r$ is positive even and the cohomology degree is $2a-2-r$.
\end{lemma}

\begin{proof}
	For $x \in \mathcal O_{2^r1^{2n-2r}}$, where $0 \leq r \leq a$,
	the fiber $\mu^{-1}(x)$ is isomorphic to 
	\[
		\{F_{a-1} \subset F_a \mid x (F_a^{\perp}) =0,  x F_{2n} \subset F_a, x (F_{a-1}^{\perp}) \subset F_{a-1}\}. 
	\] 
	Consider  the projection $p_1: (F_{a-1}, F_a) \mapsto F_a$, whose fiber $p_1^{-1}(F_a)$ over $F_a$ is $\mathbb P(F_a^{\vee}) \simeq \mathbb P^{a-1}$.
	The restriction of $p_1$ to $\mu^{-1}(x)$ has image
	\[
	\{F_a\mid xF_{2n}\subseteq F_a\}
	\simeq \IGr(a-r,2n-2r)
	\]
	by Lemma~\ref{l G Hor}.
	Fix $F_a$ containing $\mathrm{Im}\, x$. Since $x(F_a^{\perp})=0$, the symplectic form $\omega$ induces a symmetric  linear map   $\mathsf{Q}_{x,a}:F_a^{\vee} \simeq V/F_a^{\perp} \rightarrow F_a$, mapping $v + F_a^{\perp} $ to $xv$, whose rank  is $r$ and whose image is $\mathrm{Im}\,x$.
	Let $\mathsf{q}_{x,a}(\lambda)\colonequals \lambda (\mathsf{Q}_{x,a}(\lambda))$ for $\lambda \in F_a^{\vee}$. Then, writing $F_{a-1}=\ker \lambda$,   $x(F_{a-1}^{\perp}) \subset F_{a-1}$ if and only if $\mathsf{q}_{x,a}(\lambda)=0$.  Thus the fiber $(p_1|_{\mu^{-1}(x)})^{-1}(F_a)$ over $F_a$  is
	\[
	\{F_{a-1} \mid x(F_{a-1}^{\perp}) \subset F_{a-1}\} \simeq \{\mathsf{q}_{x,a} =0\}  \subset \mathbb P(F_a^{\vee}).
	\]
	When $r=0$, the fiber is $\mathbb P^{a-1}$. For $r >0$, choose an orthonormal basis $e_1, \dots, e_r$ of $(\mathrm{Im}\, x, \mathsf{q}_x)$. In the coordinates $z_i=\lambda(e_i)$, where $1 \leq i \leq r$,  $\mathsf{q}_{x,a}$ is given by $\sum_{i=1}^r z_i^2$.
	Extending this basis locally to $F_a$ trivializes the quadric bundle.
	The  Poincar\'e polynomial of $\{\mathsf{q}_{x,a}=0\}$ is
	\begin{eqnarray*}
		\begin{cases}
			[a]_q & \text{ if }r=0 \\
			[a-1]_q & \text{ if }r \geq 1, \text{ odd }\\
			[a-1]_q  + q^{a-1-\frac{r}{2}}& \text{ if }r \geq 1, \text{ even }
		\end{cases}
	\end{eqnarray*}
	For a related calculation of the Betti numbers of singular quadrics, see \cite[Section~4.1]{MPT22}.

	For odd $r$, $A(x)$ is trivial. Suppose that $r$ is positive even. Choose $v$ with $xv=e_1$. Since $\omega(v,e_i)= \mathsf q_x(e_1,e_i)= \delta_{i1}$, the plane $L=\langle v, e_1 \rangle$ is symplectic and $e_2, \dots, e_r \in L^{\perp}$. Both  $L$ and $L^{\perp}$ are $x$-stable, thus $\sigma \colonequals (-1_L, 1_{L^{\perp}})$ centralizes $x$. Furthermore, the restriction  $\sigma|_{\mathrm{Im}\,x}$ is given by $\mathrm{diag}(-1, 1 \, \dots\,1)$. Thus $\sigma$ represents the nontrivial element of $A(x)$.

	Since $F_a=\mathbb Ce_1\oplus(F_a\cap L^\perp)$,
	we may extend $e_1,\dots,e_r$ to a basis of $F_a$
	such that $\sigma$ changes only the sign of $z_1$. Forgetting the first coordinate gives a finite map
	\[
	Z_{a,r}\colonequals\{\mathsf{q}_{x,a}=0\} \rightarrow \mathbb P^{a-2}, \quad [z_1,z_2,\dots,z_a] \mapsto [z_2,\dots,z_a]
	\]
	whose fibers are precisely the $\sigma$-orbits. Thus $\coh^*(Z_{a,r})^{\sigma} \simeq \coh^{*}(\mathbb P^{a-2})$. After subtracting its Poincar\'{e} polynomial $[a-1]_q$, we get $q^{a-1-\frac{r}{2}}$ for $\phi_1$.
\end{proof}

\begin{lemma} \label{l K unique} The systems \eqref{e system LL} and \eqref{e system2 LL} of equations uniquely determine $K_{X_{2t}', X_{2u}'}$, $\widehat{F}_{a,2t}'$, $K_{X_{2t}',X_r}$, and $\widehat{F}_{a,s}$.
\end{lemma}

\begin{proof}
	By Lemma~\ref{l G L shaped}, we know the left-hand sides of \eqref{e system LL} and \eqref{e system2 LL}.    First, we use an argument similar to that in the proof of Lemma \ref{l KK vanishing} to show that \eqref{e system2 LL} determines $K_{X_{2t}', X_{2u}'}$ and $\widehat{F}'_{a,2t}$ simultaneously.  To be more precise, we first consider $a$ is even, say $2b$, and use induction from $2b$ to $2$. At the first stage, we get  $\widehat{F}'_{2b,2b}=1$. Suppose that we have already known $K_{X_{2t}', X_{2u}'}$ ($u < t < b$) and $\widehat{F}'_{2b,2t}$ ($u < t \le b$). Then, we have
	\[
	q^{-\widehat{d}_a/2} \widehat{G}'_{a, 2u} 
		- \sum_{2b >2t>2u} K_{X_{2t}', X_{2u}'}\widehat{F}'_{2b,2t} 
	= K_{X_{2b}', X_{2u}'}\widehat{F}'_{2b,2b}+ K_{X_{2u}', X_{2u}'}\widehat{F}'_{2b,2u},
	\]
	which determines $K_{X_{2b}', X_{2u}'}$ and $\widehat{F}'_{2b,2u}$ because  the support of $ K_{X_{2u}', X_{2u}'}^{-1}K_{X_{2b}', X_{2u}'}$ is contained in $(-\infty,0)$ and $\widehat{F}'_{2b,2u}$ is palindromic with respect to zero.  Thus we determine $K_{X_{2t}', X_{2u}'}$ for all $t,u$. Then $\widehat{F}'_{a,2t}$ for odd $a$ is determined by the  equation \eqref{e system2 LL}.
	
	Similarly, \eqref{e system LL} determines $\widehat{F}_{a,s}$ and $K_{X_{2t}',X_r}$ simultaneously. To see this, as in the previous case, let $a=2b$ and use induction for $r$  from $a$ to $0$. From
	\[
	q^{-\d_a/2}\G_{a,r} -\sum_{a \geq s> r} K_{X_s,X_r}\F_{a,s} 
		- \sum_{\substack{a > 2t\geq r\\ 2t \geq 2}} K_{X_{2t}', X_r}\F_{a,2t}'
	=K_{X_r,X_r}\F_{a,r} +K_{X_{a}', X_r}\F_{a,a}',
	\]
	$\F_{a,r} $ and $K_{X_{a}', X_r}$ are determined. Then $\F_{a,r}$ for odd $a$ is determined by the  equation \eqref{e system LL}.
\end{proof}

\begin{proof}[Proof of Proposition~\ref{thm_L_shaped}]
	The Poincar\'{e} polynomial of $\IGr(a-r, \mathbb C^{2n-2r})$ is given by $G_{a,r}$.   From Lemma \ref{l G L shaped}, it follows that \begin{eqnarray*}
		\G_{a,r}&=& \begin{cases}
			G_{a,r}[a]_q & \text{ if } r=0, \\
			G_{a,r}[a-1]_q  & \text{ if } 1 \leq r \leq a,
		\end{cases} \\
		\G_{a,r}'&=& q^{a-1-\frac{r}{2} }  G_{a,r} \quad \text{ for } 2 \leq r \text{ even } \leq a. 
	\end{eqnarray*}
	By Lemma~\ref{l K unique} it suffices to show that
	\begin{itemize}
		\item[(i)] $K_{X_{2t}',X_{2u}'}$ and $\F_{a,2t}'$ in Proposition \ref{thm_L_shaped} satisfy  \eqref{e system2 LL};
		\item[(ii)]  $ K _{X_{2t}', X_r}  $  and $\F_{a,s}$   in Proposition \ref{thm_L_shaped} satisfy  \eqref{e system LL}.
	\end{itemize}
	Because
	\[
	\frac{(a-2t)(2n-a-2t)}{2} - \frac{(a-2t)(2n-2a+1)}{2} ={a-2t \choose 2},
	\]
	for (i), it suffices to show that
	\begin{equation} \label{e ABC 1}
		\frac{[2n-4u]_q!!}{[a-2u]_q![2n-2a]_q!!} = \sum_{t=u}^{\lfloor \frac{a}{2}\rfloor}q^{a-2t \choose 2}{2n-a-2t+1 \choose a-2t}_q B^{(n)}_{t,u}(q^2).
	\end{equation}
	For $0\le u\le\lfloor a/2\rfloor$, equation~\eqref{e ABC 1} follows from Lemma~\ref{l system2 LLL} by setting $N=n-2u$, $L=a-2u$, and $z=t-u$.
	Note that $\F_{s,s}'=1$ for every positive even integer $s$.
	Also, for $s \geq 1$,  $\F_{a,s}$  with $K_{X_{2t}', X_r}=0$ satisfy \eqref{e system LL}.  Since $q^{-(a-2)/2}[a-1]_q$ is  palindromic,  so is the product $q^{-(a-2)/2}[a-1]_q F_{a,s}$.  But, for $r=0$, the left-hand side of \eqref{e system LL} is $[a]_qG_{a,0} = \widehat G_{a,0} = [a-1]_q G_{a,0} + q^{a-1}G_{a,0}$ and we need to add the effect of the term $ q^{a-1}G_{a,0}$.
	Put $u=0$ in \eqref{e ABC 1} to get
	\[
	q^{-\widehat{d_a}/2}q^{a-1}G_{a,0} =q^{-a(2n-2a+1)/2}{2n-a+1 \choose a}_q + \sum_{t=1}^{\lfloor a/2 \rfloor} K_{X_{2t}',X_0}\widehat{F}'_{a,2t}.
	\]
	Thus (ii) follows.    By   Lemma \ref{l K unique}, we conclude that  $K_{X_{2t}',X_r}=0$ for $r \geq 1$, and  $\F_{a,s}$ for $s \geq 1$ is given as in Proposition \ref{thm_L_shaped}.
\end{proof}

\subsection{Graded characters for $H_{a,0}$ and $H_{a-1,1}$}
We now use \eqref{e F to f} to recover the graded multiplicities
for the two families and deduce Theorem~\ref{main_1}.

\begin{proposition} \label{prop F to f}
	Let $F_{a,r}, \F_{a,r}, \F_{a,2t}'$ be as in Propositions~\ref{thm_horizontal} and \ref{thm_L_shaped}.
	In both parts below, the unprimed and primed formulas hold for
	$0\le r\le a$ and $2\le 2t\le a$, respectively.
	\begin{enumerate}
		\item For $1 \le a \le n$, let $P_a$ be the parabolic subgroup of $G$ stabilizing  $H_{a,0}$.  Then
		we have
		\[
		\begin{split}
			f^{H_{a,0}}_{\chi_r} (q) & = q^{ a(n-a)}  p_{P_a/B} (q)  F_{a,r}(q),\\
			f^{H_{a,0}}_{\chi_{2t}'}(q)&=0.
		\end{split}
		\]
		Here, $p_{P_a/B} (q) = [a]_q! [2n-2a]_q!! $ is the Poincar\'{e} polynomial of $P_{a}/B$.
		\item For $2 \le a \le n$, let $Q_a$ be the parabolic subgroup of $G$ stabilizing $H_{a-1,1}$. Then we have
		\[
		\begin{split}
			f^{H_{a-1,1}}_{\chi_r}(q)&=  q^{a(2n-2a+1)/2}p_{Q_a/B}(q) \F_{a,r}(q),
			\\
			f^{H_{a-1,1}}_{\chi_{2t}'}(q) & = q^{a(2n-2a+1)/2} p_{Q_a/B}(q) \F'_{a,2t}    (q),
		\end{split}
		\]
		where  $p_{Q_a/B}(q) = [a-1]_q! [2n-2a]_q!!$ is the Poincar\'{e} polynomial of $Q_{a}/B$.
	\end{enumerate}
\end{proposition}
\begin{proof}
	By~\eqref{e F to f}, the exponent of $q$ is $(\dim(H/\mathfrak b)-\dim(P/B))/2$. We have
	\begin{align*}
		\dim(H_{a,0}/\mathfrak b)&=n^2-\binom{a+1}{2},
		&\dim(P_a/B)&=\binom a2+(n-a)^2,\\
		\dim(H_{a-1,1}/\mathfrak b)&=n^2-\binom{a+1}{2}+1,
		&\dim(Q_a/B)&=\binom{a-1}{2}+(n-a)^2.
	\end{align*}
	The exponents are therefore $a(n-a)$ and $a(2n-2a+1)/2$,
	respectively. The formulas for $p_{P_a/B}$ and $p_{Q_a/B}$
	follow from the corresponding Levi factors.
\end{proof}
Substituting the formulas of Propositions~\ref{thm_horizontal}
and~\ref{thm_L_shaped} into Proposition~\ref{prop F to f}
proves Theorem~\ref{main_1}.

\bigskip
We now verify $M$-positivity and $M$-unimodality for the two
families in Theorem~\ref{main_1}.
This proves Conjecture~9.3(1) of~\cite{BHL26} for these
families and, in particular, answers Lesnevich's
question~\cite[Question~A.4]{Les25} affirmatively
in these cases.
In our case, $\mathsf{P}_H$ is $M$-positive if and only if
\begin{equation} \label{e M positivity} f_{\chi_0} - f_{\chi_{2}'} \in \mathbb Z_{\geq 0}[q] ~\text{ and }~ f_{\chi_{2b}'} - f_{\chi_{2b+2}'} \in \mathbb Z_{\geq 0}[q] ~\text{ for all } b \geq 1.
\end{equation}
To see this, note that we have $\chi_0=\chi_{((n), \emptyset)}$, $\chi_{2b} = \chi_{((n-b),(b))}$, $\chi_{2b-1}=\chi_{((b-1), (n-b+1))}$ and $\chi'_{2b}=\chi_{((n-b,b), \emptyset)}$  by Proposition~\ref{prop_Springer_correspondence}.

\begin{corollary}\label{cor_M_positivity}
	The graded character $\mathsf P_H(q)$ is $M$-positive and $M$-unimodal for
	$H=H_{a,0}$ with $1\le a\le n$ and for $H=H_{a-1,1}$
	with $2\le a\le n$.
\end{corollary}

\begin{proof}
	It suffices to express each nonzero $M$-coefficient,
	up to a power of $q$, as a product of $q$-integers
	and Gaussian binomial coefficients.
	Indeed, these factors have nonnegative, symmetric and
	unimodal coefficient sequences, and products preserve
	these properties.
	
	For $H=H_{a,0}$, this follows from Theorem~\ref{main_1}
	since all primed multiplicities vanish.
	For $H=H_{a-1,1}$, the same theorem gives the required
	product formulas for $f_{\chi_r}$ with $r>0$ and for
	$f_{\chi'_{2t}}$ with $t=\lfloor a/2\rfloor$.
	
	Put $\ell=2n-2a+1$.
	For $k\ge2$, applying the $q$-Pascal
	identity~\eqref{e q_binomial} twice gives
	\begin{equation}\label{e inequality}
		\begin{aligned}
			D_k&\colonequals \qbinom{\ell+k}{k}
			-q^\ell\qbinom{\ell+k-2}{k-2}\\
			&=q^k\qbinom{\ell+k-1}{k}
			+\qbinom{\ell+k-2}{k-1}\\
			&=\frac{[\ell+2k-1]_q}{[k]_q}
			\qbinom{\ell+k-2}{k-1}.
		\end{aligned}
	\end{equation}
	
	By Theorem~\ref{main_1}, for $1\le t< \lfloor a/2\rfloor$, we have
	\[
	f_{\chi'_{2t}}(q)-f_{\chi'_{2t+2}}(q)
	=q^{t\ell}p_{Q_a/B}(q)
	\left(
	\qbinom{\ell+k}{k}
	-q^\ell\qbinom{\ell+k-2}{k-2}
	\right) = q^{t \ell} p_{Q_a/B}(q) D_k,
	\]
	where $k = a-2t$. Recall from Theorem~\ref{main_1}(2) that
	$p_{Q_a/B}(q)=[a-1]_q! [2n-2a]_q!!$.
	Since $2\le k=a-2t\le a-2$, the denominator $[k]_q$ in
	\eqref{e inequality} cancels with a factor of $[a-1]_q!$.
	Thus the desired unimodality follows.
	
	Finally, using the second line of~\eqref{e inequality},
	we obtain
	\[
	\begin{aligned}
		f_{\chi_0}-f_{\chi'_2}
		&=p_{Q_a/B}(q) \left(D_a+q[a-1]_q\qbinom{\ell+a-1}{a}\right)\\
		&=p_{Q_a/B}(q) \left(q[a]_q\qbinom{\ell+a-1}{a}
		+\qbinom{\ell+a-2}{a-1}\right)\\
		&=p_{Q_a/B}(q) [\ell+a]_q\qbinom{\ell+a-2}{a-1}.
	\end{aligned}
	\]
	This gives the required product formula in every case.
\end{proof}

\subsection{Hessenberg ideal fibers for $H_{j,k}$} \label{s general Hjk}
Let $1 \leq j \leq n$ and $0 \leq k \leq \min\{j, n-j\}$. We retain the notation of Section~\ref{s system}, e.g., $m=j+k$, $I=I_{j,k}$, $H=H_{j,k}$, etc.
The  partial flag variety $G/P $ parametrizes partial flags $(F_j, F_m)$ of dimensions $j$ and $m$, respectively.
The image of 
\[
	\mu:G \times ^{P }I \rightarrow \mathcal N
\]
is $\overline{\mathcal O}_{2^m1^{2n-2m}}$.  
Recall from Section~\ref{subsec_Springer_corresp} that for $x  \in \mathcal O_{2^r1^{2n-2r}}$ with $1 \leq r \leq m$,
the component group $A(x)$ is
\[
A(x)\simeq \operatorname{O}(r)/(\operatorname{SO}(r)\cdot \{\pm 1\}),
\]
where $\operatorname{O}(r)$ is the orthogonal group associated with the quadratic form $\mathsf{q}_x$ on $\mathrm{Im}\,x$ in \eqref{e qx}.

\begin{lemma}  \label{l fiber general}
	Let  $x  \in \mathcal O_{2^r1^{2n-2r}}$, where $1 \leq r \leq m$. Then the projection
	\[
	\nu \colon \mu^{-1}(x) \rightarrow \IGr(m-r, \mathbb C^{2n-2r}), \quad (F_j, F_m) \mapsto F_m/(\Im x)
	\]
	is   a fiber bundle. Identifying $F_m/(\Im x)$ with
	its inverse image $F_m$ in $(\Im x)^\perp$, we have
	\begin{equation} \label{e fiber general}
		\nu^{-1}(F_m)\simeq\{F_j \mid F_j \subset F_m, (F_j \cap \mathrm{Im}\,x)^{\perp_{\mathsf{q}_x}} \subset  (F_j \cap \mathrm{Im}\,x)\}.
	\end{equation}
	Moreover, the cohomology of $\nu^{-1}(F_m)$ is concentrated in even degrees, and its graded $A(x)$-representation is independent of $n$. In particular,
	\begin{equation}
		\coh^*(\mu^{-1}(x)) \;\simeq\; \coh^*(\mathrm{IGr}(m-r, (\mathrm{Im}\, x)^{\perp}/\mathrm{Im}\, x)) \otimes \coh^*(\nu^{-1}(F_m))
	\end{equation}
	as a graded $A(x)$-representation, where $A(x)$ acts trivially on the first factor.
\end{lemma}

\begin{proof} Let $x  \in \mathcal O_{2^r1^{2n-2r}}$.
	The fiber $\mu^{-1}(x)$ consists of partial flags $(F_j,F_m)$ satisfying
	\[
	\mathrm{Im}\, x \subset F_m \quad\text{ and }\quad x (F_j^{\perp}) \subset F_j.
	\]
	Let $p_1: G/P_{j,m} \rightarrow G/P_m$ be the projection. Then $p_1$ maps $ \mu^{-1}(x) $ to $\{F_m \mid \mathrm{Im}\, x \subset F_m \} $, which is isomorphic to $\IGr(m-r, \mathbb C^{2n-2r})$ via the map $F_m \mapsto F_m/\mathrm{Im}\, x$.
	
	Let $F_m \in  p_1 (\mu^{-1}(x))   $. The condition $\mathrm{Im}\, x \subset F_m$ implies that $x(F_m^{\perp}) =0$. Identifying $F_m^{\vee}$ with $V/F_m^{\perp}$ by the symplectic form $\omega$, we get a   symmetric linear map:
	\[
	\mathsf{Q}_{x,m}:F_m^{\vee} \stackrel{\omega}{\simeq} V/F_m^{\perp} \rightarrow F_m \quad \text{ given by } v \mapsto xv,  \text{ for }v\in V.
	\]
	The symmetry follows from $\omega(w, xv) = -\omega(xv,w) =\omega (v,xw)$ for all $v,w \in V$.
	
	For $F_j \subset F_m$,  the following are equivalent:
	\begin{enumerate}
		\item   $x(F_j^{\perp}) \subset F_j$;
		
		\item  the induced map  $(F_m/F_j)^{\vee} \rightarrow F_m/F_j$ from
		$\mathsf{Q}_{x,m}:F_m^{\vee}   \rightarrow F_m  $
		is zero;
		\item  $(F_j \cap \mathrm{Im}\, x)^{\perp_{\mathsf {q}_x}} \subset F_j \cap \mathrm{Im}\,x$.
	\end{enumerate}
	
	Under the identification $F_m^{\vee} \stackrel{\omega}{\simeq} V/F_m^{\perp}$, we have $(F_m/F_j)^{\vee} \simeq F_j^{\perp}/F_m^{\perp}$. Thus the induced map $(F_m/F_j)^{\vee} \rightarrow F_m/F_j$ is given by $v + F_m^{\perp} \mapsto xv + F_j$, where $v \in F_j^{\perp}$. Therefore, it vanishes if and only if $x(F_j^{\perp}) \subset F_j$. This proves the equivalence of (1) and (2).

	For the equivalence of (1) and (3), note that
	by~\eqref{e qx}, we have
	\[
	(F_j\cap\operatorname{Im}x)^{\perp_{\mathsf q_x}}
	= x((F_j\cap\operatorname{Im}x)^\perp)
	= x(F_j^\perp+(\operatorname{Im}x)^\perp)
	= x(F_j^\perp),
	\]
	where the last equality follows from
	$(\operatorname{Im}x)^\perp=\ker x$.
	This proves~\eqref{e fiber general}.

	To prove the second statement, we define a stratification on $\nu^{-1}(F_m)$ by the conditions $\dim (F_j \cap \mathrm{Im}x) =s$.
	The corresponding stratum is a vector bundle of rank $(j-s)(r-s)$ over $\mathrm{OGr}(r-s,  \mathsf{q}_x) \times \mathrm{Gr}(j-s,m-r)$.
	Indeed, for those $F_j$ in \eqref{e fiber general} with $\dim (F_j \cap \mathrm{Im}\, x)^{\perp_{\mathsf {q}_x}}=r-s$ for a fixed $s$, the map 
	\[
		F_j \mapsto  ((F_j \cap \mathrm{Im}\, x)^{\perp_{\mathsf {q}_x}}, F_j/(F_j \cap \mathrm{Im}\, x))  
	\]
	defines a vector bundle over $\OGr(r-s, \mathsf{q}_x) \times \mathrm{Gr}(j-s, F_m/\mathrm{Im}\, x)$ whose fiber is isomorphic to $\mathrm{Hom}(F_j/(F_j \cap \mathrm{Im}\, x), \mathrm{Im}\, x/(F_j \cap \mathrm{Im}\, x))  $.
	
	These strata have compactly supported cohomology concentrated in even degrees. The stratification admits a filtration given by the conditions $\dim (F_j \cap \mathrm{Im}\, x)\geq s$. From the long exact sequences for compactly supported cohomology, we get  the vanishing of  the cohomology of $\nu^{-1}(F_m)$ in odd degrees.
\end{proof}

\begin{remark}
	The stratification we use in the proof of Lemma~\ref{l fiber general} is the partial flag version of the stratification constructed in \cite{PreSom25}. Let $P_x$ denote the Jacobson--Morozov parabolic subgroup associated with the nilpotent element $x$. Then 
	\[
	\mathcal P_s\colonequals \{(F_j,F_m) \mid \mathrm{Im}\, x \subset F_m, \dim (F_j \cap \mathrm{Im}\, x) =s\}
	\] 
	is a $P_x$-orbit  in the partial flag variety $G/P$   and the intersection  $\mathcal P_s \cap \mu^{-1}(x)$ is given by $\{(F_j,F_m) \in \mu^{-1}(x) \mid \dim (F_j \cap \mathrm{Im}\,x) =s\}$.
\end{remark}

When $r=0$, we have $x=0$ and the projection $\nu$ is the projection $G/P_{j,m} \rightarrow G/P_m$ with fiber $\mathrm{Gr}(j,m)$. We set
\begin{equation}
	h_0(q)\colonequals {m \choose j}_q.
\end{equation}
Denote by
\begin{equation} \label{e hr}
	\begin{split}
		h_{r }(q)&\colonequals \sum_i (\phi_0: H^i(\nu^{-1}(F_m)))q^{i/2}, \text{ where } m \geq r \geq 1 \\
		h_{2t}'(q)&\colonequals \sum_i (\phi_1: H^i(\nu^{-1}(F_m)))q^{i /2} \quad \text{ where } m \geq 2t\geq 2.
	\end{split}
\end{equation}
From the proof of Lemma~\ref{l fiber general},  we get $h_r$ and $h_{2t}'$ by collecting multiplicities from each stratum, a vector bundle of rank $(j-s)(r-s)$ over $\mathrm{OGr}(r-s,  \mathsf{q}_x) \times \mathrm{Gr}(j-s,m-r)$.
From this we get the multiplicities $f_{\chi}$ for $H=H_{j,k}$ as follows.

Write the system of equations \eqref{e system I} and \eqref{e system2 I} in matrix form:
\[
q^{-N/2}G =F K,
\]
where $G$ ($F$, respectively) is the row vector whose elements are $G_{I,r}$ and $G'_{I,2t}$ ($F_{I,r}$ and $F'_{I,2t}$, respectively) and $K$ is the matrix defined as in \eqref{e def K1} and \eqref{e def K2}
with index given by
$X_r$ for $0 \leq r \leq m$ and $X_{2t}'$ for $2 \leq 2t \leq m$.
By Lemma \ref{l fiber general}, we get
\begin{equation} \label{e G h}
	\begin{split}
		G_{I,r}&=h_r p_{\mathrm{IGr}(m-r, \mathbb C^{2n-2r})} \quad \text{ where } m \geq r \geq 0\\
		G_{I,r}'&=h_{r}'p_{\mathrm{IGr}(m-r, \mathbb C^{2n-2r})} \quad \text{ where } r \text{ is even and } m \geq r \geq 2
	\end{split}
\end{equation}
and $h_r, h_r'$ are independent of $n$.

Define
\begin{equation} \label{e def g}
	\begin{split}
		g_{I,r}&\colonequals p_{P/B}G_{I,r}  \quad\text{ for } m \geq r \geq 0,\\
		g_{I,r}'&\colonequals p_{P/B}G_{I,r}' \quad\text{ for } r \text{ even and } m \geq r \geq 2.
	\end{split}
\end{equation}
Note that $p_{P/B} =[j]_q![k]_q![2n-2m]_q!!$.
From \eqref{e F to f}, we obtain the following.
\begin{equation} \label{e g and f}
	g   =q^cf  K ,
\end{equation}
where $g$ (resp. $f$) is the row vector whose elements are $g_{I,r}$ and $g_{I,2t}'$ (resp. $f_{\chi_r}$ and $f_{\chi_{2t}'}$).
Note that $c= \dim I ={j+1 \choose 2} + jk$ depends only on $j$ and $k$. Therefore, the graded multiplicities $f=(f_{\chi})_{\chi}$ are given by
\begin{equation} \label{e multiplicity matrix} f=q^{-c}gK^{-1}.
\end{equation}
In the next subsection, we provide another way to compute these graded multiplicities (without using an explicit formula for \eqref{e hr}).

\subsection{From rank $m$ to rank $n$}  \label{s from m to n}
Until now,  $H=H_{j,k}$ has been a Hessenberg space in type $C_n$ for a fixed $n$. In this section, we fix $j$ and $k$ and vary $n$. Set $m\colonequals j+k$ and $n \geq m$. Let $H^{(n)}$   be the Hessenberg space $H_{j,k}$ in type $C_n$ and let $I^{(n)}\colonequals (H^{(n)})^{\perp}$. Similarly, we use the superscript $(n)$ on all the functions and matrices defined in type $C_n$.  For example, since $c = \binom{j+1}{2} +jk$ is independent of $n$, \eqref{e g and f} becomes
\begin{equation} \label{e g f K}
	g^{(n)} = q^c f^{(n)} K^{(n)}.
\end{equation}

\begin{lemma} \label{l enlargement}
	For $n \ge m$, let $E^{(n)}$ be the diagonal matrix with entries
	\begin{equation}\label{e matrix E}
		\begin{aligned}
			E^{(n)}_{X_r,X_r}
			&=[2n-2m]_q!!
			\binom{n-r}{m-r}_{q^2}
			&&(0\le r\le m),\\
			E^{(n)}_{X'_{2t},X'_{2t}}
			&=E^{(n)}_{X_{2t},X_{2t}}
			&&(2\le 2t\le m).
		\end{aligned}
	\end{equation}
	Then $g^{(n)}=g^{(m)}E^{(n)}$.
\end{lemma}

\begin{proof}
	By Lemma~\ref{l fiber general} and~\eqref{e def g}, the $X_r$-entry of $g^{(n)}$ is the product of
	\[
	p_{P/B}(q)
	p_{\IGr(m-r,\mathbb C^{2n-2r})}(q)
	\]
	and the graded multiplicity of the trivial representation of $A(x)$ in $\coh^*(\nu^{-1}(F_m))$.
	The latter is independent of $n$ by Lemma~\ref{l fiber general}.
	Since
	\begin{align*}
		p_{P/B}(q) p_{\IGr(m-r,\mathbb C^{2n-2r})}(q)
		&=[j]_q! [k]_q! [2n-2m]_q!!
		\frac{[2n-2r]_q!!}{[m-r]_q! [2n-2m]_q!!}\\
		&=[j]_q! [k]_q!
		\frac{[2n-2r]_q!!}{[m-r]_q!},
	\end{align*}
	the only factor depending on $n$ is $[2n-2r]_q!!$.
	The same argument applies to the $X'_{2t}$-entry
	with $r=2t$ and the nontrivial representation of $A(x)$.
	
	Since $[2d]_q!!=[2]_q^d[d]_{q^2}!$, we have
	\[
	\frac{[2n-2r]_q!!}{[2m-2r]_q!!}
	=[2n-2m]_q!!
	\binom{n-r}{m-r}_{q^2}
	=E^{(n)}_{X_r,X_r}.
	\]
	This proves the assertion.
\end{proof}

Put $T^{(n)}\colonequals K^{(m)} E^{(n)} \left(K^{(n)} \right)^{-1}$.

\begin{proposition}   \label{p transport f}  We have
	$f^{(n)}   =f^{(m)} T^{(n)}$.
\end{proposition}

\begin{proof}
	
	By Lemma \ref{l enlargement} and \eqref{e g f K},  we get
	$f^{(n)} K^{(n)} = f^{(m)} K^{(m)} E^{(n)}$,
	from which we get the desired result.
\end{proof}

Here $K^{(n)}$ is the unnormalized matrix in~\eqref{e g f K}.
When $n=m$, \eqref{e matrix E} gives $E^{(m)}=I$ and hence $T^{(m)}=I$,
where $I$ denotes the identity matrix.
We now give the entries of $T^{(n)}$ for $n>m$.
\begin{proposition} \label{p transport T}
	Put $\delta\colonequals n-m >0$.
	For $0 \leq r\leq s \leq m$, we have
	\[
	T^{(n)}_{X_s, X_r} =
	\begin{cases}
		\displaystyle [2\delta]_q!!q^{\delta r+ \ell} {\delta + \ell -1 \choose \ell}_{q^2}{n-r-\ell \choose \delta}_{q^2}
		& \text{ if } s-r=2\ell, \\[1.5em]
		\displaystyle[2 \delta]_q!! q^{\delta r + m - r - \ell} {\delta + \ell \choose \ell}_{q^2}{n-r-\ell-1 \choose \delta-1}_{q^2}
		& \text{ if }s-r = 2\ell+1.
	\end{cases}
	\]
	For  $1 \leq u \leq t \leq \lfloor \frac{m}{2} \rfloor$,   we have
	\[
	\displaystyle   T^{(n)}_{X_{2t}', X_{2u}'} = [2 \delta]_q!!q^{2 \delta u + 2t-2u} \frac{[A-t+u]_{q^2}}{[A]_{q^2}} {A + \delta -1 \choose \delta}_{q^2}{t-u+\delta-1 \choose t-u}_{q^2},
	\]
	where $A\colonequals m-t-u+1$, and
	\[
	\displaystyle    T^{(n)}_{X_{2t}', X_0} =  [2 \delta]_q!! q^{2t}\frac{[A-t]_{q^2}}{[A]_{q^2}} {A+\delta -1 \choose \delta}_{q^2}{t+\delta -1 \choose t }_{q^2},
	\]
	where $A\colonequals m-t+1$. All remaining entries vanish.
\end{proposition}

We sketch the proof in Appendix~\ref{app transport entries}.

\smallskip

Propositions \ref{p transport f} and \ref{p transport T} reduce the problem to the computation of $f^{(m)}$, which will be the main subject of Section~\ref{subsec_regular_semisimple_Lusztig}.

\section{Lusztig character and Hecke character} \label{subsec_regular_semisimple_Lusztig}
For $1\le j$ and $0\le k\le j$, Section~\ref{s from m to n} reduces the calculation for $H_{j,k}$ to rank $j+k$. In this section, we write $n=j+k$ for this rank and work in type~$C_n$.

In Section~\ref{s lusztig character}, we explain how to compute the cohomology of regular semisimple Hessenberg varieties using Lusztig's multiplicity formula. We reduce the computation of graded characters  of $H_{j,k}$ in type $C_n$ where $n=j+k$ to the evaluation $\widetilde{\chi}(\widehat{C}_{w_j})$ of Hecke characters on a shifted Kazhdan--Lusztig basis element corresponding to $H_{j,k}$. For the evaluation  $\widetilde{\chi}(\widehat{C}_{w_j})$ we use the theory of spherical functions under the action of a maximal parabolic subgroup of the Hecke algebra (Section~\ref{s hecke char}).

\subsection{Lusztig character} \label{s lusztig character}
The \emph{Lusztig variety} associated to an element $w \in W$ and ${\bf x} \in G$
is a subvariety of $\mathcal B=G/B$ defined as 
\[
	Y_w({\bf x})=\{gB \mid g^{-1}{\bf x}g \in \overline{BwB} \}.
\]
When ${\bf x}$ is a regular semisimple element ${\bf s} \in G$, we call $Y_{w}({\bf s})$ {\it regular semisimple}.
As in the case of regular semisimple Hessenberg varieties, the monodromy action over the regular semisimple locus induces a $W$-action on the intersection cohomology $\mathrm{IH}(Y_{w}({\bf s}))$ \cite{AN25,BHL26}.
Define
\[
\mathsf {IP}_w(q)\colonequals \sum_k \mathrm{IH}^{2k}(Y_{w}({\bf s}) )q^k \in \mathrm{Rep}(W)[q].
\]

In a series of works \cite{Lus84,Lus85I,Lus85,Lus86,Lus86a},  Lusztig developed the theory of character sheaves and  introduced a pairing $\{\,,\,\}:\mathrm{Irr}(W) \times \mathrm{Irr}(W) \rightarrow \mathbb Q$ to express his multiplicity formula (\cite[Theorem 4.23]{Lus84}, \cite[Corollary 14.11]{Lus85},  \cite[(17.8.3)]{Lus86}).
\begin{proposition}[{\cite[Theorem~1.1]{Tri26}, \cite[Corollary~D]{BHL26}}] For $w \in W$,
	\[
	\mathsf {IP}_{w} = \sum_{\varrho, \chi \in \mathrm{Irr}(W)} \{\varrho,\chi\}\widetilde{\varrho}(\widehat{C}_w) V_{\chi},
	\]
	where $\widetilde{\varrho}$ is the extension of $\varrho$ 
	to the irreducible character of the Hecke algebra $\mathcal H $ of $W$, and
	$\widehat{C}_w\colonequals q^{\ell(w)/2}C'_w$ denotes a shift of the Kazhdan--Lusztig basis element $C_w'\in \mathcal H$.
\end{proposition}

Suppose that $G$ is of type $C_n$, and put $n'=\lfloor n/2\rfloor$. Let
\[
\mathrm{Irr}(W)^{\mathrm{ab}}
= \{\chi_{((n-p),(p))}\mid 0\le p\le n\} 
	\cup \{\chi_{((n-p,p),\emptyset)}\mid 1\le p\le n'\}.
\]
This is a union of Lusztig's families~\cite[Section~4.5]{Lus84}. For each $1\le p\le n'$, the three characters
\[
\chi_{((n-p,p),\emptyset)},\quad
\chi_{((n-p),(p))} ~\text{ and }~
\chi_{((p-1),(n-p+1))}
\]
form a family whose special character is $\chi_{((n-p),(p))}$. In the order displayed above, the matrix of the pairing $\{\,,\,\}$ on this family is
\[
\frac12
\begin{pmatrix}
	1&1&-1\\
	1&1&1\\
	-1&1&1
\end{pmatrix}.
\]
The remaining families in $\mathrm{Irr}(W)^{\mathrm{ab}}$ are the singleton ${\chi_{((n),\emptyset)}}$ and, when $n$ is odd, the singleton $\{\chi_{((n'),(n'+1))}\}$. In each singleton family $\{\chi\}$, the character $\chi$ is special and $\{\chi,\chi\}=1$. Characters in distinct families pair to zero.

Let $f^w_{\chi}(q)$ denote the graded multiplicity of $V_{\chi}$ in $\mathsf{IP}_{w}(q)$ so that
$f^w_{\chi}= \sum_{\varrho \in \mathrm{Irr}(W)} \{ \varrho, \chi \} \widetilde{\varrho}(\widehat{C}_w)$.

\begin{proposition} \label{p lusztig formula} Assume that $G$ is of type $C_n$ and let $w \in W$.  
	Put $n'\colonequals \lfloor \frac{n}{2} \rfloor$.
	For $\chi_{(\lambda,\mu)}\in\mathrm{Irr}(W)^{\mathrm{ab}}$,
	$f^w_{(\lambda, \mu)}\colonequals f^w_{\chi_{(\lambda, \mu)}} $ is given as follows.
	\begin{enumerate}
		
		\item $f^w_{((n), \emptyset)} = \widetilde{\chi}_{((n), \emptyset)}(\widehat{C}_w) $.
		
		\smallskip
		\item For $ 1 \leq p \leq n'$,
		\begin{eqnarray*}
			f^w_{((n-p,p), \emptyset)} &=& \frac{1}{2} \left( \widetilde{\chi}_{((n-p,p), \emptyset)}(\widehat{C}_w)+\widetilde{\chi}_{((n-p),(p))}(\widehat{C}_w)  -\widetilde{\chi}_{((p-1),(n-p+1))}(\widehat{C}_w) \right),\\
			f^w_{((n-p),(p))}&=& \frac{1}{2} \left( \widetilde{\chi}_{((n-p,p), \emptyset)}(\widehat{C}_w)+\widetilde{\chi}_{((n-p),(p))}(\widehat{C}_w)  +\widetilde{\chi}_{((p-1),(n-p+1))}(\widehat{C}_w) \right),\\
			f^w_{((p-1),(n-p+1))}&=& \frac{1}{2} \left( -\widetilde{\chi}_{((n-p,p), \emptyset)}(\widehat{C}_w)+\widetilde{\chi}_{((n-p),(p))}(\widehat{C}_w)  +\widetilde{\chi}_{((p-1),(n-p+1))}(\widehat{C}_w) \right).
		\end{eqnarray*}
		\item When $n$ is odd,
		$f^w_{((n'),(n'+1))} =\widetilde{\chi}_{((n'),(n'+1))}(\widehat{C}_w) $.
	\end{enumerate}
\end{proposition}

\begin{example} In type $C_9$, the
	families in $\mathrm{Irr}(W)^{\mathrm{ab}}$ are
	\begin{eqnarray*}\{\chi_{((4),(5))} \},~ \{\chi_{((5,4), \emptyset)}, \chi_{((5),(4))}, \chi_{((3),(6))}\},~  \{\chi_{((6,3), \emptyset)}, \chi_{((6),(3))}, \chi_{((2),(7))}\}, \\
		\{\chi_{((7,2), \emptyset)}, \chi_{((7),(2))}, \chi_{((1),(8))}\},~ \{\chi_{((8,1), \emptyset)}, \chi_{((8),(1))}, \chi_{(\emptyset,(9))}\},~ \{\chi_{((9),\emptyset)}\}.\end{eqnarray*}	
	For $w \in W$, the coefficient $f^w_{\chi}$ can be obtained by taking the following linear combinations
	\begin{eqnarray*}
		f^w_{((4),(5))} &= &\widetilde{\chi}_{((4),(5))}(\widehat{C}_w), \\
		f^w_{((5,4), \emptyset)} &=& \frac{1}{2} \left( \widetilde{\chi}_{((5,4), \emptyset)}(\widehat{C}_w)+\widetilde{\chi}_{((5),(4))}(\widehat{C}_w)  -\widetilde{\chi}_{((3),(6))}(\widehat{C}_w) \right),\\
		f^w_{((5),(4))}&=& \frac{1}{2} \left( \widetilde{\chi}_{((5,4), \emptyset)}(\widehat{C}_w)+\widetilde{\chi}_{((5),(4))}(\widehat{C}_w)  +\widetilde{\chi}_{((3),(6))}(\widehat{C}_w) \right),\\
		f^w_{((3),(6))}&=& \frac{1}{2} \left( -\widetilde{\chi}_{((5,4), \emptyset)}(\widehat{C}_w)+\widetilde{\chi}_{((5),(4))}(\widehat{C}_w)  +\widetilde{\chi}_{((3),(6))}(\widehat{C}_w) \right).
	\end{eqnarray*}
\end{example}

We now relate $\mathsf{IP}_w$ to $\mathsf P_H$.
Following \cite{HLL}, call $w$ \emph{smooth} if the Schubert variety
$X_w=\overline{BwB/B}$ is smooth. Let $\pi:\mathfrak g\to\mathfrak g/\mathfrak b \simeq T_{eB}(G/B)$ be the quotient map. Consider
\begin{equation}\label{e WeylHess}
	\Psi:\{w\in W\mid X_w\text{ is smooth}\}\to
	\mathrm{Hess},\quad
	w\mapsto H_w\colonequals \pi^{-1}(T_{eB}X_w).
\end{equation}
A Hessenberg space in the image of $\Psi$ is called
\emph{realizable}. We call such a $w$ a \emph{smooth representative of $H_w$}.
\begin{proposition}[{\cite[Theorem~1.8]{BHL25} and
		\cite[Theorem~A and Corollaries~C and~D]{BHL26}}]\label{p L equals H}
	If $w$ is smooth, then $\mathsf P_{H_w}(q)=\mathsf{IP}_w(q)$.
\end{proposition}

Let $S=\{s_1, \dots, s_n\}$ be the set of simple reflections with $s_n$ corresponding to the long simple root,
and put $J\colonequals S \setminus \{s_n\}$.
Denote by $w_{0,J}$ the longest element in $W_J$.
We write $W^J$ for minimal representatives of $W/W_J$.

\begin{proposition}\label{p realizable}
	Let $0\le j\le n$ and $k=n-j$.
	Then $H_{j,k}$ is realizable. Indeed, $w_j = v_kw_{0,J}$ is smooth and $H_{w_j} = H_{j,k}$, where $v_k = (s_ns_{n-1} \cdots s_{n-k+1}) \cdots (s_ns_{n-1})(s_n)$.
\end{proposition}

\begin{proof}
	By Definition~\ref{def_L_shaped}, the Hessenberg
	function $h=h_{j,k}$ has $h(i)=n$ for $1\le i\le j$.
	Thus the criterion $h(j-1) + h(j) \leq 2n$ of \cite[Theorem~1.2]{HLL} holds, so $H_{j,k}$ is realizable. By \cite[Remark~5.2, (5.2)]{HLL}, $H_{j,k}=H_{w_j}$ holds.
\end{proof}

\begin{theorem}\label{thm char ev}
	Let $j,k\ge0$ with $j+k=n$. For the element $w_j$ in
	Proposition~\ref{p realizable}, we have
	\begin{align}
		\widetilde\chi_{((n-b,b),\emptyset)}(\widehat C_{w_j})
		&=0 &&(1\le b\le\lfloor n/2\rfloor),\label{e ev 0}\\
		\widetilde\chi_{((n-b),(b))}(\widehat C_{w_j})
		&=[n]_q!\,S^{(n)}_{k,b}(q) &&(0\le b\le n),\label{e ev 1}
	\end{align}
	where $S^{(n)}_{k,b}(q)$ is given as follows.
	\begin{equation} \label{e S}
		S^{(n)}_{k,b}(q)
		\colonequals
		\sum_{d=0}^{k}
		q^{\binom{d+1}{2}}
		\binom{k}{d}_q
		K_b(q^{-d};q,n;q),
	\end{equation}
	where the $q$-Krawtchouk polynomial $K_b(q^{-d};q,n;q)$ is defined in \eqref{def Krawtchouk}.
\end{theorem}

\begin{proposition} \label{p poly form}
	Let $j,k\ge0$ with $j+k=n$. Then
	\[
	[n]_q!S^{(n)}_{k,b}(q) =    [j]_q! \frac{[n-b]_q!}{[j-b]_q!} \prod_{i=1}^k (q^b + q^i)  \quad \text{ for } 0 \leq b \leq j,
	\]
	and
	$ S^{(n)}_{k,b}(q) =0$ for $j <b \leq n$.
\end{proposition}

We prove Theorem~\ref{thm char ev} in Section~\ref{s hecke char} and Proposition~\ref{p poly form} in Appendix~\ref{app Krawtchouk sum}.

\medskip
Recall that
$\chi_0=\chi_{((n), \emptyset)}$, $\chi_{2b} = \chi_{((n-b),(b))}$, $\chi_{2b-1}=\chi_{((b-1), (n-b+1))}$ and $\chi'_{2b}=\chi_{((n-b,b), \emptyset)}$.
By Propositions~\ref{p lusztig formula}, \ref{p L equals H} and \ref{p realizable}, Theorem~\ref{thm char ev} and Proposition~\ref{p poly form}, we obtain the following.

\begin{theorem} \label{t H char exact} Assume that $j+k=n$. Put $a_*\colonequals \min\{n, 2j\}$. Then  we have
	\[
	\begin{split}
		&f^{H_{j,k}}_{\chi_{0}}(q) = [n]_q! S^{(n)}_{k,0}(q), \\
		&f^{H_{j,k}}_{\chi_{2b}} (q)= f^{H_{j,k}}_{\chi_{2b-1}}(q)  = \frac{1}{2}[n]_q! \left(S_{k,b}^{(n)}  (q)+ S_{k,n-b+1}^{(n)}(q) \right)  \text{ for } 1 \leq b \leq \lfloor \frac{a_*}{2} \rfloor,\\
		& f^{H_{j,k}}_{\chi'_{2b}}(q) =\frac{1}{2}[n]_q! \left(S_{k,b}^{(n)}  (q)-S_{k,n-b+1}^{(n)}(q) \right)   \text{ for } 1 \leq b \leq \lfloor \frac{a_*}{2} \rfloor.
	\end{split}
	\]
	When $n$ is odd and $n\leq a_*$, $f^{H_{j,k}}_{\chi_{n}}(q) =[n]_q!S^{(n)}_{k,(n+1)/2}(q)$. All other coefficients vanish.
\end{theorem}

\subsection{Hecke character}  \label{s hecke char}
Let $W$ be the Weyl group of type $C_n$ and
let $S=\{s_1, \dots, s_n\}$ be the set of simple reflections with $s_n$ corresponding to the long simple root,
and put $J\colonequals S \setminus \{s_n\}$. The Hecke algebra $\mathcal H$ of $(W,S)$ is the module over the ring $\mathbb Z[q^{\pm\frac{1}{2}}]$ freely generated by $\{T_w\}_{w \in W}$ with the multiplication  satisfying
\begin{eqnarray*}
	T_sT_w
	= \begin{cases}
		T_{sw} & \text{ if } \ell(sw) >\ell(w) \\
		q T_{sw} + (q-1)T_w & \text{ if } \ell(sw) < \ell(w).
	\end{cases}
\end{eqnarray*}
Let $\{C_w'\}_{w \in W}$ be the Kazhdan--Lusztig basis of the Hecke algebra $\mathcal H$. Put $\widehat{C}_w\colonequals q^{\ell(w)/2}C'_w$ for $w \in W$.

We prove Theorem~\ref{thm char ev} in three steps.
First, we factor $\widehat C_{w_j}$ using the parabolic
decomposition.
Next, we recall Koelink's spherical functions for
$(\mathcal H,\mathcal H_J)$. Finally, we compute the trace
on each irreducible module by restricting to its space of
$\mathcal H_J$-invariants.

\subsubsection{Minimal coset representatives}

Recall that $W = \mathbb Z_2^n \rtimes S_n$ and $W_J = S_n$,
where we identify $\mathbb Z_2^n$ with the subgroup of sign changes $\{\pm1\}^n$.
Thus the coset space $W/W_J=W/S_n$ is naturally
identified with $\mathbb Z_2^n$ as a set, and there is a
one-to-one correspondence $\mathbb Z_2^n\to W^J$
mapping $x\in\mathbb Z_2^n$ to the unique element $y_x$
of minimal length in the coset $xW_J$
(\cite[Proposition~2.1]{Koe00}). Define a map
\[
\omega\colon W^J\rightarrow\mathbb Z_{\geq 0}
\]
by $\omega(y_x)=|\{i\mid x_i=-1\}|$ for
$x=(x_1,\dots,x_n)\in\mathbb Z_2^n$.

Elements in $W^J$ can be parametrized by the power set of
$[n]=\{1,2,\dots,n\}$ as follows.
For $1\le\ell\le n$, put
$u_\ell=s_n s_{n-1}\cdots s_{n-\ell+1}$.
For $A=\{\ell_1>\ell_2>\cdots>\ell_d\}\subseteq[n]$, set
\[
x_A=(u_{\ell_1}\cdots u_{\ell_d})^{-1}
=u_{\ell_d}^{-1}\cdots u_{\ell_1}^{-1},
\qquad x_\emptyset=e.
\]
The elements $v_k$ and $w_j$ in Proposition~\ref{p realizable}
satisfy
\begin{align}
	v_k&=x_{[k]}=u_k u_{k-1}\cdots u_1,\label{e vk}\\
	w_j&=v_k w_{0,J}.\label{e wj}
\end{align}
Here $[0]=\emptyset$ and $v_0=e$.

Indeed, right multiplication by
$u_\ell^{-1}=s_{n-\ell+1}\cdots s_n$ moves the entry in
position $n-\ell+1$ to the last position and changes its sign.
Thus $x_{[k]}=u_1^{-1}\cdots u_k^{-1}$ reverses the order of
the last $k$ entries and changes their signs.
Hence $x_{[k]}=v_k$, and \eqref{e vk} follows since $v_k$
is an involution.

\begin{proposition}\label{p coset par}
	We have the following.
	\begin{enumerate}
		\item $\ell(x_{A}) = \sum_{\ell \in A}  \ell$.
		\item $W^J=\{x_{A} \mid A \subset [n]\}$.
		\item $[e,v_k] \cap W^J =\{x_{A}  \in W^J \mid A \subset [k] \}$.
		\item $\omega(x_A)=|A|$.
	\end{enumerate}
\end{proposition}
\begin{proof}
	For $A=\{\ell_1 > \ell_2 > \dots > \ell_d\}$,
	define $\epsilon_A \in \mathbb Z_2^n$ by
	\[
	(\epsilon_A)_i=\begin{cases}
		-1 & \text{ if } n+1-i \in A\\
		1 & \text{ otherwise.}
	\end{cases}
	\]
	Then, by definition, we have $x_A\in\epsilon_AW_J$.
	By \cite[Proposition 2.1]{Koe00}, we have
	$\ell(y_{\epsilon_A})
	= \sum_{j=1}^d ((n+1) - (n+1-\ell_j))
	= \sum_{\ell \in A}\ell$.
	On the other hand,
	$\ell(y_{\epsilon_A}) \leq \ell(x_A)
	\leq \sum_{\ell \in A} \ell$.
	Thus $y_{\epsilon_A}=x_A$ and we get (1) and (2).
	
	If $A \subset [k]$, then a reduced expression of $x_A$
	is obtained as a subword of that of $v_k=x_{[k]}$.
	Conversely, if $x_A \leq v_k$, then
	$\mathrm{supp}\, x_A\subset \mathrm{supp}\, v_k$,
	from which we get $A \subset [k]$, because
	$\mathrm{supp}\, v_k =\{s_j \mid n-k+1 \leq j \leq n\}$.
	This completes the proof of (3).
	Finally, since $x_A=y_{\epsilon_A}$, the definition of $\omega$
	gives $\omega(x_A)=\#\{i\in[n]:(\epsilon_A)_i=-1\}=|A|$,
	which proves (4).
\end{proof}

\subsubsection{Billey--Postnikov decompositions}
First, note that $w_j$ is smooth so that
\[
	C_{w_j}' =q^{-\ell(w_j)/2}\sum_{z \leq w_j}T_z.
\]
Furthermore, $w_j=v_kw_{0,J}$ is a Billey--Postnikov decomposition with respect to $J$.
Here, we say that a parabolic decomposition $w=vu$ with $v  \in W^K$, $u \in W_K$  is a \emph{Billey--Postnikov decomposition} (BP decomposition, in short) with respect to $K \subset S$ if the Poincar\'e polynomials satisfy
\[
	P_w(t) = P^K_v(t)P_u(t),
\]
where the Poincar\'e polynomials are defined as $P_y(t)\colonequals \sum_{x \leq y}t^{\ell(x)}$ for $y \in W$ and $P_y^K(t)\colonequals \sum_{x \in [e,y]\cap W^K} t^{\ell(x)}$ for $y \in W^K$. It is equivalent to
$\operatorname{supp}(v_k)\cap J\subseteq D_L(w_{0,J})=J$ (see~\cite[Proposition 4.2]{RS16}).

An immediate consequence is the following.

\begin{proposition}  \label{p KLdecomp}
	For $0 \leq j \leq n$ and $k=n-j$, let
	\begin{equation} \label{e Dk}
		D_k\colonequals  \sum_{x \in [e, v_k]\cap W^J} T_x.
	\end{equation}
	Then we have
	$\widehat{C}_{w_j} = D_k \widehat{C}_{w_0,J}.$
\end{proposition}
\begin{proof}
	By \cite[Proposition~4.2(b)]{RS16}, the multiplication map
	\[
	([e,v_k]\cap W^J)\times [e,w_{0,J}]
	\to [e,w_j],\qquad (x,y)\mapsto xy,
	\]
	is surjective. It is injective by uniqueness of the parabolic
	decomposition. Since $\ell(xy)=\ell(x)+\ell(y)$, we have
	$T_{xy}=T_xT_y$. Therefore, we obtain
	\[
	\sum_{z \leq w_j} T_z = \left(\sum_{x \in [e,v_k] \cap W^J} T_x \right) \left(\sum_{y \in [e, w_{0,J}]}T_y \right),
	\]
	from which we get the desired decomposition.
\end{proof}

\subsubsection{Spherical functions}
We follow \cite{Koe00} with $p=q$ (see also \cite{Stanton84}).
We extend scalars to $\mathbb C(q^{1/2})$.
Let $\mathcal F$ denote the Hecke algebra of $(W_J, J)$ as a (maximal parabolic) subalgebra of $\mathcal H$. Then $\mathcal F$ is isomorphic to the Hecke algebra of type $A_{n-1}$. Let $\iota$ denote the index representation of $\mathcal F$, the one-dimensional representation  defined by $\iota(T_{s_i})=q$ for $1 \leq i \leq n-1$.  Let
\[
V\colonequals \mathrm{Ind}^{\mathcal H}_{\mathcal F} \, \iota,
\]
the induced representation of $\iota$ from $\mathcal F$ to $\mathcal H$.   Denote by $\rho$ the corresponding action of $\mathcal H$ on~$V$.

We call an element ${\bf v}$ in $V$ \emph{$\mathcal F$-invariant} if it realizes the index representation of $\mathcal F$, that is, $\rho(T_{\sigma}){\bf v}=q^{\ell(\sigma)}{\bf v}$ for all $\sigma \in W_J$.
Put $P_{w_{0,J}}(q)=\sum_{\sigma\in W_J}q^{\ell(\sigma)}=[n]_q!$.
The central idempotent of $\mathcal F$ corresponding to
$\iota$ is given by
\begin{equation}\label{e P}
	P\colonequals \frac{1}{P_{w_{0,J}}(q)}\sum_{\sigma \in W_J}T_{\sigma}  = \frac{1}{[n]_q!}\sum_{\sigma\in W_J}T_\sigma
	\in\mathcal F\subseteq\mathcal H.
\end{equation}
Then $\rho(P)$ is the projection  from $V$ onto the space  of $\mathcal F$-invariant elements in $V$ (\cite[p.~4798]{Koe00}).

We will consider $V$ as $\mathcal H \otimes _{\mathcal F} \mathbb C(q^{1/2}) \simeq \mathcal H P$ on which $\mathcal H$ acts by left multiplication (\cite[p.~4794, Remark~3.2]{Koe00}). Then $\{T_yP\mid y \in W^J\}$ forms a basis of $V $ and we have a decomposition
\[
	V=\bigoplus_{d=0}^n V^d
\]
where $V^d$ is the subspace spanned by $T_yP, y \in W^J$ with $\omega(y)=d$  (\cite[Theorem~3.1 and p.~4803]{Koe00}).
Furthermore, for $y \in W^J$ with $\omega(y)=d$,
\begin{equation} \label{e def vd}
	{\bf v}_d\colonequals Pq^{-\ell(y)}T_yP \in V
\end{equation}  is independent of the choice of $y$ and $\{{\bf v}_0, {\bf v}_1, \dots, {\bf v}_n\}$ forms a basis for the space of $\mathcal F$-invariant elements in $V$ (\cite[Theorem 6.5]{Koe00}).

Define the representation $\rho^*$ of $\mathcal H$ on the dual space $V^*\colonequals \mathrm{Hom}_{\mathbb C(q^{1/2})}(V, \mathbb C(q^{1/2}))$ by
\[
\left(\rho^*(h) \phi\right)(v) = \phi\left( \rho(h^*)v \right)
\]
for $\phi \in V^* $ and $ v \in V $ as in (\cite[Section 6]{Koe00}). Here, $*: \mathcal H \rightarrow \mathcal H$ is the $\mathbb C(q^{1/2})$-linear anti-involution
of $\mathcal H$ determined by $T_w^*=T_{w^{-1}}$.
We call an element $\phi \in V^*$ \emph{$\mathcal F$-invariant} if $\rho^*(T_{\sigma})\phi = q^{\ell(\sigma)}\phi$ for all $\sigma \in W_J$.
Then $V^*$ admits the multiplicity-free decomposition
\[
V^*=\bigoplus_{f=0}^n U_f,
\]
where $U_f$ is the irreducible $\mathcal H$-module with
character $\widetilde \chi_{((n-f),(f))}$ (\cite[Corollary 6.3]{Koe00}). Each $U_f$ contains a (unique) nonzero $\mathcal F$-invariant element $\phi_f$ normalized by  $\phi_f(P)=1$ (\cite[Proposition 6.6]{Koe00}).
Such $\phi_f$, for $0 \leq f \leq n$, are called \emph{zonal spherical functions}.

One of the main results of \cite{Koe00} is the following description of zonal spherical functions in terms of the $q$-Krawtchouk polynomials. The $q$-Krawtchouk polynomials  $K_f(q^{-x};a,n;q)$, for $0 \leq f \leq n$, are the polynomials in $q^{-x}$ defined  by
\begin{equation}\label{def Krawtchouk} K_f(q^{-x};a,n;q)={_3}\phi_2 \left( \begin{array}{c}
		q^{-f}, q^{-x},-q^{f-n}/a \\
		q^{-n},0
	\end{array} ;q,q\right)
\end{equation}
where ${ }_3\phi_2$ is defined in \eqref{e hyper 32}.

\begin{proposition}[{\cite[Theorem 7.8]{Koe00}, \cite{Stanton84}}] \label{p Koelink}
	For $0\le f,d\le n$, we have
	$\phi_f({\bf v}_d) =K_f(q^{-d};q,n;q)$.
\end{proposition}

The $q$-Krawtchouk polynomials also appear as scalar multiples of the action of ${\bf v}_d \in   P\mathcal H P =V^{\mathcal F}$ on $\phi_f \in (U_f)^{\mathcal F}$, which will be used in the next subsection.

\begin{proposition}  \label{p multiple}
	For $0\le f,d\le n$, we have
	$\rho^*({\bf v}_d)\phi_f = K_f(q^{-d};q,n;q)\phi_f.$
\end{proposition}

\begin{proof}  We will show that
	\[
	\rho^*({\bf v}_d)\phi_f = \phi_f({\bf v}_d)\phi_f.
	\] 
	(Then we get the desired result by Proposition \ref{p Koelink}.)
	Since ${\bf v}_d = P{\bf v}_d P$, $\rho^*({\bf v}_d)$ preserves the one-dimensional space spanned by $\phi_f$. Thus there is $\lambda \in \mathbb C(q^{1/2})$ such that
	\[
	\rho^*({\bf v}_d)\phi_f = \lambda\phi_f.
	\]
	Evaluating at $P$, we get
	\[\lambda =
	\left(\rho^*({\bf v}_d)\phi_f \right) (P)
	= \phi_f(\rho({\bf v}_d^*)P).
	\]
	
	Since $v_d$ in \eqref{e def vd} is independent of the choice of $y$,
	we may take $y=x_{[d]}$ by parts~\textup{(2)} and~\textup{(4)}
	of Proposition~\ref{p coset par}.
	By \eqref{e vk} and the definition of $x_{[d]}$, we have
	$x_{[d]}^{-1}=x_{[d]}$. Moreover, $P^*=P$ by \eqref{e P} since $W_J$ is closed under taking inverses. Thus
	\[
	\mathbf v_d^* = (Pq^{-\ell(y)}T_yP)^* = Pq^{-\ell(y)}T_{y^{-1}}P = \mathbf v_d.
	\]
	Therefore, $ \rho({\bf v}^*_d)P  = {\bf v}_d P = {\bf v}_d$ and we get $\lambda = \phi_f({\bf v}_d)$.
\end{proof}

\subsubsection{Evaluation}
In this subsection, we will prove Theorem \ref{thm char ev}.
From $\widehat{C}_{w_j}=D_k\widehat{C}_{w_{0,J}} =D_k[n]_q! P$ (Proposition \ref{p KLdecomp}, \eqref{e P}),
\[
	\widetilde{\chi}(\widehat{C}_{w_j}) =  [n]_q!\, \mathrm{Tr}(D_kP, V_{\widetilde{\chi}}),
\]
where $V_{\widetilde{\chi}}$ is the irreducible representation space of $\mathcal H$ with character $\widetilde{\chi}$.
We reduce the computation of the trace to the computation on the space of $\mathcal F$-invariant elements.
\begin{lemma} \label{l Tr rest to inv}
	Let $U$ be a representation of $\mathcal H$. Then
	\[
		\mathrm{Tr}(\widehat{C}_{w_j}, U) = [n]_q! \,\mathrm{Tr}(PD_kP, U^{\mathcal F}).
	\]
	In particular, if $U^{\mathcal F}=0$, then  $\mathrm{Tr}(\widehat{C}_{w_j}, U)  =0$.
\end{lemma}
\begin{proof}
	Since $P^2=P$ and $\mathrm{Im}P =U^{\mathcal F}$, $U$ is the direct sum $U^{\mathcal F} \oplus \mathrm{ker P}$. Write
	$D_k=\begin{pmatrix}
		A&B\\C&D
	\end{pmatrix}$.
	Then
	\[
	D_kP=
	\begin{pmatrix}
		A & 0 \\ C & 0
	\end{pmatrix}~\text{ and }~
	PD_kP=
	\begin{pmatrix}
		A & 0 \\ 0 & 0
	\end{pmatrix}.
	\]
	Therefore, $\mathrm{Tr}(D_kP, U) =\mathrm{Tr}(PD_kP, U^{\mathcal F})$.
\end{proof}

By \cite[Lemma 6.1.4]{GecPfe00}, for a bipartition $(\lambda, \mu)$ with $|\lambda|=a$ and $|\mu|=b$ and $a+b=n$, 
\[
	\mathrm{Res}_{W_J}^{W}(\chi_{(\lambda, \mu)}) = \mathrm{Ind}_{S_{a}\times S_{b}}^{S_n} (\chi_{\lambda}  \chi_{\mu}) =\sum_{\nu} c^{\nu}_{\lambda \mu}\chi_{\nu},
\]
where $c^{\nu}_{\lambda \mu}$ are Littlewood--Richardson coefficients. Thus if $V_{\chi_{(\lambda,\mu)}}^{S_n}$ is nonzero, then  $\lambda \subset (n)$, so that $\lambda=(m)$ for some $m \leq n$. (For the properties of $c^{\nu}_{\lambda \mu}$ see \cite[Section 6.1.6]{GecPfe00}.)
Since $P$ is an idempotent, $\widetilde\chi(P)$ is independent
of $q$. Specializing at $q^{1/2}=1$, we obtain
\[
\dim V_{\widetilde\chi}^{\mathcal F}
=\widetilde\chi(P)
=\frac{1}{|W_J|}\sum_{w\in W_J}\chi(w)
=\dim V_\chi^{W_J}.
\]
By Lemma~\ref{l Tr rest to inv}, we get the vanishing
\eqref{e ev 0}.

\medskip
For the evaluation \eqref{e ev 1}, we  express $PD_kP$ in terms of ${\bf v}_d$.

\begin{lemma} \label{l PDP}
	We have $PD_kP=\sum_{d=0}^{k}q^{{d+1 \choose 2} }{k \choose d}_q {\bf v}_d.$
\end{lemma}
\begin{proof} 
	By Proposition~\ref{p coset par}, we have
	$D_k=\sum_{A \subset[k]}T_{x_A}.$
	For $A\subseteq[k]$ with $|A|=d$, Proposition~\ref{p coset par}\textup{(4)}
	and \eqref{e def vd} give $PT_{x_A}P=q^{\ell(x_A)} \mathbf v_d$.
	Thus we obtain
	\[
	PD_kP = \sum_{d=0}^{k} \left(\sum_{\substack{A \subset[k] \\ |A|=d}}q^{\sum_{l \in A}l}\right) {\bf v}_d.
	\]
	Now the assertion
	follows from comparing the coefficient of $z^d$ in the equality
	\[
	\prod_{l=1}^k(1+q^lz)=\sum_{d=0}^kq^{{d+1 \choose 2} }{k \choose d}_q z^d.
	\]
\end{proof}
By Lemmas~\ref{l Tr rest to inv} and~\ref{l PDP}, we have
\[
\widetilde{\chi}(\widehat{C}_{w_j}) = [n]_q! \sum_{d=0}^{k}q^{{d+1 \choose 2} }{k \choose d}_q \,\mathrm{Tr}({\bf v}_d, V_{\widetilde{\chi}}^{\mathcal F}).
\]
For $\chi=\chi_{((n-f),(f))}$, we have $V_{\widetilde\chi}\simeq U_f$.
Since $U_f^{\mathcal F}$ is spanned by $\phi_f$,
Proposition~\ref{p multiple} gives
\[
\operatorname{Tr}(v_d,V_{\widetilde\chi}^{\mathcal F})
=K_f(q^{-d};q,n;q).
\]
Therefore, we get \eqref{e ev 1}. This completes the proof of Theorem~\ref{thm char ev}.

\appendix

\section{$q$-identities}  \label{s app identities}

We use the identities in this appendix to solve the linear systems for the Green functions and graded multiplicities associated with $H_{a,0}$ and $H_{a-1,1}$ (Theorems~\ref{main_1} and~\ref{main_3}).
For general $H_{j,k}$, these identities give explicit expressions for the $q$-Krawtchouk sums and the entries of $T^{(n)}$ that appear in the multiplicity formulas of Theorem~\ref{thm_main4}.

\subsection{$q$-notation and summation identities}  
For integers $0\le k\le n$, we define the $q$-integer, the $q$-factorial,
and the $q$-binomial coefficient by
\[
[k]_q \colonequals \sum_{i=0}^{k-1}q^i, \quad [k]_{q}!\colonequals \prod_{i=1}^k [i]_q, ~\text{ and }~{n\choose k}_q \colonequals \frac{[n]_q!}{[k]_q![n-k]_q!}.
\]
Here, we set $[0]_q!=1$ and $\binom{n}{k}_q=0$ unless $0\le k\le n$.
Also, we define
$
[2k]_{q}!! \colonequals \prod_{i=1}^k[ 2i]_q. 
$

Define the {\it $q$-shifted factorial} $(a;q)_m$ as follows: set $(a;q)_0=1$, and  for $m \geq 1$, define
\[
(a;q)_m\colonequals \prod_{\ell=0}^{m-1}(1-aq^{\ell}).
\]
Then $[m]_q! =\frac{(q;q)_m}{(1-q)^m}$ and
$[2m]_q!! =\frac{(q^2;q^2)_m}{(1-q)^m}$.
We define the basic hypergeometric series by
\[
{ }_2\phi_1\left(
\begin{matrix}a,b\\c \end{matrix};q,z \right)\colonequals \sum_{m=0}^{\infty} \frac{(a;q)_m(b;q)_m}{(c;q)_m} \frac{z^m}{(q;q)_m},
\]
\begin{equation}
	\label{e hyper 32}
	{_3}\phi_2 \left( \begin{array}{c}
		a_1, a_2, a_3\\
		b_1,b_2
	\end{array} ;q,z\right)\colonequals \sum_{k=0}^{\infty}\frac{(a_1;q)_k(a_2;q)_k(a_3;q)_k}{(b_1;q)_k(b_2;q)_k} \frac{z^k}{(q;q)_k}.
\end{equation}
For $0\le f,d\le n$, the series defining $K_f(q^{-d};a,n;q)$ terminates at $\min\{f,d\}$.

We use the $q$-Pascal identity to relate the sums in the multiplicity equations for $H_{a,0}$ and $H_{a-1,1}$.
For $n\ge1$ and $0\le k\le n$, its two forms are
\begin{equation} \label{e q_binomial}
	{n \choose k}_q = {n-1 \choose k-1}_q + q^k{n-1 \choose k}_q = q^{n-k}{n-1 \choose k-1}_q + {n-1 \choose k}_q.
\end{equation}
To compute the entries of $T^{(n)}$, we use the
$q$-Chu--Vandermonde identity~\cite[(1.5.2)]{GaRa90},
\begin{equation} \label{e Vander}
	{ }_2\phi_1\left(
	\begin{matrix}q^{-n},b\\c \end{matrix};q,cq^n/b \right) =\frac{(c/b;q)_n}{(c;q)_n}.
\end{equation}
To evaluate the $q$-Krawtchouk sum, we use the $q$-Pfaff--Saalsch\"utz identity~\cite[(1.7.2)]{GaRa90},
\begin{equation} \label{e Saal}
	{ }_3\phi_2  \left( \begin{array}{c}
		a , c, q^{-N}\\
		e,ace^{-1}q^{1-N}
	\end{array} ;q,q\right) =\frac{(e/a;q)_N(e/c;q)_N}{(e;q)_N(e/(ac);q)_N}.
\end{equation}

\subsection{Matrix inversion and the multiplicity equations}
The inverses of the matrices $A$ and $\widetilde B$ in the following lemma give the inverse of the normalized Green function matrix $\overline K$ in Proposition~\ref{p K inverse}.
Put $Q=q^2$.

\begin{lemma}  \label{l K inverse} Fix $n$.
	Define the matrices $A$ and $\widetilde B$ as follows.
	For $n \geq s \geq r \geq 0$ and  $\lfloor \frac{n}{2} \rfloor  \geq t \geq p \geq 0  $, put
	\[
	\begin{split}
		&A_{s,r}\colonequals  {n-r \choose \lfloor \frac{s-r}{2} \rfloor}_Q,    \qquad \widetilde{B}_{t,p}\colonequals q^{t-p} \frac{[n-2p]_Q! [n-2t+1]_Q}{[t-p]_Q![n-t-p+1]_Q!},
	\end{split}
	\]
	and
	\[
	\begin{split}
		&\widehat {A}_{s,r}\colonequals 
		\begin{cases}
			\displaystyle  (-1)^k Q^{k+1 \choose 2} {n-r-k \choose k}_Q &\text{ if } s-r=2k \\[5 pt]
			\displaystyle (-1)^{k+1}Q^{k+1 \choose 2} {n-r-k-1 \choose k}_Q &\text{ if } s-r=2k+1,
		\end{cases}     \\
		&\widehat{B}_{t,p}\colonequals (-1)^{t-p}q^{(t-p)^2} {n-t-p \choose t-p}_Q.
	\end{split}
	\]
	All entries above the diagonal are zero.
	Then $\widehat A=A^{-1}$ and $\widehat B=\widetilde B^{-1}$.
\end{lemma}

\begin{proof}
	For integers $0\le \ell\le k\le m$, we use the identity
	\begin{equation}\label{e two binomial}
		\binom{k}{\ell}_Q\binom{m-\ell}{k}_Q
		= \binom{m-\ell}{\ell}_Q\binom{m-2\ell}{k-\ell}_Q.
	\end{equation}
	
	For $0\le r\le s\le n$, we split
	$(A\widehat A)_{s,r}=\sum_{p=r}^s A_{s,p}\widehat A_{p,r}$
	according to the parity of $p-r$. Put $h=\lfloor(s-r)/2\rfloor$.
	The contribution from even $p-r$ is
	\[
	\begin{aligned}
		\sum_{k=0}^h A_{s,r+2k}\widehat A_{r+2k,r}
		&=\sum_{k=0}^h (-1)^k Q^{\binom{k+1}{2}}
		\binom{n-r-2k}{h-k}_Q \binom{n-r-k}{k}_Q\\
		&=\sum_{k=0}^h (-1)^k Q^{\binom{k+1}{2}}
		\binom{h}{k}_Q \binom{n-r-k}{h}_Q
		=1,
	\end{aligned}
	\]
	where the second equality follows from \eqref{e two binomial} and the last from \eqref{e Vander i_2} below.
	
	For $s>r$, the identity
	$\widehat A_{r+1+2k,r}=-\widehat A_{r+1+2k,r+1}$ gives
	\[
	\sum_{\substack{r\le p\le s\\ p-r\text{ odd}}}
	A_{s,p}\widehat A_{p,r}
	= -\sum_{k=0}^{\lfloor(s-r-1)/2\rfloor}
	A_{s,r+1+2k}\widehat A_{r+1+2k,r+1}
	= -1,
	\]
	where the last equality follows from the even sum above with $r+1$
	in place of $r$. Thus $(A\widehat A)_{s,r}=0$ for $s>r$.
	When $s=r$, only the even contribution occurs, so
	$(A\widehat A)_{r,r}=1$. Since both matrices are lower triangular,
	this proves $A\widehat A=I$.
	
	For $\widetilde B$, we use the identity
	\[
	\widetilde B_{t,u}
	=q^{t-u}\left(
	\binom{n-2u}{t-u}_Q
	-Q^{n-2t+1}\binom{n-2u}{t-u-1}_Q
	\right).
	\]
	Suppose that $t>p$, and put $k=t-p$ and $m=n-2p$.
	Setting $\ell=u-p$ and applying \eqref{e two binomial}
	to each of the two terms gives
	\[
	\begin{aligned}
		q^{-k}(\widetilde B\widehat B)_{t,p}
		&=\sum_{\ell=0}^{k}(-1)^\ell Q^{\binom{\ell}{2}}
		\binom{k}{\ell}_Q\binom{m-\ell}{k}_Q
		-Q^{m-2k+1}
		\sum_{\ell=0}^{k-1}(-1)^\ell Q^{\binom{\ell}{2}}
		\binom{k-1}{\ell}_Q\binom{m-\ell}{k-1}_Q.
	\end{aligned}
	\]
	By \eqref{e Vander i_1}, the first sum equals $Q^{k(m-k)}$.
	Applying the same identity with $k-1$ in place of $k$, the second sum equals $Q^{(k-1)(m-k+1)}$. Since
	both terms have the same power of $Q$,  
	they cancel. Both matrices are lower triangular with diagonal entries equal to $1$, so $\widetilde B\widehat B=I$.
	
	It remains to verify the two summation identities used above:
	for $0\le k\le m$, we have
	\begin{align}
		\sum_{\ell=0}^k (-1)^\ell Q^{\binom{\ell+1}{2}}
		\binom{k}{\ell}_Q \binom{m-\ell}{k}_Q
		&= 1, \label{e Vander i_2}\\
		\sum_{\ell=0}^k (-1)^\ell Q^{\binom{\ell}{2}}
		\binom{k}{\ell}_Q \binom{m-\ell}{k}_Q
		&= Q^{k(m-k)}. \label{e Vander i_1}
	\end{align}
	By the finite $q$-binomial theorem and the generating function
	\[
	\sum_{j\ge0}\binom{j+k}{k}_Q z^j=\frac{1}{(z;Q)_{k+1}},
	\]
	the left-hand sides of \eqref{e Vander i_2} and \eqref{e Vander i_1}
	are the coefficients of $z^{m-k}$ in
	\[
	\frac{(Qz;Q)_k}{(z;Q)_{k+1}}=\frac{1}{1-z}
	\qquad\text{and}\qquad
	\frac{(z;Q)_k}{(z;Q)_{k+1}}=\frac{1}{1-Q^kz},
	\]
	respectively. This gives both identities.
\end{proof}

\medskip

The left-hand side of the following identity is the Poincar\'e polynomial
of $\mathrm{IGr}(L,\mathbb C^{2N})$.
Taking $N=n-r$ and $L=a-r$ gives the identity used to verify the multiplicity equation~\eqref{e system s}
for $H_{a,0}$ in the proof of Proposition~\ref{thm_horizontal}.

\begin{lemma}\label{l even odd}
	For integers $0\le L\le N$, we have
	\[
	\frac{[2N]_q!!}{[L]_q!\,[2N-2L]_q!!}
	=
	\sum_{t=0}^L q^{\binom{L-t+1}{2}}
	\qbinom{2N-L-t}{L-t}
	\binom{N}{\lfloor t/2\rfloor}_{q^2}.
	\]
\end{lemma}

\begin{proof}
	Let $S_{N,L}$ denote the sum on the right-hand side. Since $S_{N,0}=1$, it suffices to prove  
	\begin{equation}\label{eq_SNL}
		[L]_q S_{N,L}=[2N]_q S_{N-1,L-1}\quad (1\le L\le N).
	\end{equation}
	For $0\le a\le\lfloor L/2\rfloor$, put
	\begin{equation}\label{e def even odd}
		\begin{aligned}
			E_a \colonequals  q^{\binom{L-2a+1}{2}}\qbinom{2N-L-2a}{L-2a}\quad \text{and}\quad O_a \colonequals  q^{\binom{L-2a}{2}}\qbinom{2N-L-2a-1}{L-2a-1}.
		\end{aligned}
	\end{equation}
	Grouping the terms with $t=2a$ and
	$t=2a+1$ in $S_{N,L}$, and those with $t=2a-1$ and $t=2a$ in
	$S_{N-1,L-1}$, gives
	\[
	\begin{aligned}
		S_{N,L}
		&=\sum_{a=0}^{\lfloor L/2\rfloor}
		\binom{N}{a}_Q(E_a+O_a),\\
		S_{N-1,L-1}
		&=\sum_{a=0}^{\lfloor L/2\rfloor}
		\left(\binom{N-1}{a-1}_Q E_a+\binom{N-1}{a}_Q O_a\right).
	\end{aligned}
	\]
	Since $[2x]_q=(1+q)[x]_Q$, we have
	\[
	[2N]_q\binom{N-1}{a-1}_Q=[2a]_q\binom{N}{a}_Q
	\quad\text{ and }\quad
	[2N]_q\binom{N-1}{a}_Q=[2N-2a]_q\binom{N}{a}_Q.
	\]
	Thus, to prove \eqref{eq_SNL}, it suffices to show that
	\begin{equation}\label{eq_SNL 1}
		[L]_q(E_a+O_a)=[2a]_q E_a+[2N-2a]_q O_a
	\end{equation}
	for each $a$.
	By \eqref{e def even odd},
	\[
	[L-2a]_q E_a=q^{L-2a}[2N-L-2a]_q O_a.
	\]
	By
	$[L]_q-[2a]_q=q^{2a}[L-2a]_q$ and
	$[2N-2a]_q-[L]_q=q^L[2N-L-2a]_q$, we get \eqref{eq_SNL 1}.
\end{proof}

We use the following lemma in the proof of Proposition~\ref{thm_L_shaped} to verify the multiplicity equation for $H_{a-1,1}$ corresponding to the nontrivial character of the component group.
\begin{lemma}\label{l system2 LLL}
	For integers $0\le L\le N$, we have
	\[
	\frac{[2N]_q!!}{[L]_q!\,[2N-2L]_q!!}
	= \sum_{z=0}^{\lfloor L/2\rfloor}
	q^{\binom{L-2z}{2}}
	\qbinom{2N-L-2z+1}{L-2z}
	\left(
	\binom{N}{z}_Q-Q^{N-2z+1}\binom{N}{z-1}_Q
	\right).
	\]
\end{lemma}
\noindent With $N=n-2u$, $L=a-2u$, and $z=t-u$, the factor in parentheses on the right-hand side becomes $B^{(n)}_{t,u}(Q)$, and the identity specializes to~\eqref{e ABC 1}.
\begin{proof}
	We show that the right-hand side is the sum $S_{N,L}$ in the proof of Lemma~\ref{l even odd}. Let $h=\lfloor L/2\rfloor$ and set
	\[
	D_a\colonequals q^{\binom{L-2a}{2}}\qbinom{2N-L-2a+1}{L-2a}
	\qquad (0\le a\le h),
	\quad\text{ and }\quad D_{h+1}\colonequals 0.
	\]
	Splitting the sum into two terms and shifting the index in the second
	gives
	\[
	\sum_{a=0}^h \binom{N}{a}_Q
	\bigl(D_a-Q^{N-2a-1}D_{a+1}\bigr).
	\]
	We claim that $D_a-Q^{N-2a-1}D_{a+1}=E_a+O_a$, where $E_a$ and $O_a$
	are defined in~\eqref{e def even odd}.
	
	To see this, put $k=L-2a$ and $M=2N-L-2a+1$. For $k\ge2$, two
	applications of the $q$-Pascal identity give
	\[
	\qbinom{M}{k}-q^{M-k}\qbinom{M-2}{k-2}
	=q^k\qbinom{M-1}{k}+\qbinom{M-2}{k-1}.
	\]
	Multiplying by $q^{\binom{k}{2}}$ gives the claim, since
	$Q^{N-2a-1}q^{\binom{k-2}{2}}=q^{\binom{k}{2}+M-k}$.
	For $k=0$ and $k=1$, we have $D_{a+1}=0$, and the claim reduces to
	$1=1$ and $[M]_q=q[M-1]_q+1$, respectively.
	
	The right-hand side is therefore
	$\sum_{a=0}^h\binom{N}{a}_Q(E_a+O_a)=S_{N,L}$, as required.
\end{proof}

\subsection{The entries of the matrix $T^{(n)}$}\label{app transport entries}

The matrix $T^{(n)}$ in the formula $f^{(n)}=f^{(m)}T^{(n)}$ is given by the product $K^{(m)}E^{(n)}(K^{(n)})^{-1}$. The following form of the $q$-Chu--Vandermonde identity evaluates the finite sums that arise when we compute the entries of this product.

\begin{lemma} \label{l app t}
	Let $k,\alpha,L$ be integers with $0\le k\le\alpha$ and $L\ge\alpha+k$. Then
	\begin{equation} \label{e chu var}
		\sum_{i=0}^k (-1)^i q^{i \choose 2}{k \choose i}_q \frac{[L-i]_q!}{[\alpha-i]_q!} =q^{\alpha k}\frac{[L-\alpha]_q![L-k]_q!}{[L-\alpha-k]_q![\alpha]_q!}.
	\end{equation}
\end{lemma}

\begin{proof}
	In terms of $q$-shifted factorials, the left-hand side of \eqref{e chu var} is
	\[
	\frac{[L]_q!}{[\alpha]_q!}\,
	{}_2\phi_1\!\left(\begin{matrix} q^{-k},q^{-\alpha}\\ q^{-L} \end{matrix};q,q^{k+\alpha-L}\right).
	\]
	By \eqref{e Vander}, the series equals $(q^{\alpha-L};q)_k/(q^{-L};q)_k$, giving \eqref{e chu var}.
\end{proof}

\begin{proof}[Sketch of the proof of Proposition~\ref{p transport T}]
	Put $\delta=n-m>0$. For $v=m,n$, let $A^{(v)}$ and $B^{(v)}$
	be the lower triangular matrices with entries $A^{(v)}_{s,r}(Q)$
	and $B^{(v)}_{t,u}(Q)$ defined in \eqref{e def A} and \eqref{e def B},
	respectively. We restrict their indices to $0,\ldots,m$ for $A^{(v)}$
	and to $0,\ldots,\lfloor m/2\rfloor$ for $B^{(v)}$.
	Let $\mathcal E$ and $\mathcal E'$ be the diagonal matrices with entries
	\[
	\mathcal E_{r,r}=\binom{n-r}{\delta}_Q
	\quad\text{ and }\quad
	\mathcal E'_{u,u}=\binom{n-2u}{\delta}_Q,
	\]
	respectively, and set
	\begin{equation}\label{e def R S}
		R=A^{(m)}\mathcal E(A^{(n)})^{-1}
		\quad\text{and}\quad
		S=B^{(m)}\mathcal E'(B^{(n)})^{-1}.
	\end{equation}
	
	To include the zero-orbit column, write $Y_0=X_0$ and $Y_t=X'_{2t}$ for $t\ge1$.
	Let $d_r^{(v)}=r(2v+1-r)$ denote the dimension of the nilpotent orbit of Jordan type $2^r1^{2v-2r}$ in type $C_v$.
	Substituting the Green function formulas
	of Theorem~\ref{main_3} and the diagonal entries in \eqref{e matrix E}
	into $T^{(n)}=K^{(m)}E^{(n)}(K^{(n)})^{-1}$ gives
	\[
	\begin{aligned}
		T^{(n)}_{X_s,X_r}
		&=[2\delta]_q!!\,q^{(d_r^{(n)}-d_s^{(m)})/2}R_{s,r},\\
		T^{(n)}_{Y_t,Y_u}
		&=[2\delta]_q!!\,q^{(d_{2u}^{(n)}-d_{2t}^{(m)})/2+t-u}S_{t,u}.
	\end{aligned}
	\]
	
	Let $\Sigma_k(L,\alpha)$ denote the sum on the left-hand side of \eqref{e chu var} with $q$ replaced by $Q$.
	To compute $R_{s,r}$, put $M=m-r$, $N=n-r$, and $k=\lfloor(s-r)/2\rfloor$.
	In the sum for the $(s,r)$-entry of $A^{(m)}\mathcal E(A^{(n)})^{-1}$, the index $\kappa$ runs from $r$ to $s$.
	Writing $\kappa=r+2i$ or $\kappa=r+2i+1$ according to the parity of $\kappa-r$ and using the formulas for $\overline L$ in Proposition~\ref{p K inverse}, we obtain
	\[
	R_{s,r}
	=\frac{\Sigma_k(N-1,M-k)}{[\delta]_Q!\,[k]_Q!}R_{s,r}', \quad\text{where }~R_{s,r}'=
	\begin{cases}
		Q^k[N-k]_Q,                  & \text{if }s-r=2k,\\
		Q^{M-k}[\delta+k]_Q,         & \text{if }s-r=2k+1.
	\end{cases}
	\]
	For $S_{t,u}$, put $k=t-u$ and $A=m-t-u+1$. In the sum
	\[
	S_{t,u}=\sum_{\kappa=u}^t
	B^{(m)}_{t,\kappa}\,\mathcal E'_{\kappa,\kappa}\,
	\bigl((B^{(n)})^{-1}\bigr)_{\kappa,u},
	\]
	set $\kappa=u+i$. Substituting the matrix entries and cancelling common $Q$-factorials gives
	\[
	S_{t,u}
	=\frac{[A-k]_Q}{[\delta]_Q!\,[k]_Q!}\,
	\Sigma_k(A+k+\delta-1,A).
	\]
	Substituting the evaluations from Lemma~\ref{l app t} into the expressions for $T^{(n)}_{X_s,X_r}$ and $T^{(n)}_{Y_t,Y_u}$ gives the stated formulas. Taking $u=0$ in the latter gives the formula for $T^{(n)}_{X'_{2t},X_0}$ for $t\ge1$.
\end{proof}

\subsection{A product formula for the $q$-Krawtchouk sum}\label{app Krawtchouk sum}
When $n=j+k$, the multiplicity formulas in Theorem~\ref{t H char exact} involve the sums $S^{(n)}_{k,b}(q)$.
The product formula below evaluates these sums for $0\le b\le j$ and shows that they vanish for $j<b\le n$.

\begin{proof}[Proof of Proposition~\ref{p poly form}]
	Substituting the expansion of $K_b(q^{-d};q,n;q)$
	from~\eqref{def Krawtchouk} into the definition of $S^{(n)}_{k,b}(q)$
	and interchanging the two finite sums gives
	\[
	S^{(n)}_{k,b}(q)
	=\sum_{r=0}^{\min\{b,k\}}
	\frac{(q^{-b};q)_r(-q^{b-n-1};q)_r}
	{(q^{-n};q)_r(q;q)_r}\,q^r
	\sum_{d=r}^{k} q^{\binom{d+1}{2}}\binom{k}{d}_q(q^{-d};q)_r.
	\]
	
	To evaluate the inner sum, use
	$(q^{-d};q)_r=(-1)^r q^{-dr+\binom{r}{2}}(q;q)_d/(q;q)_{d-r}$
	and set $e=d-r$. We obtain
	\begin{equation}\label{e I}
		\begin{aligned}
			\sum_{d=r}^{k} q^{\binom{d+1}{2}}\binom{k}{d}_q(q^{-d};q)_r
			&=(-1)^r\frac{(q;q)_k}{(q;q)_{k-r}}
			\sum_{e=0}^{k-r}q^{\binom{e+1}{2}}\binom{k-r}{e}_q\\
			&=(-1)^r\frac{(q;q)_k}{(q;q)_{k-r}}(-q;q)_{k-r}\\
			&=(-q;q)_k\frac{(q^{-k};q)_r}{(-q^{-k};q)_r},
		\end{aligned}
	\end{equation}
	where the second equality follows from the finite $q$-binomial theorem and the last follows by applying $(1-q^{-i})/(1+q^{-i})=-(1-q^i)/(1+q^i)$ for $i=k-r+1,\ldots,k$.

	Substituting \eqref{e I} into the outer sum gives
	\[
	\begin{aligned}
		S^{(n)}_{k,b}(q)
		&=(-q;q)_k\,{}_3\phi_2\!\left(
		\begin{matrix}
			q^{-b},q^{-k},-q^{b-n-1}\\
			q^{-n},-q^{-k}
		\end{matrix};q,q\right)=\frac{(q^{b-n};q)_k(-q^{1-b};q)_k}{(q^{-n};q)_k}.
	\end{aligned}
	\]
	The second equality is the identity~\eqref{e Saal} with $N=k$, $a=q^{-b}$,
	$c=-q^{b-n-1}$, and $e=q^{-n}$.
	
	Recall that $j=n-k$.
	If $j<b\le n$, then $(q^{b-n};q)_k$ contains the factor $1-q^0$, so $S^{(n)}_{k,b}(q)=0$. For $0\le b\le j$, we have
	$\frac{(q^{b-n};q)_k}{(q^{-n};q)_k}=q^{bk}\frac{\binom{n-b}{k}_q}{\binom{n}{k}_q}$ and $(-q^{1-b};q)_k=q^{-bk}\prod_{i=1}^{k}(q^b+q^i)$.
	The factors $q^{bk}$ and $q^{-bk}$ cancel, and multiplying by $[n]_q!$
	gives the claimed formula.
\end{proof}


\begin{thebibliography}{10}
	
	\bibitem{AHMMS20}
	Takuro Abe, Tatsuya Horiguchi, Mikiya Masuda, Satoshi Murai, and Takashi Sato.
	\newblock Hessenberg varieties and hyperplane arrangements.
	\newblock {\em J. Reine Angew. Math.}, 764:241--286, 2020.
	
	\bibitem{AN21}
	Alex Abreu and Antonio Nigro.
	\newblock Chromatic symmetric functions from the modular law.
	\newblock {\em J. Combin. Theory Ser. A}, 180:Paper No. 105407, 30, 2021.
	
	\bibitem{AN25}
	Alex Abreu and Antonio Nigro.
	\newblock A geometric approach to characters of {H}ecke algebras.
	\newblock {\em J. Reine Angew. Math.}, 821:53--114, 2025.
	
	\bibitem{BroCho18}
	Patrick Brosnan and Timothy~Y. Chow.
	\newblock Unit interval orders and the dot action on the cohomology of regular
	semisimple {H}essenberg varieties.
	\newblock {\em Adv. Math.}, 329:955--1001, 2018.
	
	\bibitem{BHL25}
	Patrick Brosnan, Jaehyun Hong, and Donggun Lee.
	\newblock Geometry of regular semisimple {L}usztig varieties.
	\newblock Preprint, arXiv:2504.15868.
	
	\bibitem{BHL26}
	Patrick Brosnan, Jaehyun Hong, and Donggun Lee.
	\newblock {H}essenberg character.
	\newblock arXiv:2611.06852.
	
	\bibitem{BalCro24}
	Ana B\u{a}libanu and Peter Crooks.
	\newblock Perverse sheaves and the cohomology of regular {H}essenberg
	varieties.
	\newblock {\em Transform. Groups}, 29(3):909--933, 2024.
	
	\bibitem{Car93}
	Roger~W. Carter.
	\newblock {\em Finite groups of {L}ie type}.
	\newblock Wiley Classics Library. John Wiley \& Sons, Ltd., Chichester, 1993.
	\newblock Conjugacy classes and complex characters, Reprint of the 1985
	original, A Wiley-Interscience Publication.
	
	\bibitem{CVX20}
	Tsao-Hsien Chen, Kari Vilonen, and Ting Xue.
	\newblock Springer correspondence, hyperelliptic curves, and cohomology of
	{F}ano varieties.
	\newblock {\em Math. Res. Lett.}, 27(5):1281--1323, 2020.
	
	\bibitem{ChoHuh19}
	Soojin Cho and Jisun Huh.
	\newblock On {$e$}-positivity and {$e$}-unimodality of chromatic
	quasi-symmetric functions.
	\newblock {\em SIAM J. Discrete Math.}, 33(4):2286--2315, 2019.
	
	\bibitem{ColMcG93}
	David~H. Collingwood and William~M. McGovern.
	\newblock {\em Nilpotent orbits in semisimple {L}ie algebras}.
	\newblock Van Nostrand Reinhold Mathematics Series. Van Nostrand Reinhold Co.,
	New York, 1993.
	
	\bibitem{DMPS92}
	Filippo De~Mari, Claudio Procesi, and Mark~A. Shayman.
	\newblock Hessenberg varieties.
	\newblock {\em Trans. Amer. Math. Soc.}, 332(2):529--534, 1992.
	
	\bibitem{FenSom21}
	Molly Fenn and Eric Sommers.
	\newblock A transitivity result for ad-nilpotent ideals in type {$A$}.
	\newblock {\em Indag. Math. (N.S.)}, 32(6):1175--1189, 2021.
	
	\bibitem{GaRa90}
	George Gasper and Mizan Rahman.
	\newblock {\em Basic hypergeometric series}, volume~35 of {\em Encyclopedia of
		Mathematics and its Applications}.
	\newblock Cambridge University Press, Cambridge, 1990.
	\newblock With a foreword by Richard Askey.
	
	\bibitem{GecPfe00}
	Meinolf Geck and G\"otz Pfeiffer.
	\newblock {\em Characters of finite {C}oxeter groups and {I}wahori--{H}ecke
		algebras}, volume~21 of {\em London Mathematical Society Monographs. New
		Series}.
	\newblock The Clarendon Press, Oxford University Press, New York, 2000.
	
	\bibitem{Ger61}
	Murray Gerstenhaber.
	\newblock Dominance over the classical groups.
	\newblock {\em Ann. of Math. (2)}, 74:532--569, 1961.
	
	\bibitem{GMRWW25}
	Sean~T. Griffin, Anton Mellit, Marino Romero, Kevin Weigl, and Joshua~Jeishing
	Wen.
	\newblock On {Macdonald} expansions of {$q$}-chromatic symmetric functions and
	the {Stanley--Stembridge} conjecture, 2025.
	\newblock Preprint, arXiv:2504.06936.
	
	\bibitem{GP13modular}
	Mathieu Guay-Paquet.
	\newblock A modular relation for the chromatic symmetric functions of
	$(3+1)$-free posets.
	\newblock arXiv:1306.2400.
	
	\bibitem{GP16}
	Mathieu Guay-Paquet.
	\newblock A second proof of the {Shareshian--Wachs} conjecture, by way of a new
	{Hopf} algebra.
	\newblock Preprint, arXiv:1601.05498.
	
	\bibitem{HaradaPrecup19}
	Megumi Harada and Martha~E. Precup.
	\newblock The cohomology of abelian {H}essenberg varieties and the
	{S}tanley--{S}tembridge conjecture.
	\newblock {\em Algebr. Comb.}, 2(6):1059--1108, 2019.
	
	\bibitem{Hikita}
	Tatsuyuki Hikita.
	\newblock A proof of the {Stanley--Stembridge} conjecture.
	\newblock Preprint, arXiv:2410.12758.
	
	\bibitem{HLL}
	Jaehyun Hong, Donggun Lee, and Eunjeong Lee.
	\newblock Tangent spaces of smooth {Schubert} varieties.
	\newblock Preprint, arXiv:2612.16949.
	
	\bibitem{Kim18_total_Springer}
	Dongkwan Kim.
	\newblock On total {S}pringer representations for classical types.
	\newblock {\em Selecta Math. (N.S.)}, 24(5):4141--4196, 2018.
	
	\bibitem{Koe00}
	H.~T. Koelink.
	\newblock {$q$}-{K}rawtchouk polynomials as spherical functions on the {H}ecke
	algebra of type {$B$}.
	\newblock {\em Trans. Amer. Math. Soc.}, 352(10):4789--4813, 2000.
	
	\bibitem{Les25}
	Nathan R.~T. Lesnevich.
	\newblock Signed permutations and degree-one dot action representations for
	types {B} and {C}, 2025.
	\newblock Preprint, arXiv:2511.13913.
	
	\bibitem{Lus84}
	George Lusztig.
	\newblock {\em Characters of reductive groups over a finite field}, volume 107
	of {\em Annals of Mathematics Studies}.
	\newblock Princeton University Press, Princeton, NJ, 1984.
	
	\bibitem{Lusztig_intersection}
	George Lusztig.
	\newblock Intersection cohomology complexes on a reductive group.
	\newblock {\em Invent. Math.}, 75(2):205--272, 1984.
	
	\bibitem{Lus85I}
	George Lusztig.
	\newblock Character sheaves. {I}.
	\newblock {\em Adv. in Math.}, 56(3):193--237, 1985.
	
	\bibitem{Lus85}
	George Lusztig.
	\newblock Character sheaves. {II}, {III}.
	\newblock {\em Adv. in Math.}, 57(3):226--265, 266--315, 1985.
	
	\bibitem{Lus86}
	George Lusztig.
	\newblock Character sheaves. {IV}.
	\newblock {\em Adv. in Math.}, 59(1):1--63, 1986.
	
	\bibitem{Lus86a}
	George Lusztig.
	\newblock Character sheaves. {V}.
	\newblock {\em Adv. in Math.}, 61(2):103--155, 1986.
	
	\bibitem{MPT22}
	Lauren{\c{t}}iu~G. Maxim, Lauren{\c{t}}iu P{\u{a}}unescu, and Mihai Tib{\u{a}}r.
	\newblock Vanishing cohomology and {B}etti bounds for complex projective
	hypersurfaces.
	\newblock {\em Ann. Inst. Fourier (Grenoble)}, 72(4):1705--1731, 2022.
	
	\bibitem{OpenAI26}
	{OpenAI}.
	\newblock Elementary positivity of chromatic quasisymmetric functions.
	\newblock
	\href{https://github.com/openai/math/blob/main/preprints/Elementary-Positivity-of-Chromatic-Quasisymmetric-Functions-September-24-2026/paper.pdf}{OpenAI
		Math Release preprint}, 2026.
	
	\bibitem{PreSom25}
	Martha Precup and Eric Sommers.
	\newblock Perverse sheaves, nilpotent {H}essenberg varieties, and the modular
	law.
	\newblock {\em Pure Appl. Math. Q.}, 21(1):495--540, 2025.
	
	\bibitem{RS16}
	Edward Richmond and William Slofstra.
	\newblock Billey--{P}ostnikov decompositions and the fibre bundle structure of
	{S}chubert varieties.
	\newblock {\em Math. Ann.}, 366(1-2):31--55, 2016.
	
	\bibitem{SW16}
	John Shareshian and Michelle~L. Wachs.
	\newblock Chromatic quasisymmetric functions.
	\newblock {\em Adv. Math.}, 295:497--551, 2016.
	
	\bibitem{Shoji_Springer}
	Toshiaki Shoji.
	\newblock On the {S}pringer representations of the {W}eyl groups of classical
	algebraic groups.
	\newblock {\em Comm. Algebra}, 7(16):1713--1745, 1979.
	
	\bibitem{SS93}
	Richard~P. Stanley and John~R. Stembridge.
	\newblock On immanants of {J}acobi--{T}rudi matrices and permutations with
	restricted position.
	\newblock {\em J. Combin. Theory Ser. A}, 62(2):261--279, 1993.
	
	\bibitem{Stanton84}
	Dennis Stanton.
	\newblock Orthogonal polynomials and {C}hevalley groups.
	\newblock In {\em Special functions: group theoretical aspects and
		applications}, Math. Appl., pages 87--128. Reidel, Dordrecht, 1984.
	
	\bibitem{St89}
	John~R. Stembridge.
	\newblock On the eigenvalues of representations of reflection groups and wreath
	products.
	\newblock {\em Pacific J. Math.}, 140(2):353--396, 1989.
	
	\bibitem{Tri26}
	Minh-T\^am~Q. Trinh.
	\newblock Haiman's conjecture and {S}pringer's representations.
	\newblock Preprint, arXiv:2605.20131.
	
	\bibitem{Tym08}
	Julianna~S. Tymoczko.
	\newblock Permutation actions on equivariant cohomology of flag varieties.
	\newblock In {\em Toric topology}, volume 460 of {\em Contemp. Math.}, pages
	365--384. Amer. Math. Soc., Providence, RI, 2008.
	
\end{thebibliography}

\end{document}